\documentclass[journal]{IEEEtran}

\usepackage{cite}
\usepackage{amsmath,amssymb,amsfonts}
\usepackage{graphicx}
\usepackage{booktabs}
\usepackage{multirow}
\usepackage[table]{xcolor}
\usepackage[hidelinks]{hyperref}
\usepackage{tabularx}
\usepackage{array}
\usepackage{makecell}
\usepackage[nointegrals]{wasysym}
\usepackage{tikz}
\usepackage{placeins}
\usetikzlibrary{arrows.meta,positioning,calc,shapes.misc,fit,backgrounds}
\graphicspath{{figs/}}

\definecolor{tabhead}{gray}{0.88}
\definecolor{tabgroup}{gray}{0.96}
\definecolor{tabours}{RGB}{232,222,243}
\newcommand{\full}{{\upshape\CIRCLE}}
\newcommand{\half}{{\upshape\LEFTcircle}}
\newcommand{\none}{{\upshape\Circle}}
\newcolumntype{L}[1]{>{\raggedright\arraybackslash}p{#1}}
\newcolumntype{C}[1]{>{\centering\arraybackslash}p{#1}}
\newcolumntype{Y}{>{\raggedright\arraybackslash}X}
\newcolumntype{Z}{>{\centering\arraybackslash}X}
\newcommand{\thickhline}{\Xhline{0.9pt}}
\newcommand{\grouprow}[2]{\multicolumn{#1}{|l|}{\cellcolor{tabgroup}\textbf{#2}}\\\hline}
\newcommand{\tabnote}[1]{\vspace{2pt}\par\noindent{\scriptsize #1}}

\definecolor{inkblue}{RGB}{40,64,79}
\definecolor{paleblue}{RGB}{220,235,247}
\definecolor{palelav}{RGB}{230,218,242}
\definecolor{palemint}{RGB}{221,241,226}
\definecolor{palepeach}{RGB}{251,225,210}
\definecolor{paleorange}{RGB}{252,230,197}
\definecolor{rulegrey}{RGB}{151,168,179}
\definecolor{accentorange}{RGB}{214,120,48}
\definecolor{accentblue}{RGB}{54,111,163}
\definecolor{accentgreen}{RGB}{71,142,96}

\begin{document}
\bstctlcite{IEEEexample:BSTcontrol}

\title{Federated Learning Meets Non-Terrestrial Networks: A Comprehensive Survey}

\author{Ons~Aouedi,~\IEEEmembership{Member,~IEEE,}
        Zheng~Lin,
        Nguyen~Van~Thieu,
        Ti~Ti~Nguyen,
        Tedros~Salih~Abdu,
        Kandaraj Piamrat,
        Vu~Nguyen~Ha,
        and~Symeon~Chatzinotas,~\IEEEmembership{Fellow,~IEEE}%
\thanks{O. Aouedi, Z. Lin, N. V. Thieu, T. T. Nguyen, T. S. Abdu, V. N. Ha, and S. Chatzinotas are with the Interdisciplinary Centre for Security, Reliability and Trust (SnT), University of Luxembourg, L-1855 Luxembourg.
Kandaraj Piamrat is with Nantes University, France.
(e-mail: ons.aouedi@uni.lu; zheng.lin@uni.lu; vanthieu.nguyen@uni.lu; titi.nguyen@uni.lu; tedros.abdu@uni.lu; kandaraj.piamrat@ls2n.fr; vu-nguyen.ha@uni.lu; symeon.chatzinotas@uni.lu).}%
}

\maketitle

\begin{abstract}
Non-terrestrial networks (NTNs) combine satellite, aerial, and terrestrial infrastructure for connectivity, sensing, and computing. Federated learning (FL) can learn from their distributed observations without centralizing raw data. Its value, however, depends on contact opportunities, model transport, onboard resources, statistical heterogeneity, and protection mechanisms. This survey examines two complementary perspectives: \emph{FL over NTN}, where non-terrestrial nodes or links carry the training process, and \emph{FL for NTN}, where federated models support network functions. A common role model separates data acquisition, training, aggregation, relaying, and model consumption. We compare representative architectures and algorithms through their assumptions, evaluation settings, and analytical guarantees. We then relate physical-layer processing, resource and mobility management, routing, orchestration, and applications to service-level outcomes. Security and privacy are examined through explicit threat models, protected units, and end-to-end protocol costs. An evaluation framework distinguishes algorithmic simulation, network-aware evaluation, ground hardware, single-platform flight execution, and multi-node flight federation. The synthesis identifies recurring limitations, including contact-induced participation bias, incomplete inclusion of communication and training costs, heterogeneity in evaluation tasks, and a lack of end-to-end operational validation. On the basis of these comparative analyses, we outline design principles, methodological lessons, and research priorities aimed at developing scalable, trustworthy, interoperable, and empirically validated FL–NTN systems.
\end{abstract}


\section{Introduction}
\label{sec:intro}

\subsection{Background}
\label{sec:background_intro}

\IEEEPARstart{N}{on-terrestrial} networks (NTNs) extend communication, computing, and sensing beyond the reach of terrestrial infrastructure. They rely on low Earth orbit (LEO), medium Earth orbit (MEO), and geostationary Earth orbit (GEO) satellites, high-altitude platform stations (HAPS), unmanned aerial vehicles (UAVs), and the terrestrial networks (TNs) they complement~\cite{kodheli2021satcom,giordani2021ntn6g,ntn_tutorial_2024}. Broadband constellations, direct-to-device services, and Earth-observation (EO) missions now produce imagery, telemetry, and network measurements at geographically distributed sources~\cite{ntn_emerging_2024,computing_tn_ntn_2025}. In parallel, 3rd Generation Partnership Project (3GPP) NTN developments and network artificial intelligence (AI)/machine learning (ML) procedures provide interfaces relevant to intelligent TN--NTN services~\cite{3gpp_ntn_overview,rel19_2023,aiml_3gpp_sa_2025}. Learning from these distributed observations is therefore both a systems problem and a path to better network operation.

Some experiments have established useful, but separate, pieces of onboard intelligence. $\Phi$-Sat-1 ran cloud-screening inference, D-Orbit's ION SCV004 demonstrated limited few-shot adaptation, and $\Phi$sat-2 hosts onboard AI applications~\cite{giuffrida2021phisat1,ruzicka2023onboard,esa_phisat2_2025}. These missions support selected workloads on the tested platforms. They do not show sustained distributed training across a constellation. However, centralizing every raw observation is also costly, whereas satellite--ground contacts are intermittent, downlink capacity competes with mission traffic, and operators may be unable or unwilling to pool proprietary data~\cite{so2022fedspace,matthiesen2024flsat,hartmann2024heterogeneity}. The ensuing design problem concerns determining which learning-related information should be exchanged, through which communication paths, and with what associated resource and statistical costs.

\subsection{Motivation: From Centralized Ground Processing to Federated NTN Intelligence}
\label{sec:motivation}

Federated learning (FL) coordinates local training while raw datasets stay with the clients~\cite{mcmahan2017fedavg,kairouz2021advances}. Clients train locally and exchange model parameters, gradients, or other agreed representations; an aggregator or a peer-to-peer protocol combines their contributions. For NTN, FL can exploit distributed observations, reduce raw-data transfers, and support collaboration across different domains~\cite{razmi2021groundassisted,fl_ntn_design_2025,dfedsat2024}. Each of these benefits is conditional. For example, model exchange saves communication only if its cumulative cost stays below the relevant alternative. Privacy requires protection against leakage from the updates themselves~\cite{yang2024satellitefl,zhu2019deep,geiping2020inverting}. Onboard training needs memory, optimizer state, compute, power, and mission permission~\cite{ruzicka2023onboard,kim2024spaceforimprovement}. Keeping raw data local therefore guarantees neither regulatory compliance nor confidentiality nor flight feasibility.

We examine two complementary questions. They build on the established distinction between learning \emph{over} and \emph{for} wireless networks and on its first applications to NTN~\cite{chen2021distributed,fl_ntn_design_2025}. \textbf{FL over NTN} concerns non-terrestrial clients, aggregators, relays, or essential communication links inside the training infrastructure. \textbf{FL for NTN} concerns federated models that support NTN functions, such as beamforming, resource allocation, mobility, routing, anomaly detection, and orchestration. A given system may satisfy both definitions simultaneously. Conversely, training a model on archived satellite imagery using exclusively terrestrial server infrastructure does not, in itself, constitute FL over NTN. This distinction serves to decouple the source of the data from the computational and networking substrate on which model training is performed.

In NTNs, multiple FL design variables are intrinsically coupled through underlying physical constraints. In particular, orbital geometry simultaneously governs sensing/observation characteristics and inter-node contact opportunities, while routing and buffering/storage policies directly determine the staleness (i.e., effective age) of model updates. Moreover, local optimization must contend for limited on-board resources alongside payload execution and communication workloads~\cite{matthiesen2024flsat,so2022fedspace,fedsn2023}. To address these constraints, prior work has proposed, inter alia, ground-assisted and in-orbit aggregation strategies~\cite{razmi2021groundassisted,onboard_isl_2023}, aerial hierarchical architectures~\cite{fedhap2022,flstra2023}, decentralized model exchange mechanisms~\cite{dfedsat2024,alanine2024,fedrings2026}, split-computation formulations~\cite{sflleo2025,wu2025splitleo}, and constellation-scale feasibility analyses~\cite{kim2026bringing}. However, the performance improvements reported across these studies are contingent upon heterogeneous experimental choices, including task formulations, client definitions, contact-trace models, hardware and energy assumptions, and security/adversarial settings. Consequently, a rigorous survey of this literature must evaluate these assumptions jointly with the associated algorithms.

\subsection{Comparison with Prior Surveys and Our Contributions}
\label{sec:contributions}

Table~\ref{tab:surveys} places this survey within three overlapping bodies of literature. NTN and satellite-AI reviews establish architectures, channels, enabling technologies, network functions, and practical resources~\cite{kodheli2021satcom,kurt2021haps,fourati2021ai_satcom,ai_satellite_ntn_comst2024,ntn_tutorial_2024,computing_tn_ntn_2025}. General FL, Internet of Things (IoT), and UAV reviews explain optimization, protection, and aerial applications, but without a dedicated analysis of satellite orbital contacts~\cite{kairouz2021advances,nguyen2021fliot,brik2020fluav}. The most closely related works examine satellite-FL architectures, satellite applications, multi-tier NTN federation, cross-provider heterogeneity, and on-orbit AI~\cite{matthiesen2024flsat,oh2025survey,fl_ntn_design_2025,hartmann2024heterogeneity,wang2026onorbit}.

These works already cover important parts of both perspectives. Farajzadeh \emph{et al.} distinguish FL for NTN from NTN for FL and propose a multi-tier hierarchy~\cite{fl_ntn_design_2025}. Wang surveys distributed on-orbit learning together with trust, governance, and evaluation resources~\cite{wang2026onorbit}. This survey adds a complementary, study-level synthesis that connects infrastructure and network purpose to the explicit assumptions behind each result and to the scope of its implementation evidence. Our contributions are as follows.
\begin{itemize}
    \item We define a common role model across satellite, HAPS, UAV, terrestrial-edge, and integrated TN--NTN deployments. It separates data acquisition, training, aggregation, relay, and model consumption, and it leads to six deployment challenges with matching design principles.
    \item We introduce a joint FL-over/FL-for classification that distinguishes the training substrate from the network function or application served by the learned model.
    \item We compare FL-over-NTN architectures through aggregator placement, model transport, contact-aware coordination, onboard resources, heterogeneity, and convergence, and we close with a dimension-by-dimension comparison and selection guide.
    \item We organize FL-for-NTN studies by network function, compare their learning arrangement, information sharing, evaluation setting, and service-level outcome, and identify when federation is worth its coordination cost.
    \item We systematically relate security and privacy guarantees to the protected entity, the assumed threat model, and the associated protocol cost; we classify implementation validation along a continuum from algorithm-level simulation to operational flight federation; and, based on these comparative analyses, we extract generalizable lessons and identify some research directions.
\end{itemize}

\begin{table*}[!htbp]
\caption{Scope of related surveys and this survey.
\full{} denotes substantive coverage, \half{} partial or contextual
coverage, and \none{} a topic outside the stated focus.}
\label{tab:surveys}
\centering
\scriptsize
\setlength{\tabcolsep}{2.5pt}
\renewcommand{\arraystretch}{1.05}
\begin{tabularx}{\textwidth}{|C{0.65cm}|C{0.85cm}|Y|C{1.25cm}|C{1.00cm}|C{1.00cm}|C{1.15cm}|C{1.40cm}|}
\thickhline
\rowcolor{tabhead}
\textbf{Year} & \textbf{Ref.} & \textbf{Scope}
& \textbf{\shortstack{Orbital/contact\\constraints}}
& \textbf{\shortstack{FL over\\NTN}}
& \textbf{\shortstack{FL for\\NTN}}
& \textbf{\shortstack{Security/\\privacy}}
& \textbf{\shortstack{Impl.\\evidence}} \\
\thickhline
2020 & \cite{brik2020fluav} & Federated UAV learning and network functions. & \none & \full & \full & \half & \half \\
\hline
2021 & \cite{kodheli2021satcom} & New Space communications, architectures, and prototypes. & \full & \none & \none & \half & \full \\
\hline
2021 & \cite{kurt2021haps} & Aerial networks, including FL for HAPS collaboration and resource management. & \half & \half & \half & \half & \half \\
\hline
2021 & \cite{fourati2021ai_satcom} & Satellite AI applications, including anti-jamming. & \half & \none & \none & \full & \half \\
\hline
2021 & \cite{kairouz2021advances} & General FL, including privacy, security, simulation frameworks, and datasets. & \none & \none & \none & \full & \full \\
\hline
2021 & \cite{nguyen2021fliot} & FL for IoT and UAVs, including security and deployment. & \none & \half & \half & \full & \half \\
\hline
2024 & \cite{ai_satellite_ntn_comst2024} & AI for satellite and NTN systems, including FL, security, and integration. & \full & \half & \half & \full & \full \\
\hline
2024 & \cite{matthiesen2024flsat} & Satellite FL architectures by connectivity and server placement, with applications and flight AI as context. & \full & \full & \half & \half & \half \\
\hline
2024 & \cite{hartmann2024heterogeneity} & Data, device, feature, and preference heterogeneity, including malicious participants. & \half & \full & \none & \half & \half \\
\hline
2025 & \cite{ntn_tutorial_2024} & Satellite and aerial NTN tutorial covering selected FL uses and physical-layer security. & \full & \half & \half & \full & \half \\
\hline
2025 & \cite{oh2025survey} & Synchronous and asynchronous satellite FL, resource management, and security. & \full & \full & \full & \half & \half \\
\hline
2025 & \cite{fl_ntn_design_2025} & FL for NTN and NTN for FL, with a simulated HAPS aggregation case study. & \half & \full & \half & \half & \half \\
\hline
2025 & \cite{computing_tn_ntn_2025} & TN--NTN computing and resource management, with selected FL examples and deployment challenges. & \half & \half & \half & \half & \half \\
\hline
2026 & \cite{wang2026onorbit} & Orbital constraints, distributed learning, trust, governance, and benchmarks. & \full & \full & \half & \full & \full \\
\hline
\rowcolor{tabours}
2026 & \textbf{Ours} & Joint taxonomy of FL over and for NTN, with design assumptions, selection guides, security, and implementation evidence. & \full & \full & \full & \full & \full \\
\thickhline
\end{tabularx}
\tabnote{Impl.\ evidence means implementation evidence. Ratings reflect
coverage within each work's stated scope. Flight validation requires
evidence from a flight experiment.}
\end{table*}

\subsection{Organization}
\label{sec:structure}

\begin{figure*}[!htbp]
    \centering
    \includegraphics[width=0.6\linewidth]{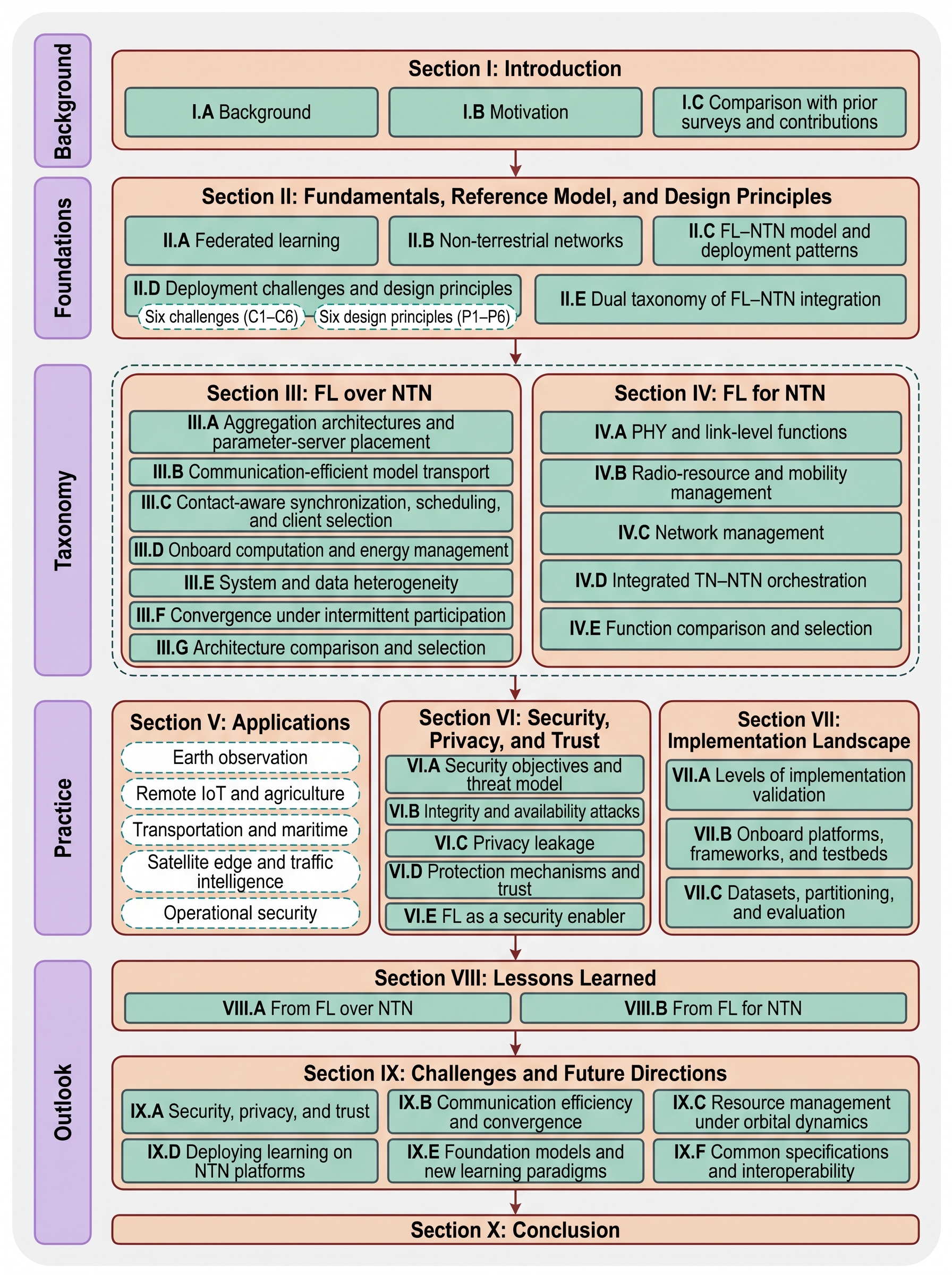}
    \caption{Organization of the survey}
    \label{fig:roadmap}
\end{figure*}

Fig.~\ref{fig:roadmap} shows the organization of the paper. Section~\ref{sec:background} reviews FL and NTN fundamentals, introduces the reference model, and derives the deployment challenges and design principles that shape every later section. Sections~\ref{sec:flover} and~\ref{sec:flfor} survey FL over NTN and FL for NTN; each ends with a comparison and selection subsection. Section~\ref{sec:apps} maps both perspectives to application domains. Section~\ref{sec:security} analyzes security, privacy, and trust. Section~\ref{sec:impl} examines platforms, simulators, datasets, evaluation practice, and the standardization interfaces that FL--NTN systems can build on. Section~\ref{sec:lessons} summarizes the lessons learned, Section~\ref{sec:future} discusses research challenges, and Section~\ref{sec:conclusion} concludes the paper. Table~\ref{tab:acronyms} lists the main acronyms.

\begin{table}[!htbp]
\caption{Key acronyms}
\label{tab:acronyms}
\centering
\scriptsize
\setlength{\tabcolsep}{2pt}
\renewcommand{\arraystretch}{1.0}
\begin{tabularx}{\columnwidth}{|l|Y|l|Y|}
\thickhline
\rowcolor{tabhead}
\textbf{Acronym} & \textbf{Definition} & \textbf{Acronym} & \textbf{Definition} \\
\thickhline
3GPP & 3rd Generation Partnership Project & MEC & Multi-access edge computing \\
AAV & Autonomous aerial vehicle & MEO & Medium Earth orbit \\
AI & Artificial intelligence & ML & Machine learning \\
AirComp & Over-the-air computation & NGSO & Non-geostationary orbit \\
BS & Base station & NIDS & Network intrusion detection system \\
CSI & Channel state information & NOMA & Non-orthogonal multiple access \\
DDPG & Deep deterministic policy gradient & NR & New Radio \\
DP & Differential privacy & NTN & Non-terrestrial network \\
DRL & Deep reinforcement learning & NWDAF & Network data analytics function \\
DT & Digital twin & OFDM & Orthogonal frequency-division multiplexing \\
EO & Earth observation & PHY & Physical layer \\
FedAvg & Federated averaging & PS & Parameter server \\
FL & Federated learning & QoS & Quality of service \\
FRL & Federated reinforcement learning & RAN & Radio access network \\
FTL & Federated transfer learning & RIS & Reconfigurable intelligent surface \\
GCN & Graph convolutional network & RL & Reinforcement learning \\
GEO & Geostationary Earth orbit & SAGIN & Space--air--ground integrated network \\
GNN & Graph neural network & SAR & Synthetic aperture radar \\
GS & Ground station & SDN & Software-defined networking \\
GSL & Ground--satellite link & SFL & Split federated learning \\
HAPS & High-altitude platform station & SGD & Stochastic gradient descent \\
HFL & Horizontal federated learning & SINR & Signal-to-interference-plus-noise ratio \\
HIL & Hardware-in-the-loop & STIN & Satellite--terrestrial integrated network \\
IID & Independent and identically distributed & TEE & Trusted execution environment \\
IoRT & Internet of Remote Things & TN & Terrestrial network \\
IoT & Internet of Things & UAV & Unmanned aerial vehicle \\
ISL & Inter-satellite link & UE & User equipment \\
LEO & Low Earth orbit & URLLC & Ultra-reliable low-latency communication \\
LSTM & Long short-term memory & VFL & Vertical federated learning \\
\thickhline
\end{tabularx}
\end{table}
\section{Fundamentals, Reference Model, and Design Principles}
\label{sec:background}

This section reviews the FL principles that the NTN literature draws on most often. It then describes NTN infrastructure and its time-varying connectivity, introduces a reference architecture for FL--NTN integration, derives six deployment challenges with their design principles.

\subsection{Federated Learning}
\label{sec:flprimer}

FL established a practical approach to communication-efficient learning from decentralized data~\cite{mcmahan2017fedavg}. FL now covers a broad family of methods for parties whose data remain distributed~\cite{kairouz2021advances}. Instead of moving the data to the computation, FL moves the computation to the data and exchanges only model parameters, gradients, logits, or other intermediate information.

\subsubsection{Objective and Federated Averaging}
\begin{figure}[!htbp]
    \centering
    \includegraphics[width=0.8\linewidth]{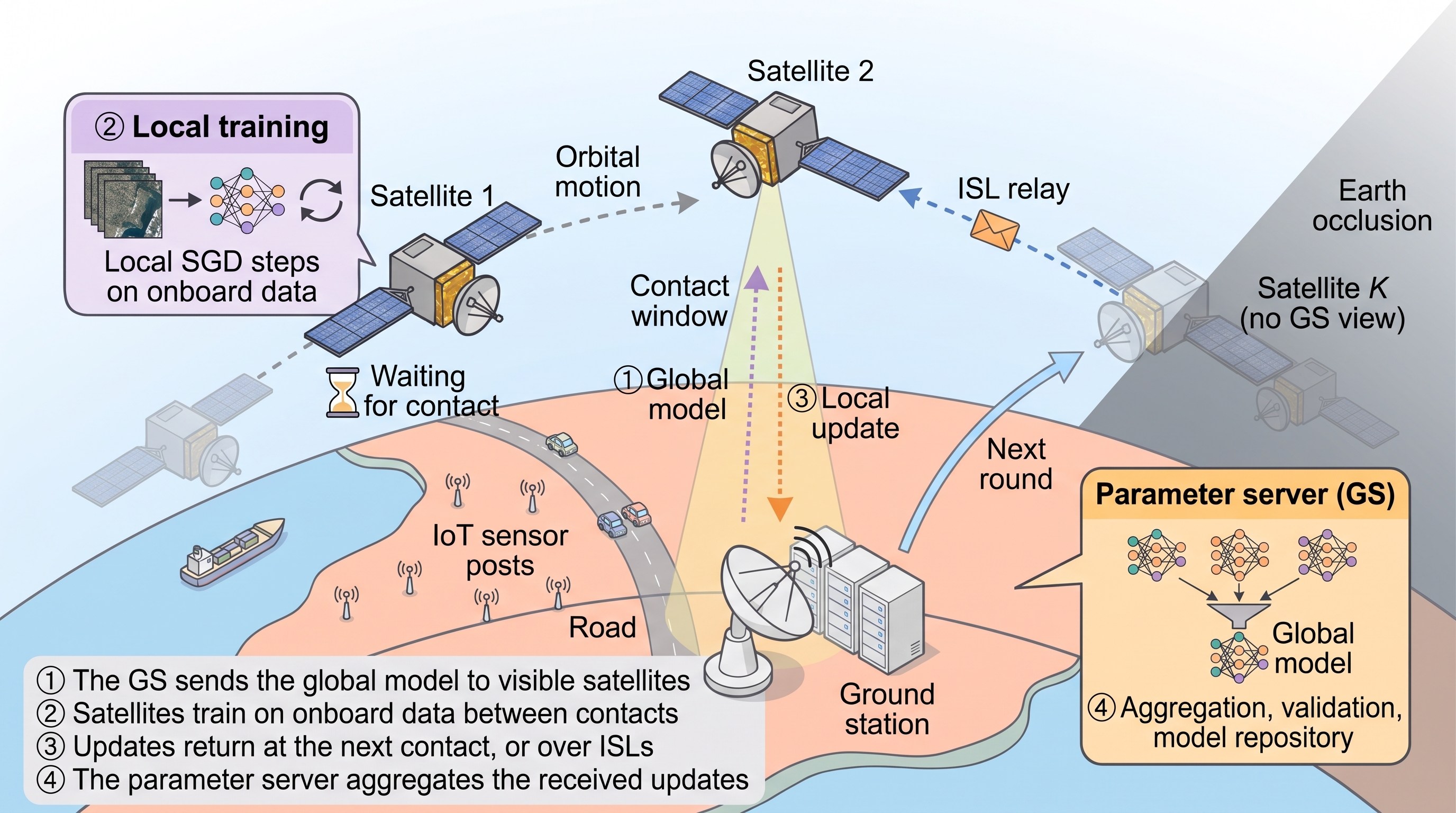}
    \caption{Representative FL workflow over an NTN. Model dissemination and update transfer are tied to contact windows, local training runs between contacts, and updates from satellites without GS visibility can be relayed over ISLs.}
    \label{fig:FL_process}
\end{figure}

An FL system consists of clients, which hold the data and train locally, and an aggregator, also called a parameter server (PS), which coordinates training and combines the local results (Fig.~\ref{fig:FL_process}). Let $\mathcal{K}=\{1,\ldots,K\}$ be the set of clients, let client $k$ hold $n_k$ samples, and let $n=\sum_k n_k$. The clients jointly solve
\begin{equation}
\label{eq:global}
\min_{\boldsymbol{w}\in\mathbb{R}^{d}} F(\boldsymbol{w})=\sum_{k=1}^{K}p_k F_k(\boldsymbol{w}),\qquad p_k=\frac{n_k}{n},
\end{equation}
where $\boldsymbol{w}$ collects the model parameters and $F_k$ is the empirical loss of client $k$ over its own samples. Other weights $p_k$ can be used when fairness, reliability, or balanced representation matter more than sample-level risk. This choice matters in NTN, where some clients are rarely reachable. The most widely used algorithm, federated averaging (FedAvg)~\cite{mcmahan2017fedavg}, proceeds in rounds. The aggregator selects a subset $\mathcal{S}_t$ of clients and sends them the global model $\boldsymbol{w}^{t}$; each selected client runs $E_k$ local stochastic gradient descent (SGD) steps on its data and returns its model $\boldsymbol{w}_k^{t}$; the aggregator then averages the returned models. In practice, not every scheduled client returns an update in time. Let $\mathcal{R}_t\subseteq\mathcal{S}_t$ be the set of updates that arrive before the deadline. For a nonempty received set, FedAvg computes
\begin{equation}
\label{eq:fedavg}
\boldsymbol{w}^{t+1}=\sum_{k\in\mathcal{R}_t}\frac{n_k}{\sum_{j\in\mathcal{R}_t}n_j}\,\boldsymbol{w}_{k}^{t}.
\end{equation}
If $\mathcal{R}_t=\varnothing$, the server retains $\boldsymbol{w}^{t}$ and reschedules or retries; the normalization in~\eqref{eq:fedavg} is undefined for an empty cohort. Selection, successful return, and admission are already distinct events in terrestrial FL~\cite{cho2022biasedselection,kairouz2021advances}. NTN couples them to contact geometry, where a satellite may be selected because it is predicted to be visible, and still fail to finish its computation or its upload within the window. Persistent, uncorrected participation bias can favor frequently reachable clients and change the effective objective relative to~\eqref{eq:global}; the outcome depends on the sampling and weighting policy~\cite{cho2022biasedselection}. Unequal local step counts add a separate objective inconsistency, which normalized aggregation such as FedNova addresses~\cite{wang2020fednova}.

\subsubsection{FL Categories}
We classify FL algorithms along two dimensions~\cite{yang2019federated,liu2024vertical}. By \textbf{data partitioning}, horizontal FL (HFL) has clients that share the feature space and task but hold different samples, e.g., similarly equipped satellites imaging different regions. Vertical FL (VFL) has participants that hold different features about overlapping samples, e.g., satellite, aerial, and terrestrial operators observing complementary measurements about the same users or links; it needs entity alignment and specialized secure computation. Federated transfer learning (FTL) covers partial overlap in both samples and features, e.g., operators with heterogeneous payloads over different regions. Almost all satellite-FL studies use HFL; multi-modal sensing and integrated TN--NTN services are natural candidates for VFL and FTL.

By \textbf{networking structure}, \emph{centralized} FL uses one logical parameter server (PS). It is simple, but the PS is a bottleneck and a single point of disruption~\cite{mcmahan2017fedavg}; in NTN, the PS may sit at a GS, an edge or cloud server, a HAPS, or a regenerative satellite. \emph{Hierarchical} FL inserts intermediate aggregation layers, for example terrestrial devices, UAVs, or LEO satellites as clients, HAPS as regional aggregators, and a ground server holding the global model~\cite{liu2020hierfl}. It reduces long-haul transmissions at the cost of cluster formation, multi-timescale synchronization, and added delay. \emph{Decentralized} FL removes the PS and lets clients reach a common model through gossip, consensus, or graph-based optimization~\cite{lian2017dpsgd}. ISLs offer a natural graph for this, although the graph changes with orbital motion and is not always connected. \emph{Split learning} and \emph{split FL} (SFL) cut the model at a chosen layer: a constrained client runs the front part and exchanges activations and their gradients with a more capable server~\cite{gupta2018split,lin2025leo,thapa2022splitfed}. This lowers onboard memory and computation, but it is not automatically communication-efficient, because activations may be exchanged for every mini-batch. These structures describe logical aggregation; physically, a satellite may aggregate for its plane during one pass and hand the role on once the topology changes.

\subsubsection{Coordination, Heterogeneity, and Protection}
A further choice is when the aggregator acts. \emph{Synchronous} FL waits for the selected clients or for a deadline, so all aggregated updates come from the same global version. The price is a round that lasts as long as the slowest participant and a bias toward well-connected platforms. \emph{Asynchronous} FL applies each update on arrival and discounts it according to its staleness, the number of global versions that have passed since the client downloaded its model. This avoids waiting but trades freshness and diversity against stability. \emph{Buffered} FL aggregates once a buffer holds enough updates or a timer expires; FedBuff is the reference example and stays compatible with secure aggregation~\cite{nguyen2022fedbuff}. All three phenomena are described in the NTN literature. Satellite arrivals are temporally dispersed, and contact-prediction mechanisms provide the specific information required to dimension buffering resources and to define deadline constraints.

FL systems also face \emph{statistical}, \emph{system}, and \emph{participation} heterogeneity. In NTN the three are coupled, because the same orbital geometry decides what a satellite observes and how often it can reach an aggregator. FedProx adds a proximal term so local models do not drift too far from the global one~\cite{li2020fedprox}; clustered FL trains one model per group of similar clients~\cite{sattler2020clustered,ghosh2020ifca}; personalized FL keeps client-specific parameters, heads, or adapters when a single global model cannot serve everyone~\cite{kairouz2021advances,fallah2020perfedavg}. SCAFFOLD uses control variates to mitigate client drift~\cite{karimireddy2020scaffold}, HeteroFL trains compatible sub-networks for devices with different capacity~\cite{diao2021heterofl}, and FedBN retains local normalization to address feature shift~\cite{li2021fedbn}. These terrestrial methods are relevant baselines, but their original evaluations do not establish performance under orbital contact constraints. Finally, FL is neither a privacy nor a security mechanism on its own. Updates can reveal training data~\cite{zhu2019deep}, and faulty or malicious clients can poison the shared model. Secure aggregation, differential privacy (DP), robust aggregation, authentication, and attestation have to be added deliberately~\cite{kairouz2021advances}.

\subsection{Non-Terrestrial Networks}
\label{sec:ntnprimer}

An NTN uses spaceborne or airborne platforms to deliver communication, sensing, computing, or relay functions. It may include GEO, MEO, and LEO satellites, HAPS, UAVs, terrestrial gateways, edge or cloud servers, and user equipment (UE)~\cite{kodheli2021satcom,giordani2021ntn6g,ntn_tutorial_2024}. Table~\ref{tab:ntn_platforms} summarizes these tiers and the FL roles each can take. GEO satellites are typically better suited to relay functions and upper-tier aggregation than to frequent training rounds. LEO satellites are natural clients for locally acquired data, but intermittent GS visibility and tight energy and thermal budgets limit sustained participation. HAPS provide quasi-stationary regional coverage and often serve as regional aggregators~\cite{kurt2021haps,flstra2023}. UAVs are flexible to deploy but limited in endurance. Terrestrial edge and cloud infrastructure remains the most suitable home for the global model. In every tier, the ability to train or aggregate depends on payload, computing, and energy, so ``NTN client'' does not denote a uniform device class.

\begin{table*}[!htbp]
\caption{NTN platform characteristics and implications for federated learning}
\label{tab:ntn_platforms}
\centering
\scriptsize
\setlength{\tabcolsep}{2.5pt}
\renewcommand{\arraystretch}{1.05}
\begin{tabularx}{\textwidth}{|L{1.25cm}|L{2.5cm}|L{3.0cm}|L{3.0cm}|Y|}
\thickhline
\rowcolor{tabhead}
\textbf{Tier} & \textbf{Mobility and coverage} & \textbf{Connectivity}
& \textbf{Resources} & \textbf{FL role and implications} \\
\thickhline
GEO & Fixed, very wide footprint
& Stable access; longest satellite propagation delay
& Regenerative payloads can process data; transparent payloads mainly relay
& Global relay or upper-tier aggregator. Stable visibility simplifies coordination, while long delays penalize frequent FL exchanges. \\
\hline
MEO & Wide coverage; slower topology changes than LEO
& Intermediate delay and contact dynamics
& Platform-dependent compute and energy
& Relay or intermediate aggregator between lower orbits and ground. \\
\hline
LEO & Fast motion, small footprints, frequent handovers
& Low delay; intermittent GS access and time-varying ISLs
& Tight energy, memory, thermal, and compute budgets, especially on small satellites
& FL client for locally collected data. Regenerative processing and ISLs support in-plane aggregation or model relaying. \\
\hline
HAPS & Quasi-stationary regional coverage
& Persistent regional visibility; short links to terrestrial users
& Platform-dependent payload capacity; potentially more flexible than small UAVs
& Regional aggregator between terrestrial clients and satellite or cloud tiers~\cite{kurt2021haps,flstra2023}. \\
\hline
UAV & Local coverage; mission-dependent trajectories
& Dynamic air-to-ground and air-to-air links; blockage
& Limited endurance, payload weight, and energy
& Mobile client, relay, or temporary edge aggregator. Participation depends on the mission and trajectory. \\
\hline
Ground edge/cloud & Fixed site and terrestrial backhaul
& High-capacity terrestrial links; intermittent satellite access
& Typically the most compute, storage, and energy
& Global aggregator and model repository. Satellite--ground links can bottleneck training. \\
\thickhline
\end{tabularx}
\end{table*}

An NTN access path consists of a \emph{service link} between the platform and the UE, a \emph{feeder link} between the platform and a terrestrial gateway, and the terrestrial backhaul. ISLs connect satellites within an orbital plane (intra-plane) or across planes (inter-plane). A model update can therefore travel over a direct ground--satellite link (GSL), over several ISLs followed by a feeder link, or over a multi-tier path through UAVs or HAPS. The communications payload bounds what a platform can do with the signals it carries. A \emph{transparent} payload only filters, amplifies, and converts frequency; it cannot decode or compute, so it cannot aggregate onboard. A \emph{regenerative} payload demodulates, decodes, switches, routes, and may host base-station functions~\cite{3gpp38811,3gpp38821,3gpp_ntn_overview}. Regenerative communications processing does not, however, imply an ML accelerator, enough memory for training, or authorization to run learning workloads. Conversely, a spacecraft with a transparent transponder may carry a separate Earth Observation (EO) or compute payload that can learn locally. Communications regeneration and learning capability should be specified and reported as distinct attributes.

The communication structure of an NTN is best described as a time-varying graph
\begin{equation}
\label{eq:contactgraph}
\mathcal{G}(t)=\big(\mathcal{V},\mathcal{E}(t)\big),
\end{equation}
where $\mathcal{V}$ contains satellite, aerial, ground, and user nodes, and $(i,j)\in\mathcal{E}(t)$ means that $i$ and $j$ can communicate at time $t$. Let $a_{ij}(t)\in\{0,1\}$ be the link availability and $R_{ij}(t)$ the usable application-level throughput after allocated capacity, protocol overhead, and losses. The $m$-th contact between $i$ and $j$, lasting from $t_{ij,m}^{\mathrm{on}}$ to $t_{ij,m}^{\mathrm{off}}$, can carry at most
\begin{equation}
\label{eq:contactcapacity}
C_{ij,m}=\int_{t_{ij,m}^{\mathrm{on}}}^{t_{ij,m}^{\mathrm{off}}} a_{ij}(t)R_{ij}(t)\,dt
\end{equation}
bits. An update of serialized size $L$ fits into this single-link contact only if $L\leq C_{ij,m}$. This is a capacity condition, not a guarantee of end-to-end arrival before a deadline. If capacity is insufficient, the update has to be compressed, split across contacts, or rerouted. Orbital motion makes much of the contact geometry predictable, which is one of the assets of NTN for FL. Predictable visibility is not a deterministic data rate, though: weather, blockage, antenna pointing, interference, traffic load, faults, and scheduling can shrink or cancel a planned opportunity. A realistic design exploits contact prediction while staying robust to link uncertainty. Finally, NTN platforms generate sensing data and telemetry close to the events they observe, and flight experiments have shown onboard inference and few-shot training on individual spacecraft~\cite{giuffrida2021phisat1,ruzicka2023onboard}. They have not shown that full-model, continuous, constellation-scale FL is feasible on every satellite. Model size, training cycle, optimizer state, memory, and energy remain platform-specific constraints.

\subsection{FL--NTN Model and Deployment Patterns}
\label{sec:vision}

\begin{figure}[!htbp]
    \centering
    \includegraphics[width=0.4\textwidth]{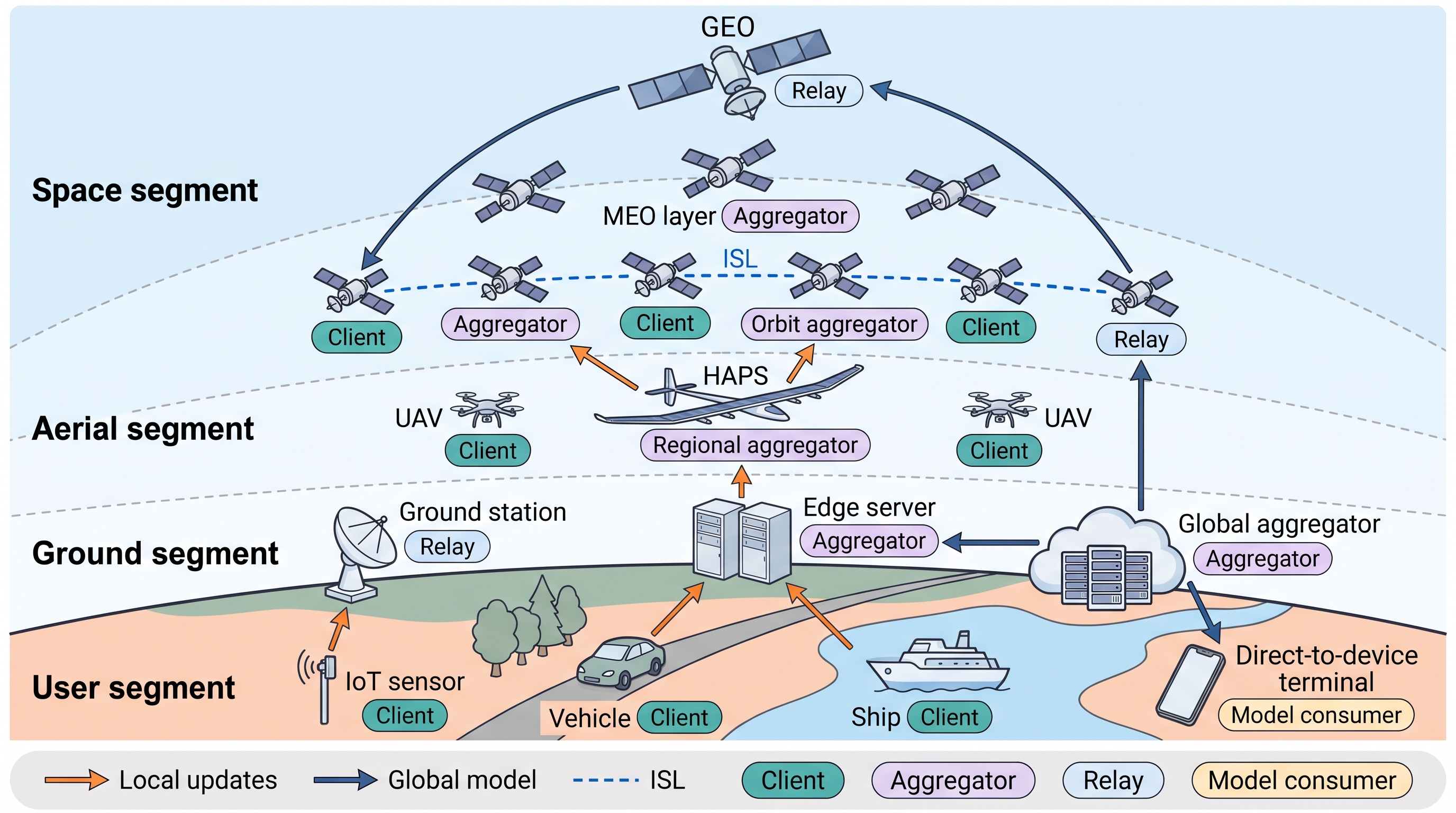}
    \caption{Multi-tier reference architecture for FL--NTN integration. Entities in the space, aerial, ground, and user segments may act as clients, aggregators, relays, or model consumers; the actual role depends on platform resources and on the implemented learning system}
    \label{fig:architecture}
\end{figure}

To discuss FL without committing to one constellation, we view the node set as the union of satellite, HAPS, UAV, ground-infrastructure, and UE nodes, and we let each node take one or more of four logical roles. A \textbf{client} holds data, trains locally, and produces updates. An \textbf{aggregator} combines updates at the local, regional, orbital-plane, or global level. A \textbf{relay} transports models without taking part in the optimization. A \textbf{model consumer} uses the trained model for inference, control, or network management. Data acquisition, training, and inference need not be co-located. Satellites may capture imagery while the heavy segments of a split architecture run on a HAPS server; terrestrial UE may train locally while the satellite acts only as a relay. Fig.~\ref{fig:architecture} places these roles on the multi-tier infrastructure. Three deployment patterns emerge. In \textbf{satellite-native federation}, satellites are the clients because the data are generated onboard, and a GS~\cite{razmi2021groundassisted} or the constellation itself over ISLs~\cite{onboard_isl_2023} aggregates. In \textbf{NTN-assisted terrestrial federation}, terrestrial devices remain the clients while satellites, UAVs, or HAPS provide access, backhaul, relaying, or intermediate aggregation. In \textbf{hybrid multi-tier federation}, both kinds of clients participate and aggregation is spread over several tiers~\cite{flstra2023,fl_ntn_design_2025}.

\subsection{Deployment Challenges and Design Principles}
\label{sec:mismatch}

\begin{figure}[!htbp]
    \centering
    \includegraphics[width=0.8\linewidth]{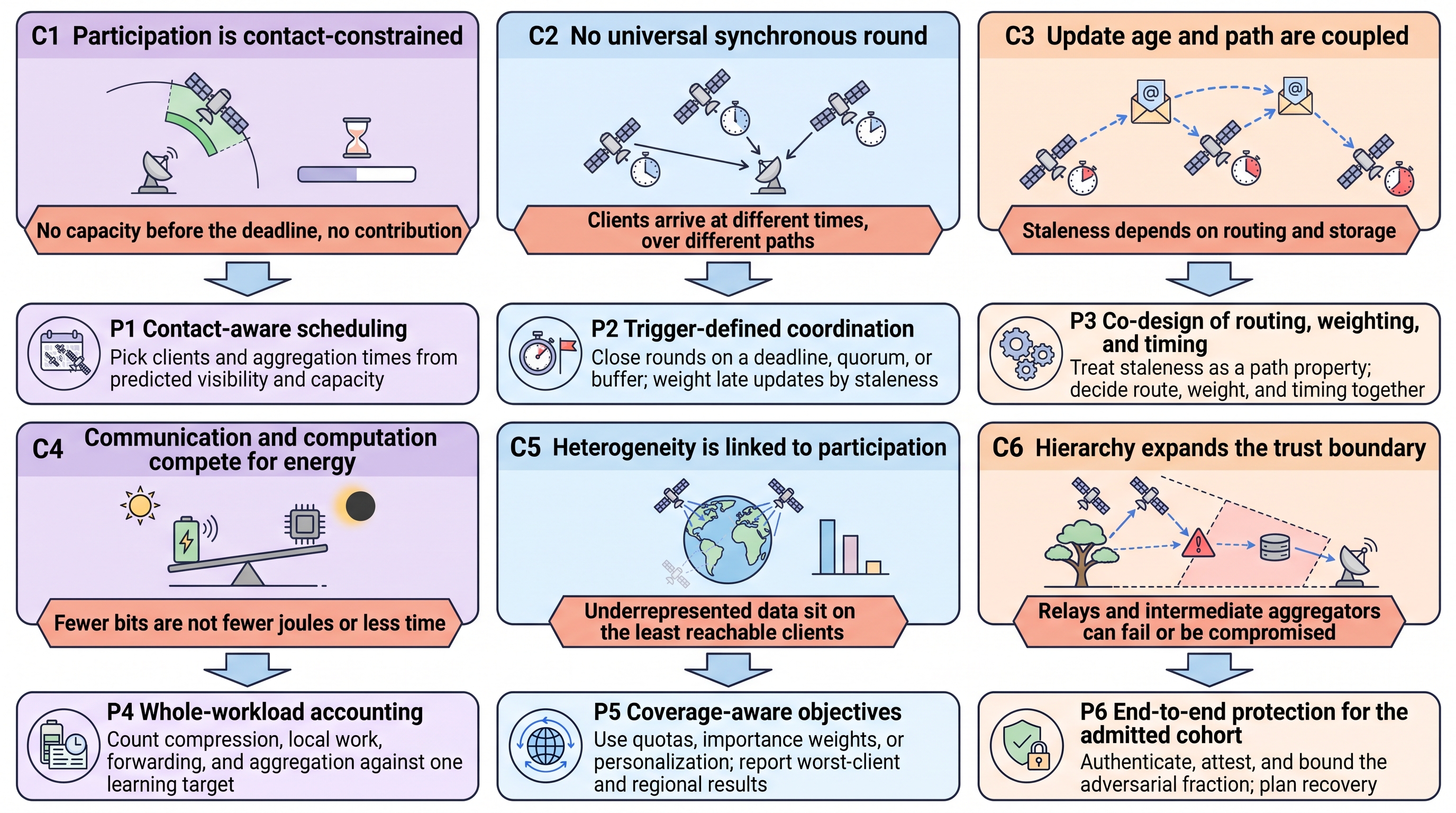}
    \caption{Deployment challenges of FL in NTN (C1--C6) and the corresponding design principles (P1--P6)}
    \label{fig:principles}
\end{figure}

Conventional synchronous baselines assume periodic rounds and a fixed logical aggregation operator. The wider FL literature has already modified these assumptions for unreliable participation and device heterogeneity~\cite{kairouz2021advances,nguyen2022fedbuff}. NTN adds deterministic orbital dynamics, intermittent connectivity, multi-hop routing, heterogeneous latency, and constrained onboard resources, in combinations that terrestrial deployments do not meet. Six challenges recur throughout the surveyed work. Each one points to a design principle, and Fig.~\ref{fig:principles} maps the two sets onto each other.

\begin{enumerate}
    \item \textbf{Participation is contact-constrained (C1).} A client can complete an exchange only when a direct or store-and-forward path provides enough cumulative capacity before the relevant deadline. Selection must weigh data utility together with computation time, contact duration, and update size. The matching principle (P1) is contact-aware scheduling.
    \item \textbf{A universal synchronous round may not exist (C2).} Clients meet an aggregator at different times and through different paths. Waiting for a large set makes rounds very long, while short deadlines exclude poorly connected orbital regions. This is why satellite FL moved early toward asynchronous, buffered, or orbit-aware coordination~\cite{razmi2021groundassisted,matthiesen2024flsat}. The principle (P2) is to define the round by its aggregation trigger and to admit late updates explicitly.
    \item \textbf{Update age and path are coupled (C3).} An update may be computed from an old model, stored onboard, forwarded over several ISLs, and delivered later. Its staleness depends on both computation and routing, so weighting, routing, and aggregation timing should be designed together (P3).
    \item \textbf{Communication and computation compete for energy (C4).} Compressing an update costs computation, and extra local epochs cost energy. Minimizing transmitted bits is not the same as minimizing training time or total energy. The principle (P4) is whole-workload accounting against a common learning target.
    \item \textbf{Data heterogeneity is structurally linked to participation (C5).} Orbital coverage determines what a satellite observes and, at the same time, how often it can talk to the aggregator. Under-represented data may come from exactly the clients that participate least. Coverage-aware objectives (P5) aim to keep those clients in the optimization and to make their performance visible.
    \item \textbf{Hierarchical operation expands the trust limit (C6).} Intermediate aggregators and relays can fail, drop updates, or be compromised. Intermittent, asynchronous participation complicates secure aggregation, which normally needs a cohort of simultaneously participating clients~\cite{nguyen2022fedbuff}. Leakage, poisoning, authentication, and recovery from aggregator failure need explicit treatment~\cite{kairouz2021advances,zhu2019deep}, and the relevant adversarial fraction is the one in the admitted cohort (P6).
\end{enumerate}
None of this makes NTN a worse home for FL than terrestrial infrastructure. Orbital predictability is scheduling information that most terrestrial settings lack, and ISLs allow in-network aggregation without repeated visits to a GS. The design problem is to exploit the structure of NTN constraints, not simply to tolerate them.

\subsection{Dual Taxonomy of FL--NTN Integration}
\label{sec:taxonomy}

\begin{figure}[!htbp]
    \centering
    \includegraphics[width=0.5\textwidth]{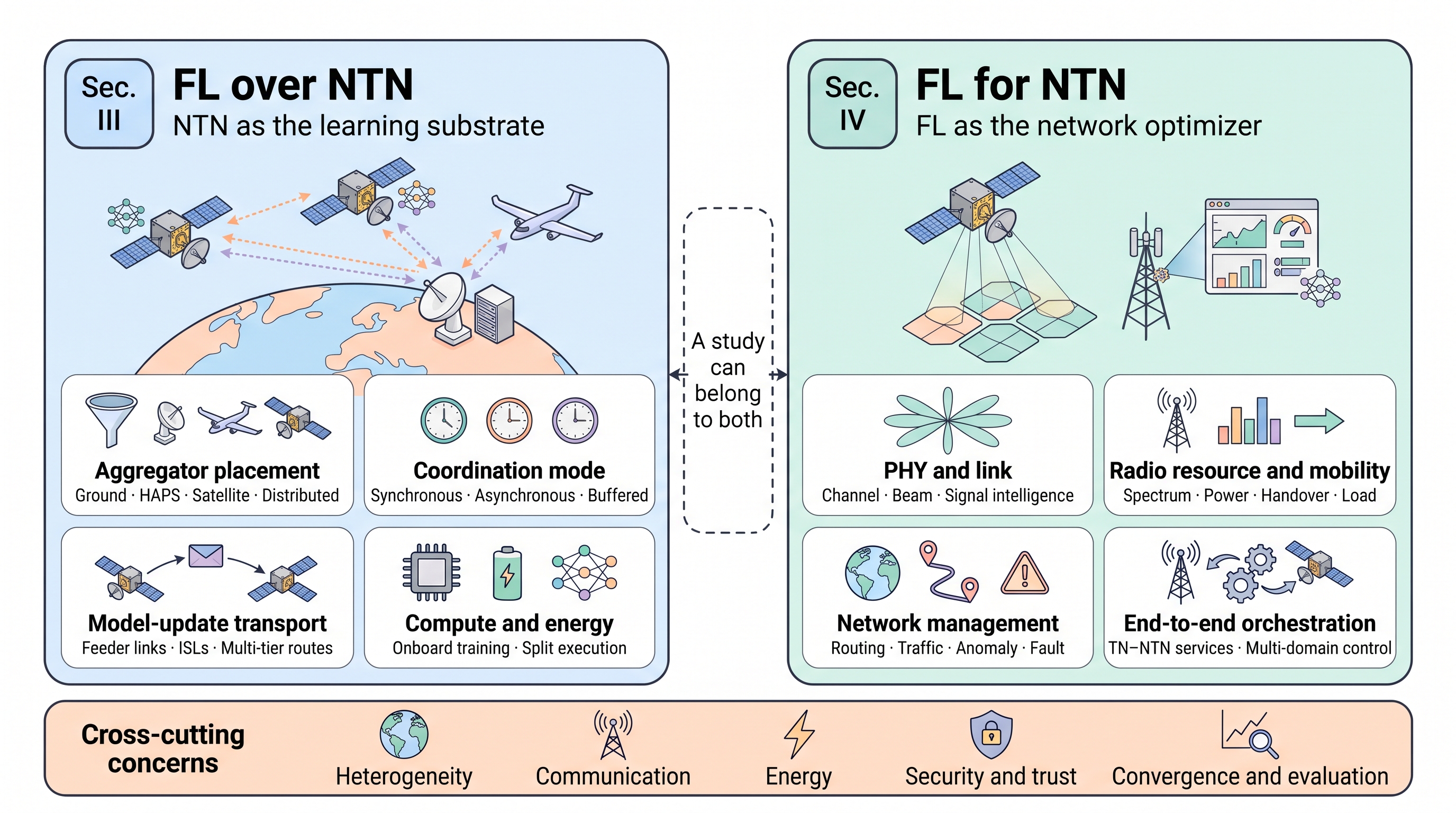}
    \caption{Complementary FL-over-NTN and FL-for-NTN perspectives.}
    \label{fig:taxonomy}
\end{figure}

We organize the literature around two questions: \emph{where, and through which infrastructure, is federated training executed?} and \emph{what is the trained model meant to optimize?} The first defines FL over NTN, the second FL for NTN. The split reflects the established separation between learning \emph{over} wireless networks, where the network is the constraint, and learning \emph{for} wireless networks, where the network is the object of optimization~\cite{chen2021distributed}. Fig.~\ref{fig:taxonomy} summarizes the taxonomy, which builds on prior wireless and NTN perspectives~\cite{chen2021distributed,fl_ntn_design_2025}. \textbf{FL over NTN} treats the NTN as the learning substrate, where at least one satellite, HAPS, UAV, non-terrestrial link, or gateway acts as client, aggregator, or essential relay. Its design dimensions are aggregation placement, architecture (centralized, hierarchical, decentralized, split), coordination discipline, transport path (direct GSL, ISL-assisted, multi-tier), and the cross-cutting mechanisms of compression, scheduling, energy management, heterogeneity mitigation, personalization, and convergence. \textbf{FL for NTN} classifies studies by the function the federated model supports, wherever the clients are: PHY and link-level functions such as channel prediction and beam decisions; radio-resource and mobility management; network management, including routing, traffic prediction, and anomaly detection; and integrated TN--NTN orchestration across administrative domains~\cite{ai_satellite_ntn_comst2024,sagin_orchestration_2024}. The two branches are analytical rather than exclusive, where a constellation can run FL \emph{over} ISLs to train a model \emph{for} routing in the same network, and communication efficiency, energy, heterogeneity, security, and evaluation concern both, so we treat them throughout rather than as separate categories.

\section{Federated Learning over NTN}
\label{sec:flover}

\begin{figure*}[!htbp]
    \centering
    \includegraphics[width=0.65\linewidth]{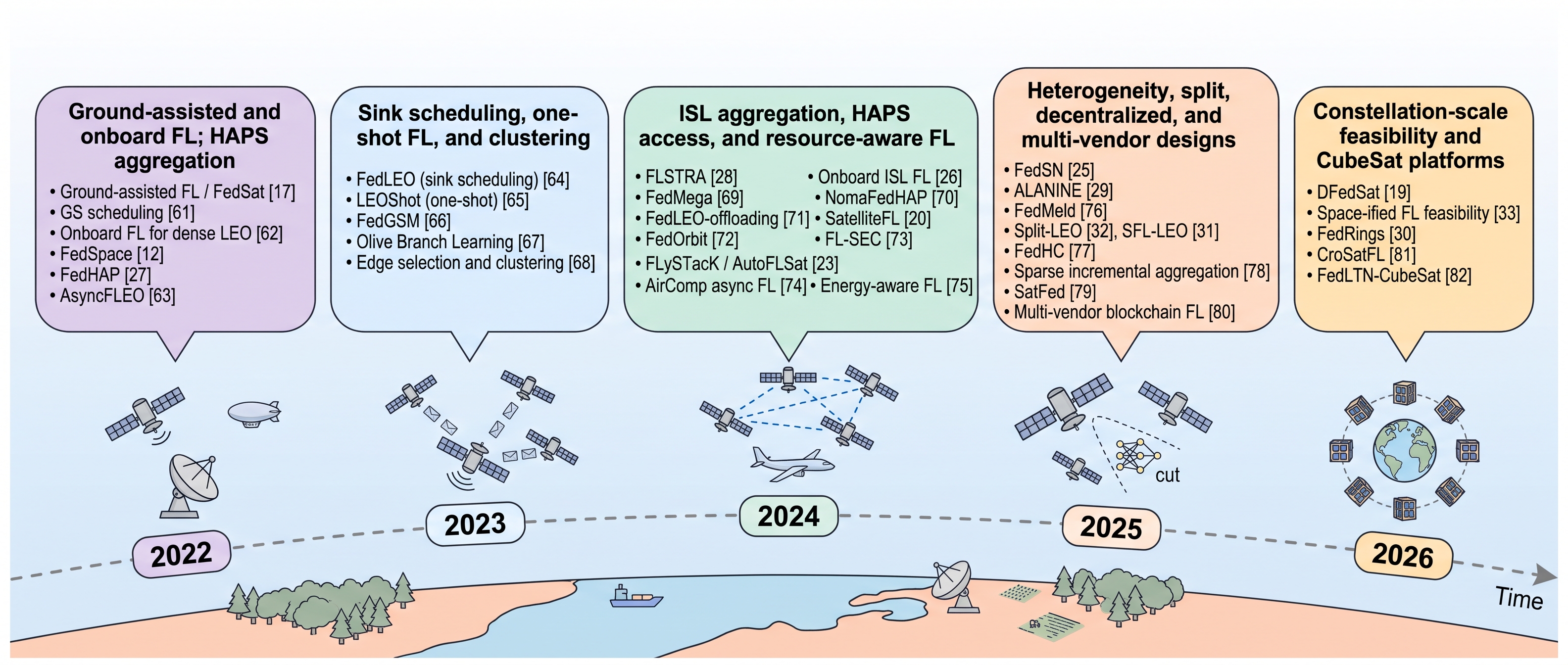}
    \caption{Representative FL-over-NTN studies by publication year.}
    \label{fig:timeline}
\end{figure*}

In this section the NTN infrastructure is the \emph{learning substrate}. Satellites, HAPS, UAVs, ground stations, or terrestrial terminals execute or transport the federated training process. A scheduled client contributes only after it has received an appropriate model, completed its local computation, and delivered its update over a feasible route. These events depend jointly on contact availability, usable link capacity, onboard resources, and the coordination rule. The received set $\mathcal{R}_t$ can therefore differ from the scheduled set $\mathcal{S}_t$, and its composition can affect both elapsed training time and statistical coverage. We examine six connected design dimensions: aggregation placement, model transport, scheduling, onboard resources, heterogeneity, and convergence analysis. Fig.~\ref{fig:timeline} places the representative studies in time.

\subsection{Aggregation Architectures and Parameter-Server Placement}
\label{sec:flover_arch}

The location of aggregation determines which communication link constitutes the system bottleneck, the duration for which state updates remain stale, and the entity that must be assumed trustworthy. Tables~\ref{tab:flover_representative} and~\ref{tab:flover_representative_b} provide a summary of representative studies, categorized by aggregation placement, coordination discipline, use of ISLs, analytical guarantees, evaluation setting, and the degree of implementation proof.

\subsubsection{Ground-Based Aggregation}
The most direct architecture keeps a logical PS at a GS or in the terrestrial cloud. Satellites download the global model when visible, train onboard, and upload updates during a later contact. Model storage, validation, and access control stay on the ground, and several GSs can serve as gateways to the same server. The satellite--ground contacts, however, become the synchronization bottleneck. Razmi \emph{et al.} were among the first to adapt FL to this setting. Their FedSat procedure incorporates each satellite's update as soon as it arrives and outperforms FedAvg and FedAsync on MNIST and CIFAR-10 in a ten-satellite, two-shell Walker-delta constellation served by one GS~\cite{razmi2021groundassisted}. A follow-up exploits the predictable GS visiting times to schedule communications and reports roughly a threefold convergence speed-up~\cite{razmi2022scheduling}. FedSpace asks \emph{when} the server should aggregate and trades idleness against staleness~\cite{so2022fedspace}. On a simulator of a 191-satellite, 12-GS commercial constellation with real imagery, it reports a $38.6\%$ reduction in training time over the evaluated FL baselines and $16.5\times$ over synchronous training at the same accuracy; the gains are specific to its constellation and baselines. FedGSM mitigates client-side model staleness by introducing, at each satellite, a compensation term derived from the satellite’s local update dynamics across two successive communication rounds. Empirical evaluations on CIFAR-10 under a 40-satellite mixed-altitude constellation indicate that FedGSM achieves superior performance relative to FedAvg, FedAsync, and FedBuff~\cite{fedgsm2023}. LEOShot eliminates iterative communication rounds entirely. Each satellite transmits a locally trained model a single time; the GS then treats the received ensemble as a set of teacher models to generate surrogate data, distills a global student model, and subsequently performs a final aggregation. In a Systems Tool Kit (STK) simulation of 40 satellites, this single round reaches $85.6\%$ MNIST accuracy in about $90$ minutes of wall-clock time, up to $80\times$ faster than multi-round baselines~\cite{leoshot2023}. The price is reliance on uploaded models that are informative enough to synthesize representative data.

Kim \emph{et al.} proposed FLySTacK, a simulation and evaluation platform for satellite-based FL, together with the AutoFLSat algorithm, which reduces training time by approximately $12.5\%$--$37.5\%$ relative to the evaluated baselines~\cite{kim2024spaceforimprovement}. In subsequent work, they integrated STK-derived contact windows with the Flower framework to adapt (i.e., “space-ify”) FedAvg, FedProx, and FedBuff, and systematically assessed performance over 768 constellation configurations comprising up to 100 satellites and 13 GSs~\cite{kim2026bringing}. Three results are particularly significant, first, orbital scheduling combined with intra-cluster coordination compresses training timelines from multiple months to days (approximately a $9\times$ reduction). Second, increasing the number of satellites per cluster decreases round duration more effectively than increasing the number of clusters. Third, the marginal gains from adding GSs exhibit saturation beyond approximately five stations.

Despite these advances, ground-anchored aggregation remains a practical design choice for constellations lacking operational ISLs and for mission concepts requiring ground-side authorization prior to deployment. However, the performance benefits of additional ground infrastructure diminish once constraints shift to onboard compute capacity, model/update size, or statistical participation limits.

\subsubsection{Constellation-Internal and Hierarchical Aggregation}
\begin{figure}[!htbp]
    \centering
    \includegraphics[width=0.8\columnwidth]{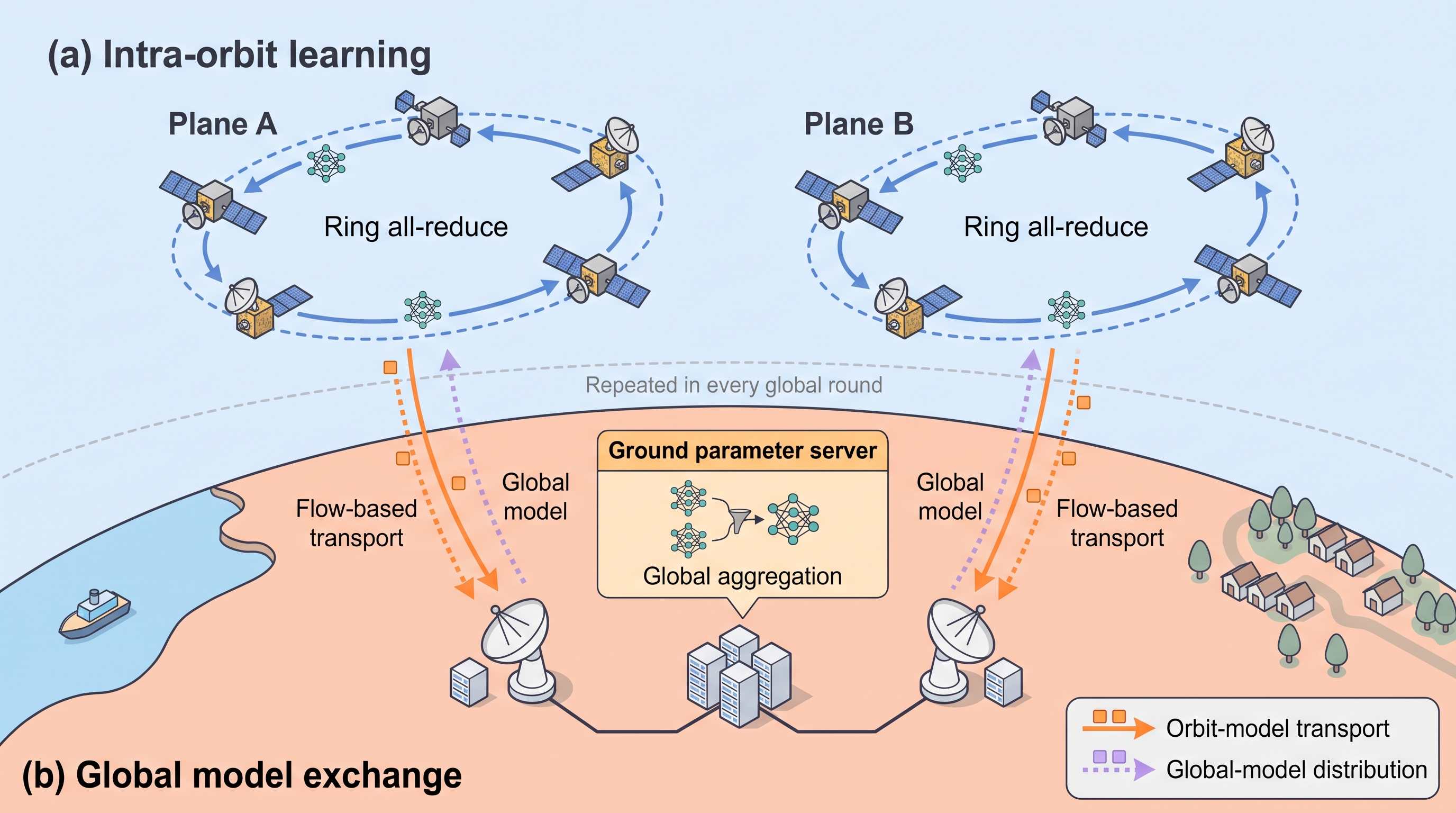}
    \caption{Hierarchical aggregation in the FedMega~\cite{shi2024fedmega}.}
    \label{fig:fedmega}
\end{figure}

When ISLs are available, model updates can be aggregated prior to traversing the substantially more intermittent satellite–ground interface, thereby converting multiple GSL transmissions into additional ISL traffic. The onboard framework of~\cite{onboard_isl_2023} exploits predictable intra-orbit connectivity to support synchronous and asynchronous training, in-network aggregation, and sparsification of orbit-level parameters; it reports a sevenfold improvement in convergence speed and a tenfold reduction in communication overhead. FedLEO introduces intra-plane model propagation and designates a single sink satellite per orbit for communication with the GS. In a 40-satellite constellation, it achieves $89.4\%$ accuracy on MNIST and $82.8\%$ on DeepGlobe road extraction within 15--22 hours, i.e., more than an order of magnitude faster than the considered baselines~\cite{fedleo2023}. Sparse incremental aggregation incorporates error-compensated top-$Q$ sparsification and demonstrates that the sequencing of operations is consequential. Applying sparsification after merging incoming updates preserves a constant per-hop communication budget, whereas sparsifying each update independently degrades efficiency along the ring because the supports selected by different satellites are nearly uncorrelated~\cite{razmi2025sparse}. FedMega (Fig.~\ref{fig:fedmega}) performs ring all-reduce within each orbit and transfers orbit-level models to the ground via a network-flow mechanism. It further provides a convergence analysis for the non-convex, non-IID setting and reports approximately $30\%$ faster convergence on Sentinel-2 land-cover classification~\cite{shi2024fedmega}.

Cluster-based hierarchical FL frameworks primarily diverge in their cluster formation and maintenance mechanisms. Edge selection and clustering strategies have been investigated for optical inter-LEO constellation networks~\cite{fello2023}. FedHC performs re-clustering via meta-learning to accommodate satellite arrivals and departures, reporting up to a $3\times$ reduction in processing time and up to a $2\times$ reduction in energy consumption relative to FedAvg~\cite{fedhc2025}. CroSatFL constructs laser-ISL-feasible clusters aligned with heterogeneous onboard CPU/GPU capabilities, omits at most one straggling client per cluster, and combines cluster-level models via randomized cross-aggregation, thereby requiring GS contact only twice per training cycle~\cite{crosatfl2026}. FL-SEC retrains orbit-level aggregated models prior to downlink and reduces onboard computational complexity through a divide-and-conquer personalization scheme; it reports convergence-time reductions approaching $30\times$ and training power consumption as low as $1.38$~W, measured on Jetson Nano hardware using real imagery~\cite{flsec2024}. Energy-efficient hierarchical collaborative learning over LEO constellations has also been examined in~\cite{luo2024hierarchical}.

ISLs can reduce GSL transfers when orbit-level aggregation can be completed within the available ISL capacity. Intra-plane ISLs are generally more tractable to exploit than inter-plane links, which are typically more intermittent. More broadly, in-network aggregation redistributes communication load within the network; it does not remove the underlying communication requirement.

\subsubsection{HAPS- and Aerial-Assisted Aggregation}
HAPS can provide a regional aggregation tier with less positional variation than LEO satellites, although satellite--HAPS visibility, payload capacity, weather, and backhaul still constrain its availability. FedHAP uses collaborative HAPS as distributed parameter servers with partial in-orbit aggregation and converges in 5--30 hours on MNIST~\cite{fedhap2022}. AsyncFLEO adds asynchronous propagation, grouping by model similarity, and staleness-aware aggregation; it reports up to $22\times$ lower convergence delay and up to $40\%$ higher accuracy in its configurations~\cite{asyncfleo2022}. NomaFedHAP adds a hybrid non-orthogonal multiple access (NOMA) and orthogonal frequency-division multiplexing (OFDM) scheme with a closed-form outage analysis for a three-shell, 60-satellite constellation, and converges within 4--12 hours against 24--72 hours for GS-based baselines~\cite{nomafedhap2024}. Huang \emph{et al.} aggregate concurrent satellite transmissions in the analog domain through over-the-air computation (AirComp) at a HAPS; they report about $30\%$ shorter convergence than synchronous alternatives in simulation, under the assumed synchronization and channel state information (CSI)~\cite{huang2024aircomp}.

The aerial tier can also coordinate terrestrial clients. FLSTRA places the server on a HAPS and jointly optimizes client selection and communication and computation resources under energy and quality-of-service (QoS) constraints, with a convergence upper bound~\cite{flstra2023}. The hierarchical design of~\cite{fl_ntn_design_2025} uses HAPS as intermediate servers for ground and LEO clients, with MEO and GEO relaying. The HAPS resource budget must enter the design explicitly, where station-keeping, payload energy, backhaul capacity, coverage overlap, and HAPS-to-HAPS synchronization can all become binding.

\subsubsection{Decentralized and Mobility-Assisted Designs}
Decentralized architectures remove the PS and let satellites exchange models directly over ISLs. The name FedLEO is used by two distinct frameworks: (i) the ground-anchored sink-scheduling scheme above~\cite{fedleo2023}, and (ii) an offloading-assisted decentralized framework that redistributes learning tasks among satellites~\cite{fedleo_tmc2023}, which we call FedLEO-offloading.

DFedSat treats stable intra-plane and lossy inter-plane exchanges differently. It models the latter as Bernoulli packet losses and introduces adaptive aggregation with self-compensation, supported by a non-convex convergence analysis~\cite{dfedsat2024}. FedRings organizes satellites into rings with spatio-temporal routing aligned to visibility windows, adaptive sparse incremental aggregation, and historical compensation for interrupted exchanges~\cite{fedrings2026}.

ALANINE combines decentralized and personalized FL for heterogeneous EO satellites. It first trains a super-resolution component to reduce differences in image resolution, then personalizes downstream models through satellite-specific masks. With pruning to limit the exchanged parameters, it reports roughly fivefold lower delay than decentralized FedAvg and gossip on EuroSAT~\cite{alanine2024}. FedOrbit forms clusters with reinforcement learning (RL), selects master satellites from visiting patterns, and lowers training energy with block-minifloat arithmetic~\cite{fedorbit2024}. FedMeld uses mobility itself as the transport mechanism, where satellites act as parameter servers that store, carry, and forward model information between geographic regions in which ground devices train. The study analyzes the inter-region mixing ratio and the round interval under strong convexity in a Starlink-like $24\times66$ constellation~\cite{fedmeld2024}, with the limitation that convergence is then tied to the orbital revisit process.

\subsubsection{NTN-Assisted Terrestrial, Hybrid, and Split Designs}
When terrestrial devices remain the clients, the non-terrestrial segment contributes connectivity, computation, or relaying. Olive Branch Learning organizes Internet of Remote Things (IoRT) devices as clients, air nodes as first-tier aggregators, and a satellite ring as the upper tier, with distribution- and location-aware node selection and a convergence analysis~\cite{fang2023obl}. Han \emph{et al.} let ground devices offload data and computation to space and air nodes that both compute and aggregate. They derive a convergence bound that accounts for heterogeneous computing power and inconsistent coverage times, and design a data-offloading optimizer with seamless handover for FL clients whose serving satellite changes~\cite{sagin_orchestration_2024}. SatFed lets terrestrial edge devices exchange personalized models peer-to-peer through the satellite during contact windows, guided by freshness-priority queues and a multigraph of similarity, connection, and computation dependencies~\cite{satfed2025}. Multi-tier designs in which UAVs, HAPS, LEO satellites, and cloud each aggregate at their own tier are proposed in~\cite{fl_ntn_design_2025,li2026cloudedgesagin}. Terrestrial clients avoid spacecraft payload constraints, but they can still be mobile, battery-limited, or intermittently connected. Serving-platform handovers, regional aggregation schedules, and satellite backhaul add coordination requirements. Data-offloading schemes also require permission to transfer the selected raw samples; their privacy limitation differs from strictly data-local federation~\cite{sagin_orchestration_2024}.

\begin{figure}[!htbp]
    \centering
    \includegraphics[width=0.8\columnwidth]{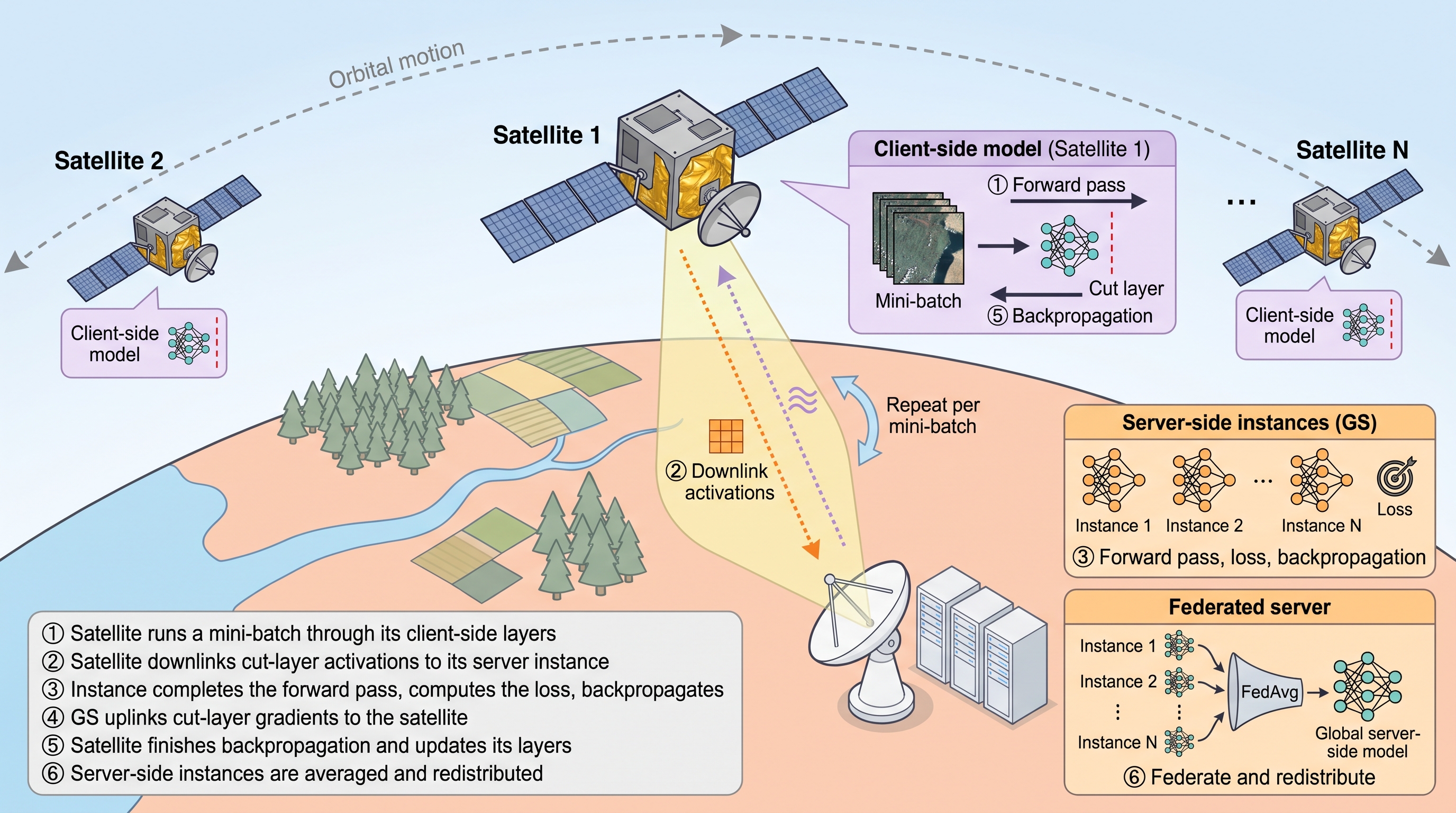}
    \caption{Hierarchical split federated learning over an NTN.}
    \label{fig:SFL}
\end{figure}

Split-federated architectures partition the model between satellites and ground (Fig.~\ref{fig:SFL}). Split-LEO places the initial segments on satellites and the rest at the GS, and jointly selects the split point and the computing allocation~\cite{wu2025splitleo}. SFL-LEO adds asynchrony through auxiliary networks that let satellites continue training while disconnected, adapts the cut layer to satellite heterogeneity, and applies staleness-aware weighting. With measured Starlink traces it reports a $6\times$ reduction in transmitted data relative to centralized training and a $56\%$ latency reduction relative to standard split learning~\cite{sflleo2025}. A split is beneficial only when the reduction in client computation and memory outweighs server contention and the activation/gradient transfers. These transfers can occur for every mini-batch, so a contact interruption may stall training even when model-level FL would continue locally~\cite{gupta2018split,thapa2022splitfed,wu2025splitleo,sflleo2025}.

\begin{table*}[!htbp]
\caption{FL-over-NTN studies, part I: ground, constellation, and HAPS aggregation}
\label{tab:flover_representative}
\centering
\scriptsize
\setlength{\tabcolsep}{2pt}
\renewcommand{\arraystretch}{1.0}
\begin{tabularx}{\textwidth}{|L{2.45cm}|L{2.5cm}|L{3.5cm}|L{2.1cm}|Y|}
\thickhline
\rowcolor{tabhead}
\textbf{Study} & \textbf{Aggregation / ISLs} & \textbf{Coordination}
& \textbf{Guarantee} & \textbf{Evaluation and data} \\
\thickhline
\grouprow{5}{Ground-anchored}
FedSat / GS scheduling~\cite{razmi2021groundassisted,razmi2022scheduling}
& GS PS; no ISLs
& Incremental async updates; orbit-predictive scheduling
& None
& 10 satellites, two Walker-delta shells (500/2000~km), one GS; MNIST, CIFAR-10 \\
FedSpace~\cite{so2022fedspace}
& GS PS (12 GSs); no ISLs
& Aggregation timing balances idleness and staleness
& None
& Orbital-edge simulation, 191 commercial satellites; real imagery \\
FedGSM~\cite{fedgsm2023}
& GS PS; no ISLs
& Async; orbit-based gradient-staleness compensation
& None
& 40 satellites / 10 orbits (500/2000~km), polar GS; CIFAR-10 \\
LEOShot~\cite{leoshot2023}
& GS PS; no ISLs
& One-shot ensemble distillation
& None
& STK, 40/5 Walker delta (500~km); MNIST, CIFAR-10 \\
FLySTacK / AutoFLSat~\cite{kim2024spaceforimprovement}
& GS PS; ISLs ---
& Autonomous FL scheduling
& None
& FLySTacK simulation; image classification \\
Space-ified FL~\cite{kim2026bringing}
& GS PS (1--13 GSs); intra-cluster ISLs
& Orbit scheduling for FedAvg, FedProx, and FedBuff
& None
& STK + Flower, 768 Walker-star configurations, up to 100 satellites; FEMNIST \\
Energy-aware scheduler~\cite{energyaware2024globecom}
& GS PS (2 GSs); no ISLs
& Sync; sunlight/eclipse training schedule
& Scheduler convergence
& 20 Starlink satellites, 96~h; no learning task \\
\hline
\grouprow{5}{Constellation-internal / hierarchical}
On-board ISL FL~\cite{onboard_isl_2023}
& GS or LEO PS; intra-plane ISLs
& Sync/async; incremental in-orbit aggregation and sparsification
& None
& SGP4, 40/5 Walker delta/star (2000~km); MNIST, CIFAR-10 \\
FedLEO~\cite{fedleo2023}
& GS PS; intra-plane propagation
& Sink-satellite scheduling
& None
& STK, 40/5 (1500~km); MNIST, CIFAR-10, DeepGlobe \\
FedMega~\cite{shi2024fedmega}
& GS PS (6 GSs); intra-orbit rings
& Ring all-reduce per orbit; flow-based GSL transport
& Non-convex stationarity; $\mathcal{O}(1/\sqrt{KETR})$ plus remainders
& 80/4 and 300/6 Walker delta (500~km); Sentinel-2 land cover, nighttime light, synthetic data \\
Sparse incremental aggr.~\cite{razmi2025sparse}
& GS PS; intra-plane ring
& Sync; top-$Q$ with ring error feedback
& None
& 40/5 Walker star (2000~km); MNIST \\
FedHC~\cite{fedhc2025}
& Cluster heads then GS; intra-cluster ISLs
& Two-stage hierarchy; meta-learning for reclustering
& None
& Orbital-motion testbed (1300~km, $53^\circ$); MNIST, CIFAR-10 \\
CroSatFL~\cite{crosatfl2026}
& Orbit clusters then GS twice per cycle; intra-cluster laser ISLs
& Skip-one straggler rule; random-$k$ cross-aggregation
& ---
& Walker delta with end-to-end energy model \\
FL-SEC~\cite{flsec2024}
& Per orbit then GS; intra-orbit ISLs
& Personalized divide-and-conquer training; per-orbit retraining
& None
& Real satellite imagery; Jetson Nano training-energy measurements \\
\hline
\grouprow{5}{HAPS-assisted}
FedHAP~\cite{fedhap2022}
& 1--2 HAPS PS; intra-orbit ISLs
& Sync; partial in-orbit aggregation
& None
& 40/5 Walker delta (2000~km, $80^\circ$); MNIST \\
AsyncFLEO~\cite{asyncfleo2022}
& 1--2 HAPS PS; intra-orbit ISLs
& Async grouping; staleness discount
& None
& TLE-based, 40/5 (2000~km); MNIST, CIFAR-10 \\
NomaFedHAP~\cite{nomafedhap2024}
& 1--3 HAPS PS; intra-orbit ISLs
& Outage-aware NOMA--OFDM access
& Strongly convex, $\mathcal{O}(1/|\mathcal{B}|)$; outage analysis
& 60 satellites / 3 shells (500--1500~km); MNIST, CIFAR-10/100, DeepGlobe \\
AirComp async FL~\cite{huang2024aircomp}
& HAPS PS; ISLs ---
& Async over-the-air aggregation
& ---
& Simulation; $\approx30\%$ shorter convergence time than sync FL \\
FLSTRA~\cite{flstra2023}
& HAPS PS, ground clients; no ISLs
& Joint client selection and resource allocation
& Convergence upper bound
& Simulation against terrestrial benchmarks \\
\thickhline
\end{tabularx}
\tabnote{``---'' marks an unresolved detail. Table~\ref{tab:convergence}
details FedMega's intra-/inter-orbit heterogeneity terms.
PS: parameter server; TLE: two-line element set;
SGP4: simplified general perturbations propagator; STK: Systems Tool Kit.}
\end{table*}

\begin{table*}[!htbp]
\caption{FL-over-NTN studies, part II: decentralized, hybrid, and resource-adaptive designs}
\label{tab:flover_representative_b}
\centering
\scriptsize
\setlength{\tabcolsep}{2pt}
\renewcommand{\arraystretch}{1.0}
\begin{tabularx}{\textwidth}{|L{2.45cm}|L{2.5cm}|L{3.5cm}|L{2.1cm}|Y|}
\thickhline
\rowcolor{tabhead}
\textbf{Study} & \textbf{Aggregation / ISLs} & \textbf{Coordination}
& \textbf{Guarantee} & \textbf{Evaluation and data} \\
\thickhline
\grouprow{5}{Decentralized / mobility-assisted}
DFedSat~\cite{dfedsat2024}
& 2-D torus gossip; lossy intra-/inter-plane ISLs
& Adaptive aggregation with self-compensation
& Sublinear (non-convex); depends on spectral gap and loss probability
& Graph model with Bernoulli losses \\
FedLEO-offloading~\cite{fedleo_tmc2023}
& No PS; ISLs
& Decentralized aggregation and compute offloading
& --- & --- \\
ALANINE~\cite{alanine2024}
& No PS; intra-/inter-plane ISLs
& Personalized masks; decentralized super-resolution; pruning
& None
& 50/5 Walker star (330~km); EuroSAT \\
FedOrbit~\cite{fedorbit2024}
& Cluster master; intra-cluster ISLs
& RL clustering; block-minifloat training
& ---
& Walker-delta configurations; several datasets \\
FedRings~\cite{fedrings2026}
& No PS; ring ISLs
& Link-aware scheduling; sparse incremental aggregation; historical compensation
& Formal bound not summarized
& STK Walker star; EuroSAT, So2Sat, DeepGlobe; reported IID partitions \\
FedMeld~\cite{fedmeld2024}
& Mobile satellite PSs, ground clients; no ISLs
& Store-carry-forward mixing across regions
& Strongly convex, $\mathcal{O}(1/R)$ with mixing factor
& Starlink-like $24\times66$; 40 ground devices; MNIST, CIFAR-10 \\
\hline
\grouprow{5}{NTN-assisted terrestrial / hybrid}
Olive Branch Learning~\cite{fang2023obl}
& Air nodes then satellite ISL ring; ground clients
& Hierarchical selection by data distribution and location
& Convergence analysis
& Simulation \\
SAGIN FL orchestration~\cite{sagin_orchestration_2024}
& Space/air aggregators, ground clients; ISL handover
& Adaptive offloading and client handover
& Non-convex stationarity bound
& MATLAB Walker star (80 satellites, 5 orbits, 800~km); 5 air nodes, 50 clients; MNIST, Fashion-MNIST, CIFAR-10 \\
SatFed~\cite{satfed2025}
& Ground PS and satellite peer relay; no ISLs
& Freshness-priority queues; multigraph dependencies
& None
& 20 satellites / 10 orbits; measured 100/10~Mbps links; Fashion-MNIST, CIFAR-100 \\
\hline
\grouprow{5}{Resource-adaptive / split}
FedSN~\cite{fedsn2023}
& GS PS; no ISLs
& Pseudo-synchronous sub-structure training
& None
& 24 satellites / 3 orbits; Starlink rate traces, outages emulated on implemented clients; GBSense, EuroSAT \\
SatelliteFL~\cite{yang2024satellitefl}
& GS PS; no ISLs
& Progressive block quantization
& Learning bound not summarized
& FedML + cote contacts (191 satellites, 12 GSs); non-IID fMoW/LSUN; Jetson profile \\
Split-LEO~\cite{wu2025splitleo}
& Split FL at GS; no ISLs
& Split point and compute allocation
& Delay optimization; learning bound not verified
& Split-training simulation; constellation and datasets not verified \\
SFL-LEO~\cite{sflleo2025}
& Split FL at GS; no ISLs
& Async; auxiliary networks during outages
& None
& 20 satellites (550/1100~km), Starlink traces; CIFAR-10, remote-sensing imagery \\
\thickhline
\end{tabularx}
\end{table*}

\subsection{Communication-Efficient Model Transport}
\label{sec:flover_comm}

The cost of model transport depends on payload size, the route taken, and the capacity reserved for learning traffic. Let $L_{k,t}$ be client $k$'s encoded update size and $\mathcal{P}_{k,t}$ its route during contact interval $m$. When the complete update uses every link on that route within the interval, a necessary capacity condition is
\begin{equation}
\label{eq:flover_link_feasibility}
\sum_{k:\,(i,j)\in\mathcal{P}_{k,t}} L_{k,t}\leq C_{ij,m},\qquad \forall (i,j)\in\mathcal{E}(m),
\end{equation}
where $C_{ij,m}$ is the usable contact capacity of~\eqref{eq:contactcapacity}. The condition is necessary but not sufficient for a multi-hop transfer, where ordering, buffering, and time-respecting reachability must also hold. If updates are fragmented across contacts, the constraint applies to the bytes allocated to each contact rather than to the entire update. A comparison should state whether interrupted transfers are resumed, discarded, or forwarded, and should count the corresponding headers, retransmissions, and acknowledgments.

At the \emph{topology level}, aggregation before a bottleneck reduces repeated transmissions. If $K_o$ satellites in a plane each produce an update of size $L$, orbit-level aggregation can reduce the GSL payload from about $K_oL$ to $L$, at the cost of ISL transfers and onboard aggregation. Intra-orbit propagation, ring aggregation, and sink scheduling exploit this trade-off~\cite{onboard_isl_2023,fedleo2023,shi2024fedmega}. The gain depends on ISL capacity and on finishing aggregation before the selected satellite's GSL window closes. GSL and ISL traffic should be reported separately.

\begin{figure}[!htbp]
    \centering
    \includegraphics[width=0.8\columnwidth]{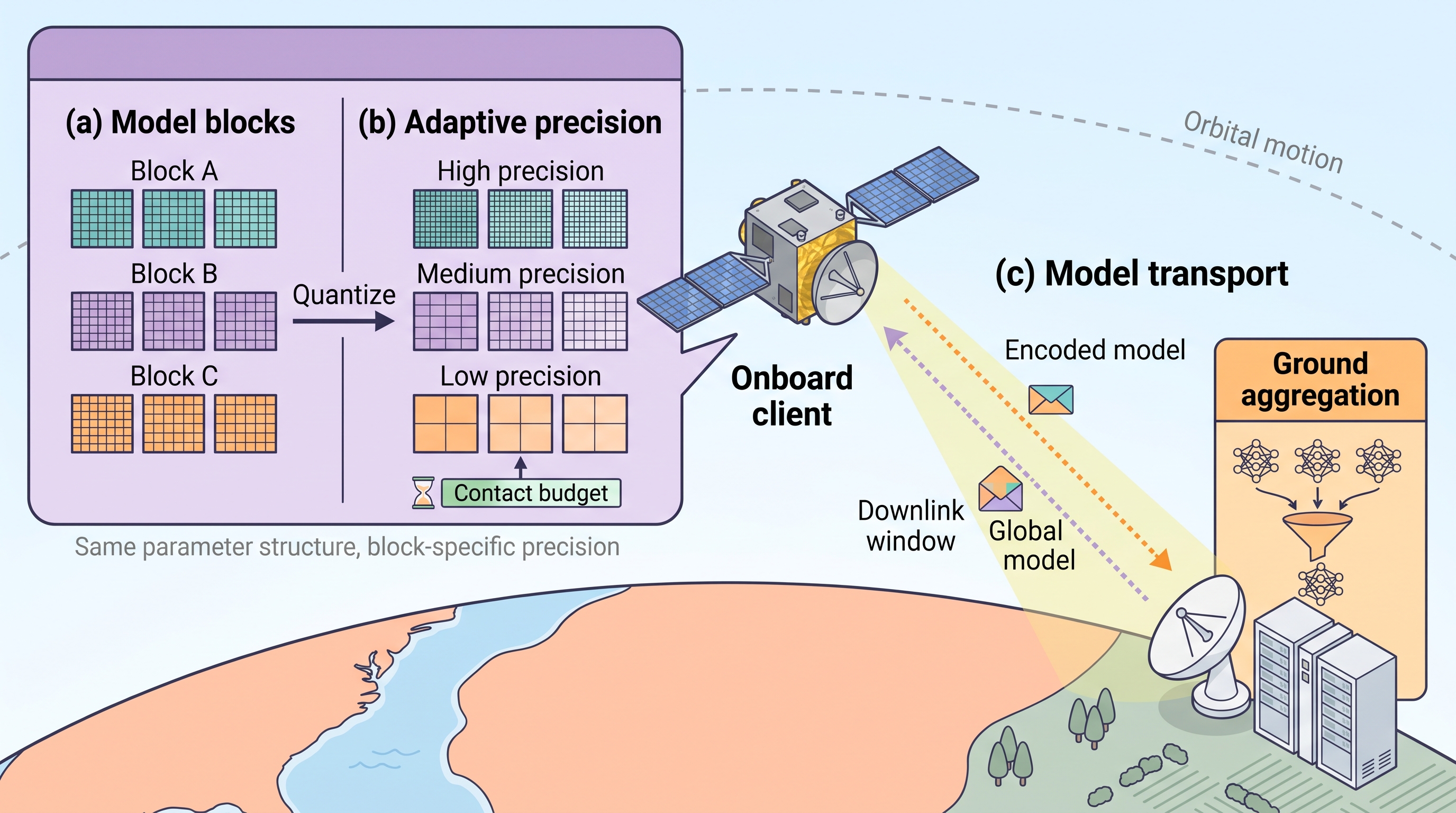}
    \caption{Block-wise adaptive precision in the SatelliteFL style~\cite{yang2024satellitefl}.}
    \label{fig:quant}
\end{figure}

At the \emph{representation level}, quantization reduces bits per parameter, while sparsification, pruning, and partial-model exchange reduce the transmitted parameter set~\cite{konecny2016strategies,alistarh2017qsgd,lin2018dgc}. Compression can introduce bias; error feedback carries the omitted component into later updates under the assumptions of the underlying optimizer~\cite{karimireddy2019errorfeedback}. SatelliteFL selects block-specific bit widths under a connection-window constraint (Fig.~\ref{fig:quant})~\cite{yang2024satellitefl}. Its FedML implementation couples training to cote-generated contacts for 191 satellites and 12 GSs, using fMoW and LSUN with non-IID partitions. The onboard ISL framework sparsifies orbit-level aggregates~\cite{onboard_isl_2023}, and sparse incremental aggregation explains why the order of merging and sparsifying matters along a ring~\cite{razmi2025sparse}. ALANINE prunes decentralized exchanges~\cite{alanine2024}; FedLTN-CubeSat exchanges a small differentiable logic layer of about 10~KB per round~\cite{fedltn2026}; and FedSN trains resource-compatible substructures~\cite{fedsn2023}. These mechanisms should be compared on the same learning target, because smaller messages may require additional rounds or omit information that particular clients need.

At the \emph{access and routing level}, NomaFedHAP connects hybrid NOMA--OFDM access to outage-dependent participation~\cite{nomafedhap2024}, and FedMega schedules model portions through a network-flow formulation~\cite{shi2024fedmega}. AirComp aggregates concurrently transmitted analog updates at a HAPS~\cite{huang2024aircomp}; a dual-layer over-the-air design extends the approach to LEO networks~\cite{otafl_leo_2026}. Such results depend on the assumed channel-estimation accuracy, synchronization, power control, and noise. Their savings do not transfer directly to packet-based links and are not flight validation.

Two metrics are needed together: (i) the total traffic $B_\epsilon^{x}$ over link class $x\in\{\mathrm{GSL},\mathrm{ISL}\}$ to reach a specified learning target, and (ii) the corresponding elapsed time $T_\epsilon$. A method that reduces bits per round may still increase total traffic, and a compact update helps only if it fits an available contact or frees capacity for mission traffic. Centralized ground training remains a baseline where permitted, because repeatedly exchanging a large model can cost more than transferring the raw dataset once.

\subsection{Contact-Aware Synchronization, Scheduling, and Client Selection}
\label{sec:flover_sched}

Ephemerides make visibility opportunities predictable, but usable capacity, client completion, and delivery remain uncertain. A synchronous barrier must therefore be defined by its \emph{aggregation trigger}, not by the last update that happened to arrive. Let $s_t$ be the round start, $d_t$ its deadline, $a_{k,t}$ the timestamp at which an admissible update from client $k$ is completely received, and $Q_t\in\{1,\ldots,|\mathcal{S}_t|\}$ the required number of updates. We set $a_{k,t}=\infty$ for a failed transfer and denote the $Q_t$th smallest arrival timestamp by $a_{(Q_t),t}$. A deadline-or-quorum policy uses
\begin{equation}
\label{eq:flover_round_duration}
\begin{aligned}
u_t &= \min\{d_t,a_{(Q_t),t}\},\\
T_t^{\mathrm{round}} &= u_t-s_t+c_t^{\mathrm{agg}}+c_t^{\mathrm{dist}}.
\end{aligned}
\end{equation}
Here $c_t^{\mathrm{dist}}$ is the time reserved for distributing the resulting model before the next round begins. Each $a_{k,t}$ already includes initial model delivery, local training, route waiting, and upload, so these costs are not added twice. Fully synchronous completion uses $Q_t=|\mathcal{S}_t|$; a finite deadline permits partial participation. If no valid update has arrived by $u_t$, the server retains its model and follows an explicit retry or rescheduling rule. The expression assumes a serialized aggregation and distribution phase; overlapping protocols require an event-level implementation.

For asynchronous coordination, let $v_{k,t}$ be the global version downloaded by a client and $\boldsymbol{u}_{k,t}$ the model it returns at server event $t$. Its version staleness is $\tau_{k,t}=t-v_{k,t}$. FedAsync combines the current server model with an arriving client model~\cite{xie2019fedasync}:
\begin{equation}
\label{eq:flover_async}
\boldsymbol{w}^{t+1}=(1-\gamma_{k,t})\boldsymbol{w}^{t}
+\gamma_{k,t}\boldsymbol{u}_{k,t},\qquad
\gamma_{k,t}=\gamma_0s(\tau_{k,t}),
\end{equation}
where $0<\gamma_0\leq1$ and $s(\cdot)\in(0,1]$ is a non-increasing staleness function. The coefficient is not normalized to one for a single arrival, so stale models keep a smaller influence. If the client instead sends a delta $\Delta\boldsymbol{w}_{k,t}=\boldsymbol{u}_{k,t}-\boldsymbol{w}^{v_{k,t}}$, the server must account for that stale reference model. Adding this delta to $\boldsymbol{w}^{t}$ is a different update rule and should not be described as the model interpolation in~\eqref{eq:flover_async}.

\begin{figure}[!htbp]
    \centering
    \includegraphics[width=0.45\textwidth]{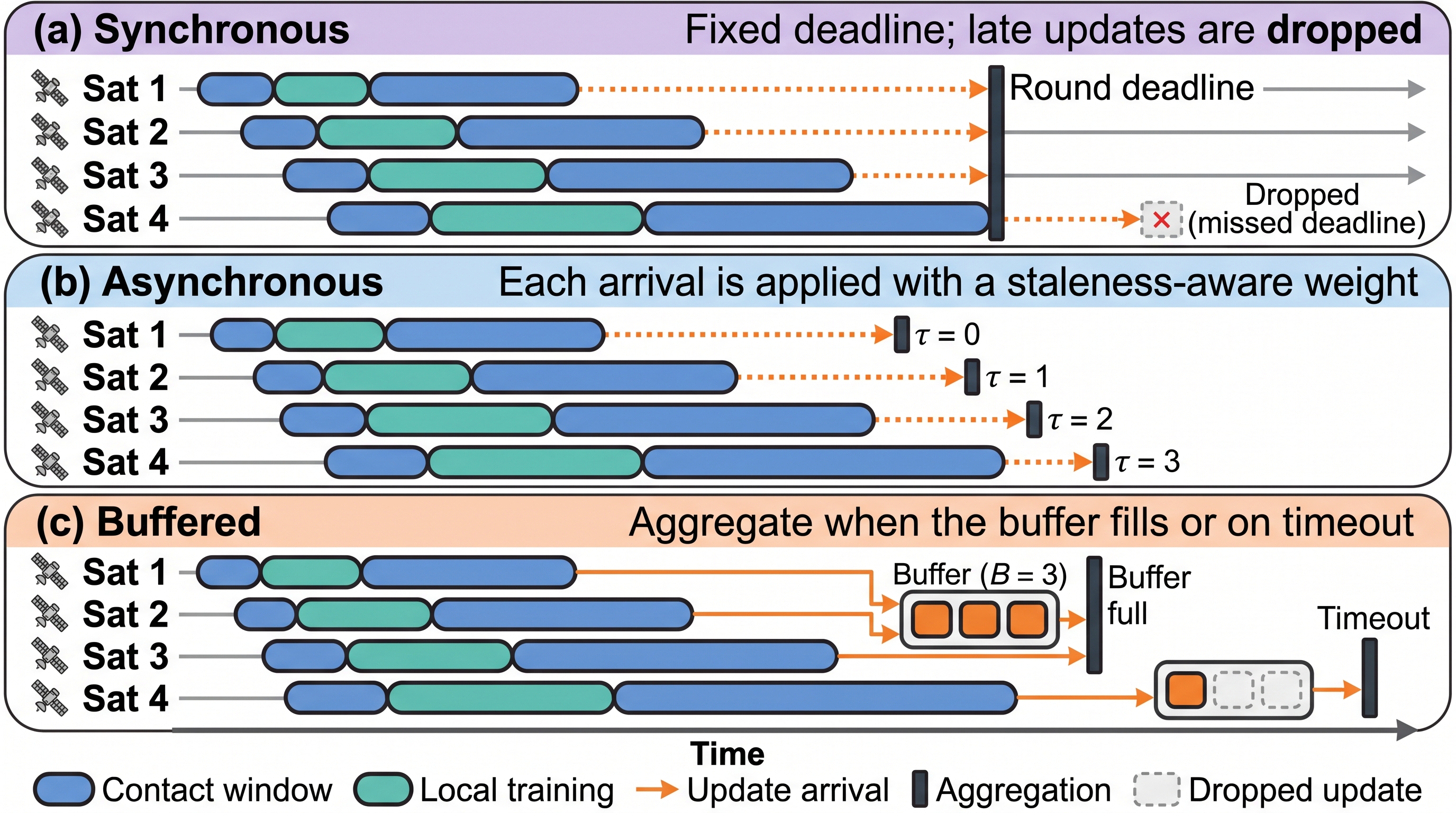}
    \caption{Synchronous, asynchronous, and buffered coordination under the same intermittent contact plan.}
    \label{fig:roundtimelines}
\end{figure}

Version age alone does not measure the usefulness of an update, where equally old models can cover different regions, sensors, or classes. FedSat exploits quasi-periodic visiting patterns through incremental updates~\cite{razmi2021groundassisted}, and FedGSM compensates staleness using progress across consecutive client rounds~\cite{fedgsm2023}. Buffered aggregation is a separate type, for example, FedBuff collects multiple updates before a server step and provides a convergence analysis under its stated sampling and delay assumptions~\cite{nguyen2022fedbuff}. NTN adaptations include AsyncFLEO's grouping and staleness-aware aggregation~\cite{asyncfleo2022}, FedSN's pseudo-synchronous sub-model fusion~\cite{fedsn2023}, and buffer sizing against scheduled contacts in the space-ified framework~\cite{kim2026bringing}. Fig.~\ref{fig:roundtimelines} compares the three disciplines on one illustrative contact plan.

A scheduler must resolve three coupled questions: (i) \emph{when} to aggregate, which FedSpace optimizes explicitly~\cite{so2022fedspace}; (ii) \emph{which clients} participate, decided from predicted GS contacts in~\cite{razmi2022scheduling}, from model-contribution or client-affinity metrics in~\cite{wu2024clientselection}, and jointly with handover and data offloading in~\cite{sagin_orchestration_2024}; and (iii) \emph{which path} carries each update, which hierarchical and ISL-enabled architectures co-design with sink-satellite selection and routing~\cite{fedleo2023,shi2024fedmega,fedrings2026}. The objective is to choose the participant set and the aggregation times that minimize the wall-clock time $T_\epsilon$ to a learning target, subject to contact capacity, onboard processing, memory, energy, deadlines, and statistical coverage. The coverage constraint is frequently underemphasized, where optimizing only for contact latency can systematically favor satellites with frequent GS visibility, and when their data differ from those of rarely scheduled clients, the selection itself induces statistical bias. Potential mitigation strategies include participation quotas, region- or sensor-aware selection, and importance weighting when inclusion probabilities are known and strictly positive; each should be evaluated for the additional waiting time, energy, or estimator variance it may incur.

\subsection{Onboard Computation and Energy Management}
\label{sec:flover_resource}

The energy a client spends per step is the sum of computation energy, transmit and receive energy on the GSL, and ISL energy, bounded by the platform's available energy, thermal envelope, memory, and mission priorities. Compressing an update saves radio energy but costs computation; hierarchical aggregation saves GSL energy but adds ISL reception, transmission, and aggregation. Orbital edge computing motivates processing sensor data at the source~\cite{denby2020oec}. The studies in Tables~\ref{tab:flover_representative} and~\ref{tab:flover_representative_b} use modeled resources or terrestrial measurements for their energy comparisons.

Resource-adaptive designs address different bottlenecks. FedSN adapts the trained substructure to each satellite's resources~\cite{fedsn2023}. Split-LEO and SFL-LEO move part of the training to the ground and optimize the split point~\cite{wu2025splitleo,sflleo2025}. FedOrbit reduces ground dependence through clustering and master-satellite selection and lowers arithmetic energy with block-minifloat training; it reports a $3.5\times$ energy-efficiency gain over FP32 and $5\times$ shorter training than the evaluated centralized FL baseline~\cite{fedorbit2024}. CroSatFL moves all intermediate aggregation into orbit and reports roughly $6\times$ lower GS transmission energy under an explicit CPU/GPU/laser-ISL energy model~\cite{crosatfl2026}. FedHC reports up to $2\times$ lower energy than FedAvg through clustered aggregation~\cite{fedhc2025}, and FL-SEC measures about $1.4$~W of training power on Jetson Nano hardware~\cite{flsec2024}.

Low-precision training, sub-model training, splitting, clustered aggregation, and offloading shift the balance among computation, storage, and communication. Their benefit depends on which resource binds and on whether the relocated workload is counted. For solar-powered satellites, sunlight and eclipse carry different battery costs. The scheduler of~\cite{energyaware2024globecom} shifts FL computation accordingly and reports more than a threefold increase in modeled battery lifetime without lengthening the evaluated training schedule. This suggests co-scheduling FL with illumination, payload acquisition, attitude control, and downlink commitments, and reporting depth of discharge and thermal cycles alongside average energy.

\subsection{System and Data Heterogeneity}
\label{sec:flover_hetero}

Heterogeneity spans \emph{system resources} (processors, memory, battery state, accelerators, payload workload), \emph{network conditions} (contact duration, routing position, capacity, revisit frequency), \emph{data} (coverage, season, sensor modality, resolution, sample counts), \emph{time} (new classes, disasters, degradation, mission phases), and \emph{administration} (objectives, model versions, security policies, permitted exchanges across operators)~\cite{hartmann2024heterogeneity}. These dimensions can be coupled: orbit and payload determine what is observed, while orbit and gateway placement also affect when the contribution arrives. The coupling must be present in the evaluated client partition; it does not follow from orbital mobility alone.

General FL methods provide useful reference mechanisms. FedProx limits local drift with a proximal term~\cite{li2020fedprox}; SCAFFOLD corrects client drift with control variates~\cite{karimireddy2020scaffold}; FedNova normalizes heterogeneous local work to address objective inconsistency~\cite{wang2020fednova}. Their guarantees do not automatically cover contact-dependent sampling or the prolonged loss of entire regions, so they are baselines rather than substitutes for an NTN availability model. Control variates and optimizer state also add storage and transport costs that an onboard comparison should include.

NTN-specific methods adapt the model and the aggregation structure. FedSN assigns resource-compatible substructures and compensates staleness through pseudo-synchronous aggregation~\cite{fedsn2023}. FedMega distinguishes intra- and inter-orbit gradient dissimilarity~\cite{shi2024fedmega}, and spectral clustering groups satellites by the structure of their non-IID imagery~\cite{zou2025towards}. ALANINE learns a super-resolution component before personalization~\cite{alanine2024}; SatFed selects peer exchanges from similarity, connection, and computation relations~\cite{satfed2025}; MLFCIL addresses class-incremental learning as mission classes change~\cite{mlfcil2026}; and semi-supervised hierarchical clustering addresses limited labels~\cite{semisup_fl_sat_2025}. These designs connect to clustered FL~\cite{sattler2020clustered,ghosh2020ifca} and personalized optimization~\cite{fallah2020perfedavg}. Their operational value depends on how clusters persist through contact changes and on how client-specific components are deployed.

A global model, a collection of cluster models, and personalized models solve different objectives, so evaluation should report the intended deployment policy, storage cost, client coverage, and the performance of rarely participating clients. Generic label-skew experiments remain useful for controlled comparisons~\cite{onboard_isl_2023,fedgsm2023,leoshot2023}, but a Dirichlet partition alone does not reproduce geographic or sensor-dependent availability. EO studies offer complementary tasks and partitions~\cite{so2022fedspace,shi2024fedmega,fedleo2023,nomafedhap2024,flsec2024,fedsn2023,alanine2024,zou2025towards}, and their allocation rules deserve individual inspection. For example, FedRings uses EO datasets but states IID client partitions~\cite{fedrings2026}. Region-, time-, and sensor-based holdouts and worst-client scores reveal whether faster federation also broadens useful coverage.

\subsection{Convergence Guarantees under Intermittent Participation}
\label{sec:flover_conv}

A convergence claim must specify the optimized objective, the stationarity or optimality measure, and the unit in which progress is counted. Classical FL targets~\eqref{eq:global} with intended weights $p_k$, whereas intermittent delivery changes the contributions admitted at server event $t$. An instantaneous weighting proxy is
\begin{equation}
\label{eq:flover_effective_objective}
\widetilde{F}_t(\boldsymbol{w})=\sum_{k=1}^{K}\mathbf{1}\{k\in\mathcal{R}_t\}\,q_{k,t}F_k(\boldsymbol{w}),
\end{equation}
where the nonnegative admitted-client weights sum to one for a nonempty received set. The expression exposes selection and delivery bias, but it is not an exact objective for an arbitrary asynchronous algorithm. Stale gradients, unequal local work, and personalized components add further effects. Persistent mismatch between intended and effective weights can change the optimization target~\cite{wang2020fednova}. Equal long-run participation is also insufficient when update magnitudes, local-step counts, or staleness weights differ. Claims of convergence to~\eqref{eq:global} therefore need explicit sampling and weighting assumptions.

Table~\ref{tab:convergence} summarizes reported guarantees. FedMega's corollary bounds the \emph{minimum expected squared gradient norm} over global and intra-orbit iterates~\cite{shi2024fedmega}. Its leading term is $\mathcal{O}((1+\sigma^2)/\sqrt{KETR})$, with additional terms that depend on orbit count, heterogeneity, and the local/intra-orbit schedule. The prescribed step size must satisfy the theorem's stability limits, and the leading-term speed-up applies only while the remainder terms stay controlled. Increasing $E$ or $T$ without restriction can increase drift; a round-count improvement is not an unconditional wall-clock speed-up.

Other analyses encode different bottlenecks. DFedSat incorporates the spectral properties of the ISL mixing matrix and the inter-plane packet-success probability~\cite{dfedsat2024}. FedMeld's strongly convex analysis includes inter-region mixing and restrictions on the round interval~\cite{fedmeld2024}. NomaFedHAP links its bound to outage-dependent successful participation~\cite{nomafedhap2024}. FLSTRA, Olive Branch Learning, and SAGIN orchestration use convergence bounds to guide resource allocation, participant selection, or offloading~\cite{flstra2023,fang2023obl,sagin_orchestration_2024}. These results cannot be ranked by big-$\mathcal{O}$ notation alone, where strong convexity, non-convex stationarity, communication rounds, and local gradient evaluations describe different guarantees.

FedAsync and FedBuff supply reference asynchronous analyses under their own bounded-delay and sampling assumptions~\cite{xie2019fedasync,nguyen2022fedbuff}; SCAFFOLD and FedNova explain drift and unequal-local-work effects~\cite{karimireddy2020scaffold,wang2020fednova}. Transferring these results to NTN requires a justified contact process, time-respecting delivery, the resulting staleness distribution, and a link between inclusion probabilities and local data, and the summarized satellite analyses do not jointly establish all of these properties for arbitrary geographic participation. Empirical scheduling results such as FedSpace and space-ified FL address elapsed time directly~\cite{so2022fedspace,kim2026bringing} but do not replace an objective-consistent convergence proof. Both categories of evidence are required: (i) demonstrated progress toward a specified learning objective and (ii) the temporal, network-traffic, and resource expenditures associated with acquiring that evidence.

\begin{table*}[!htbp]
\caption{Analytical guarantees in selected FL-over-NTN studies}
\label{tab:convergence}
\centering
\scriptsize
\setlength{\tabcolsep}{2pt}
\renewcommand{\arraystretch}{1.0}
\begin{tabularx}{\textwidth}{|L{2.05cm}|L{2.5cm}|L{3.6cm}|L{3.2cm}|Y|}
\thickhline
\rowcolor{tabhead}
\textbf{Study} & \textbf{Setting} & \textbf{Assumptions}
& \textbf{Rate / bound} & \textbf{NTN dependence} \\
\thickhline
FedMega~\cite{shi2024fedmega}
& Local SGD, intra-orbit ring all-reduce, GSL aggregation
& Smooth, lower-bounded non-convex objective; unbiased gradients with bounded variance; bounded intra-/inter-orbit dissimilarity; step-size limits
& Min.\ expected squared gradient norm; leading
  $\mathcal{O}((1+\sigma^2)/\sqrt{KETR})$ plus schedule and heterogeneity terms
& Orbit and intra-orbit aggregation counts; intra-/inter-orbit heterogeneity; regime-dependent speed-up \\
\hline
DFedSat~\cite{dfedsat2024}
& 2-D torus gossip with lossy inter-plane ISLs
& Smooth non-convex objectives; bounded local and global gradient variance; doubly stochastic mixing
& Sublinear; asymptotically matches reliable decentralized FL
& ISL mixing spectral gap; inter-plane packet-success probability \\
\hline
FedMeld~\cite{fedmeld2024}
& Satellite store-carry-forward mixing across regions
& $L$-smooth, $\mu$-strongly convex objective; unbiased gradients with bounded variance; bounded gradient norm
& $\mathcal{O}(1/R)$ with a factor depending on the inter-region mixing ratio
& Mixing ratio and orbital revisit interval; validity requires an upper limit on the interval \\
\hline
NomaFedHAP~\cite{nomafedhap2024}
& HAPS aggregation; NOMA--OFDM uplink
& $\Lambda$-smooth, $\rho$-strongly convex objective; bounded variance and gradients
& Optimality gap $\mathcal{O}(1/|\mathcal{B}|)$
& Per-shell outage probabilities govern participation \\
\hline
FLSTRA~\cite{flstra2023}
& HAPS server and ground clients; joint selection and allocation
& Smooth, strongly convex local losses; local-accuracy and step-size conditions
& Proposed selection and allocation algorithm minimizes a convergence upper bound
& Client selection and uplink/downlink resource allocation \\
\hline
Olive Branch Learning~\cite{fang2023obl}
& Ground clients, air aggregators, satellite ring
& Model-specific assumptions (see source)
& Convergence analysis motivates node selection
& Class distributions and locations of air aggregators \\
\hline
SAGIN FL orchestration~\cite{sagin_orchestration_2024}
& Ground clients offload to space/air aggregators with handover
& Smooth non-convex losses; unbiased gradients with bounded variance; round-dependent gradient dissimilarity; step-size limits
& Weighted-average expected squared gradient norm bound with offloading-dependent weights and heterogeneity
& Serving-satellite coverage time and fraction of data offloaded \\
\thickhline
\end{tabularx}
\tabnote{Each rate uses the original study's assumptions and optimization metric.
For FedMega, $K$ is the satellite count, $E$ the local steps,
$T$ the intra-orbit aggregations, $R$ the global rounds, and
$\sigma^2$ the variance bound.}
\end{table*}

\subsection{Architecture Comparison and Selection}
\label{sec:flover_compare}

The five placements discussed above pursue one goal, training to a target under contact, energy, and trust constraints, but they distribute communication, staleness, and trust differently. Table~\ref{tab:flover_compare} compares them dimension by dimension, using only properties established in the preceding subsections. The right placement is not fixed. It depends on whether the constellation has usable ISLs and regenerative payloads, on how often clients see a gateway, on which entity may be trusted to aggregate, and on whether the full model fits the client platform.

\begin{table*}[!htbp]
\caption{Aggregation architectures for FL over NTN}
\label{tab:flover_compare}
\centering
\scriptsize
\setlength{\tabcolsep}{2pt}
\renewcommand{\arraystretch}{1.0}
\begin{tabularx}{\textwidth}{|L{1.8cm}|Y|Y|Y|Y|Y|}
\thickhline
\rowcolor{tabhead}
\textbf{Dimension} & \textbf{Ground-anchored}
& \textbf{Constellation / hierarchical}
& \textbf{HAPS / aerial}
& \textbf{Decentralized / mobility-assisted}
& \textbf{Split-federated} \\
\thickhline
\textbf{Aggregation}
& GS or cloud PS
& Sink, orbit ring, or cluster head, then GS
& One or more regional HAPS PSs
& ISL gossip or mobile satellite PSs for store-carry-forward
& Server layers at GS or HAPS; client layers onboard \\
\hline
\textbf{Bottleneck}
& GSL contact each round
& ISL capacity and sink's GSL window
& Satellite--HAPS visibility and HAPS backhaul
& Inter-plane ISL losses or orbital revisit interval
& Activation and gradient exchange per mini-batch \\
\hline
\textbf{GS dependence}
& High; GSL each round
& Reduced; few contacts per orbit or cycle
& Reduced; HAPS acts as PS
& Low; models exported as needed
& High for a GS server; auxiliary networks can bridge outages \\
\hline
\textbf{Staleness}
& Wait for next contact
& Intra-orbit aggregation schedule
& HAPS aggregation schedule
& Mixing quality and revisit interval
& Disconnection between cut-layer exchanges \\
\hline
\textbf{Trust boundary}
& Ground PS operator
& Sink and cluster-head aggregators
& HAPS aggregator
& Peers or mobile PSs; gossip has no central validator
& Trusted server receives activations and returns gradients \\
\hline
\textbf{Onboard needs}
& Local training
& Regenerative processing, ISLs, aggregation memory
& Local training; HAPS payload and energy
& ISL transceivers and peer aggregation for gossip
& Compute and memory for client layers \\
\hline
\textbf{Reported gains}
& $38.6\%$ shorter training~\cite{so2022fedspace};
  months to days~\cite{kim2026bringing}
& $7\times$ convergence speed-up and $10\times$ less traffic~\cite{onboard_isl_2023};
  $\approx30\%$~\cite{shi2024fedmega}
& 4--12~h vs.\ 24--72~h~\cite{nomafedhap2024};
  up to $22\times$~\cite{asyncfleo2022}
& $\approx5\times$ lower delay~\cite{alanine2024}
& $6\times$ less data vs.\ centralized learning;
  $56\%$ lower latency vs.\ split learning~\cite{sflleo2025} \\
\hline
\textbf{Suited setting}
& No operational ISLs; ground authorization required
& Intra-plane ISLs and regenerative payloads
& Regional federations with terrestrial clients under HAPS coverage
& Connected ISL meshes; loss compensation for inter-plane links~\cite{dfedsat2024}
& Satellites unable to host the full model \\
\thickhline
\end{tabularx}
\tabnote{Each gain uses the original study's baseline, task, and
constellation. See Tables~\ref{tab:flover_representative}
and~\ref{tab:flover_representative_b} for evaluation settings.}
\end{table*}

Ground anchoring constitutes the default strategy in scenarios where the constellation lacks operational ISLs or where mission constraints mandate ground-based verification prior to model deployment. Constellation-internal aggregation becomes advantageous once intra-plane ISLs and regenerative processing are available and the GSL is the dominant bottleneck; the achievable benefit is contingent on completing orbit-level aggregation before closure of the sink’s contact window. HAPS–assisted aggregation is well suited to regional federations and terrestrial clients, where quasi-stationary coverage reduces inter-exchange latency, provided that the HAPS payload capabilities, backhaul capacity, and its role within the overall trust architecture are explicitly incorporated. Decentralized architectures are appropriate for dense ISL meshes in which no individual satellite must be assumed more trustworthy than its peers; their convergence properties depend on graph connectivity and mixing efficiency, such that lossy inter-plane links or recurrent network partitions necessitate compensation mechanisms of the type introduced by DFedSat. Split-federated training is indicated for platforms unable to host the complete model; it is beneficial only when reductions in onboard memory and computation requirements outweigh the added per-mini-batch communication overhead and the increased stall risk under intermittent connectivity.

Changing the placement of an operating federation is not free, since it changes the trust boundary, the message formats, and the recovery procedures; a switch is therefore better motivated by a sustained mismatch, such as rounds bounded by the GSL for many cycles, than by a transient contact shortfall. Whatever the placement, so FL over NTN should be evaluated as an integrated learning--communication--orbital system, not as a terrestrial algorithm placed unchanged on satellites.

\section{Federated Learning for NTN}
\label{sec:flfor}

\begin{figure}[!htbp]
    \centering
    \includegraphics[width=0.9\linewidth]{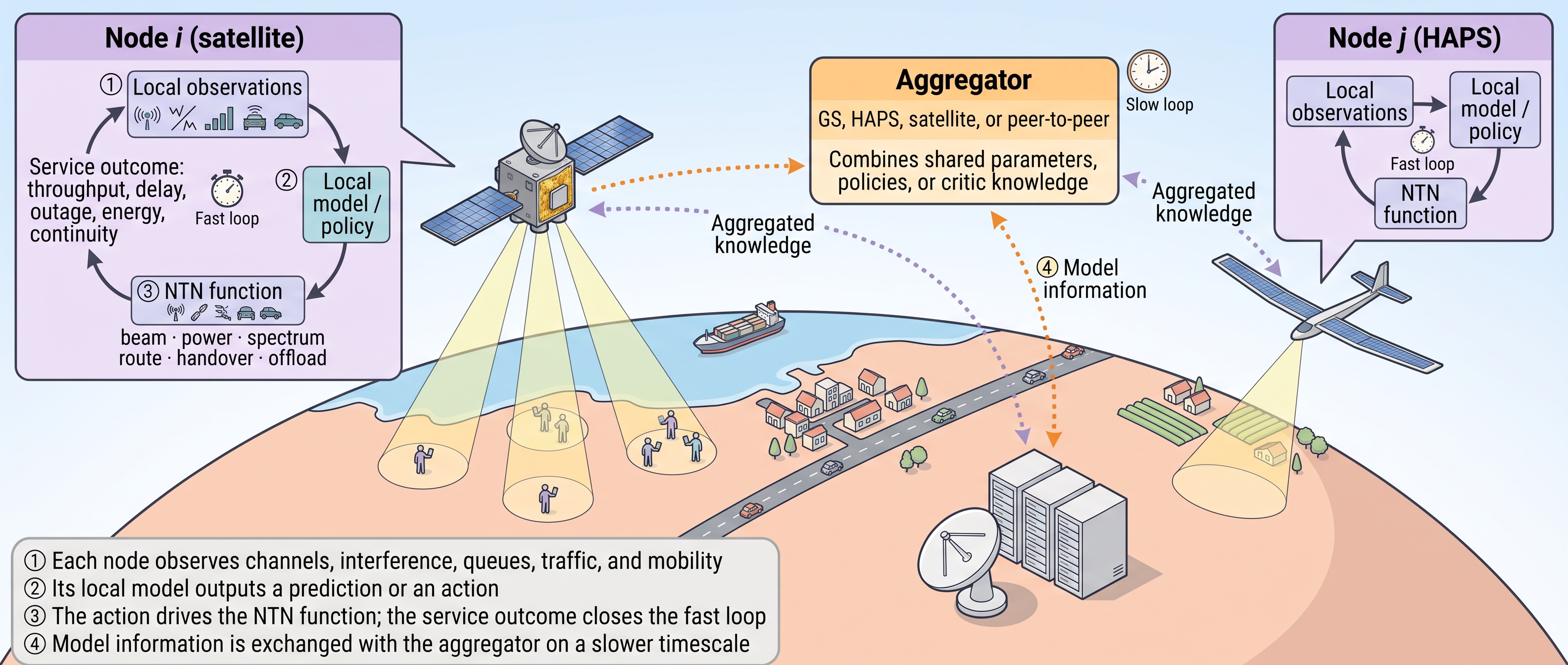}
    \caption{Closed loop of FL for NTN.}
    \label{fig:flfor_loop}
\end{figure}

FL for NTN uses collaborative learning to support the control, optimization, or monitoring of a non-terrestrial network. Unlike FL over NTN, its objective is a network function, including beamforming, spectrum access, platform placement, routing, traffic prediction, security, or task offloading~\cite{tang2023intelligenttransmission,yang2025collaborativedrl}. Clients learn from locally observed channels, interference, queues, traffic, mobility, and computing resources. They exchange model information, and inference produces a prediction or an action at the node responsible for that function (Fig.~\ref{fig:flfor_loop}). The training infrastructure can therefore be terrestrial even when the learned model serves an NTN. Conversely, optimizing bandwidth or handover only to accelerate federated training remains an FL-over-NTN problem.

This distinction also fixes the evaluation criterion. Detection or prediction accuracy is useful, but a controller must be judged by throughput, delay, outage, energy, coverage, or service continuity, and comparisons should isolate the contribution of federation from that of the learning architecture, the added infrastructure, or a changed objective. 

\subsection{PHY and Link-Level Functions}
\label{sec:flfor_phy}

\textbf{Channel modeling and beamforming.} Spatially distributed observations motivate FL at the physical layer (PHY), but the learned quantity matters. Bano \emph{et al.} train federated generative models for UAV--ground path-loss distributions using city-specific ray-tracing data~\cite{bano2023federatedchannel}. This is statistical channel modeling; reproducing a channel distribution does not establish instantaneous channel estimation or a closed-loop radio gain. FederSat learns a shared beamforming codebook for distributed LEO downlink transmission and evaluates achievable rate~\cite{hou2025federsat}. FedSatBF places clients at vehicular terminals and aggregates their receive-beamforming models at the serving non-geostationary orbit (NGSO) satellite. Its attention-based model uses sample covariance matrices and a measured signal-to-interference-plus-noise ratio (SINR) objective, without ground-truth beamforming labels or explicit interference-channel estimation~\cite{saifaldawla2026fedsatbf}. These three designs exchange knowledge about different objects---a channel distribution, a transmission codebook, and a receive filter---so their accuracy or rate improvements cannot be compared directly.

\textbf{Beam management and joint communication objectives.} Bartsioka \emph{et al.} examine beam management with multilayer-perceptron (MLP) and graph neural network (GNN) models, orbital-plane clients, HAPS aggregation, and a ground control center~\cite{bartsioka2026flbeam}. Wang \emph{et al.} use federated multi-agent actor--critic learning for LEO integrated communication and navigation, with projected power constraints and compressed, differentially private increments sent to a ground aggregator~\cite{wang2026fedmarlprecoding}. Pala \emph{et al.} consider integrated sensing and communication (ISAC) in a GEO--terrestrial network assisted by a reconfigurable intelligent surface (RIS); a federated deep deterministic policy gradient (DDPG) agent coordinates beamforming and RIS configuration under sensing-SINR constraints~\cite{pala2025isacfl}. Their simulated sum-rate improvements concern the specified joint objective and channel assumptions, not a general advantage of FL for every PHY task.

A practical PHY design must state the validity period of its observations and the time needed for model exchange, training, and inference. Slowly updated codebooks or statistical models can serve faster local decisions. FedSatBF explicitly considers FL rounds within coherent blocks~\cite{saifaldawla2026fedsatbf}, which makes the complete computation and satellite-link budget particularly important. The relevant test is whether the delivered model is still useful when it is applied. A simulation that omits aggregation signaling, propagation, or failed contacts cannot establish this timing property.

\subsection{Radio-Resource and Mobility Management}
\label{sec:flfor_rrm}

\textbf{Spectrum access and interference.} Federated reinforcement learning (FRL) is useful when agents experience different local conditions but optimize coupled network resources. Tang \emph{et al.} introduce FL-assisted intelligent transmission and distributed scheduling in space--air--ground integrated networks (SAGINs)~\cite{tang2023intelligenttransmission}. Shen \emph{et al.} consider federated dynamic spectrum access for LEO satellite IoT~\cite{shen2024feddsa}; Yang \emph{et al.} combine graph convolutional network (GCN) representations, multi-agent deep reinforcement learning (DRL), and FL for satellite--terrestrial resource allocation~\cite{yang2025collaborativedrl}; and Wu \emph{et al.} examine federated DRL in SAGINs assisted by simultaneously transmitting and reflecting RIS (STAR-RIS)~\cite{wu2025starrisfl}. Precoding, power control, and sensing can also be coupled, as in~\cite{wang2026fedmarlprecoding,pala2025isacfl}. The coupling makes reward design and constraint enforcement as important as model aggregation, where a larger reward does not necessarily mean fewer outages or better fairness.

\textbf{Aerial placement, trajectories, and load.} Yoo and Lee provide an early example in which FRL-enabled UAVs reposition to serve traffic demand alongside LEO connectivity~\cite{yoo2021aan}. More recent designs jointly optimize UAV trajectories and resource allocation for marine IoT~\cite{tesfaw2025flmaddpg}, combine trajectories with caching~\cite{li2024cachingsky}, personalize edge policies for autonomous aerial vehicles (AAVs)~\cite{chai2025pfraav}, and coordinate communication, computing, and caching at satellite edge nodes~\cite{jiang2025satelliteedge}. Their clients, aggregation paths, and action spaces differ. A UAV-network result should not be transferred to an orbital client without checking the motion, energy, and connectivity assumptions.

\textbf{Handover and federation continuity.} Handover has two distinct roles. Han \emph{et al.} manage client handover and data offloading to improve federated training~\cite{sagin_orchestration_2024}, and SatFed uses satellite relays to support ground-device model exchange~\cite{satfed2025}; both belong to FL over NTN. In contrast, Li \emph{et al.}'s DEMAT uses digital-twin (DT)-assisted, FL-enhanced multi-agent learning for joint handover, beam training, power allocation, and beamwidth adaptation~\cite{li2026demat}. It is a simulation-based example of learning \emph{for} network mobility, and it shows that federated handover is no longer an unexplored function. Non-federated multi-agent handover schemes remain useful contextual baselines~\cite{afif2026marlhandover}. The open issue is how much policy sharing improves handover continuity under delayed updates and under distributions different from those seen in training.

Resource policies that optimize the training process itself should be compared within FL over NTN. Examples include FLSTRA, NomaFedHAP, latency- and energy-aware LEO-IoT allocation, server selection, and optical-constellation edge selection~\cite{flstra2023,nomafedhap2024,qin2023latencyiot,zhou2024energyiot,qin2024serverselection,fello2023}. For network-control policies, aggregation needs a stated timing budget, and the node needs a feasible action policy whenever federation is delayed. 

\subsection{Network Management}
\label{sec:flfor_netmgmt}

\textbf{Topology and routing.} Wang \emph{et al.} use asynchronous hierarchical FRL for dynamic laser-ISL scheduling~\cite{wang2024lislfrl}. Zhang \emph{et al.} federate graph-RL routing policies for mega-LEO networks~\cite{zhang2025fgrlr}, and Lozano-Cuadra \emph{et al.} combine local continual DRL with hierarchical federation for decentralized satellite routing~\cite{lozano2025continualrouting}. Graph models can encode connectivity explicitly, and continual learning can respond to changing traffic. Neither choice alone ensures that a route remains feasible after a link disappears. Evaluation should therefore include topology changes, control-message cost, update age, queueing, and packet delivery, alongside the learned reward.

\textbf{Traffic prediction.} Jiang \emph{et al.} combine adaptive graph convolution and long short-term memory (LSTM) models trained at terrestrial base stations (BSs), with a satellite edge server as aggregator, and evaluate mobile-traffic prediction on real data~\cite{jiang2025trafficprediction}. This supports the prediction task under the adopted federation design. Using the forecast for proactive scheduling, caching, or handover is a plausible downstream application, but a lower forecast error does not by itself improve those functions. A closed-loop comparison must connect the prediction horizon and its uncertainty to the controller's decisions.

\textbf{Monitoring and detection.} Network-security studies include distributed network intrusion detection systems (NIDSs) for satellite--terrestrial integrated networks (STINs)~\cite{li2020stinnids}, semi-supervised communication-efficient anomaly detection in SAGIN~\cite{xu2023saginanomaly}, federated GNN detectors at multi-access edge computing (MEC) nodes in disaggregated NTN radio access networks (RANs)~\cite{tsegaye2025fedgnn}, deep federated threat detection~\cite{moustafa2022dfsat,salim2024satcomthreat}, software-defined networking (SDN)-assisted protection for satellite IoT~\cite{uddin2023sdnflsat}, and responsible collaborative detection~\cite{salim2025responsible}. Here the network benefit depends on detection delay, false alarms, and response effectiveness, not only on classification accuracy. Terrestrial security datasets and synthetic client partitions do not establish performance on operational spacecraft telemetry, and local retention of traffic records does not guarantee confidentiality of the exchanged updates.

Asynchronous federation can keep some agents learning while others are unreachable, but it introduces policy or model inconsistency. Its advantage over synchronous operation depends on the traffic dynamics, the staleness handling, and the signaling budget.

\subsection{Integrated TN--NTN Orchestration}
\label{sec:flfor_orch}

\begin{figure}[!htbp]
    \centering
    \includegraphics[width=0.8\columnwidth]{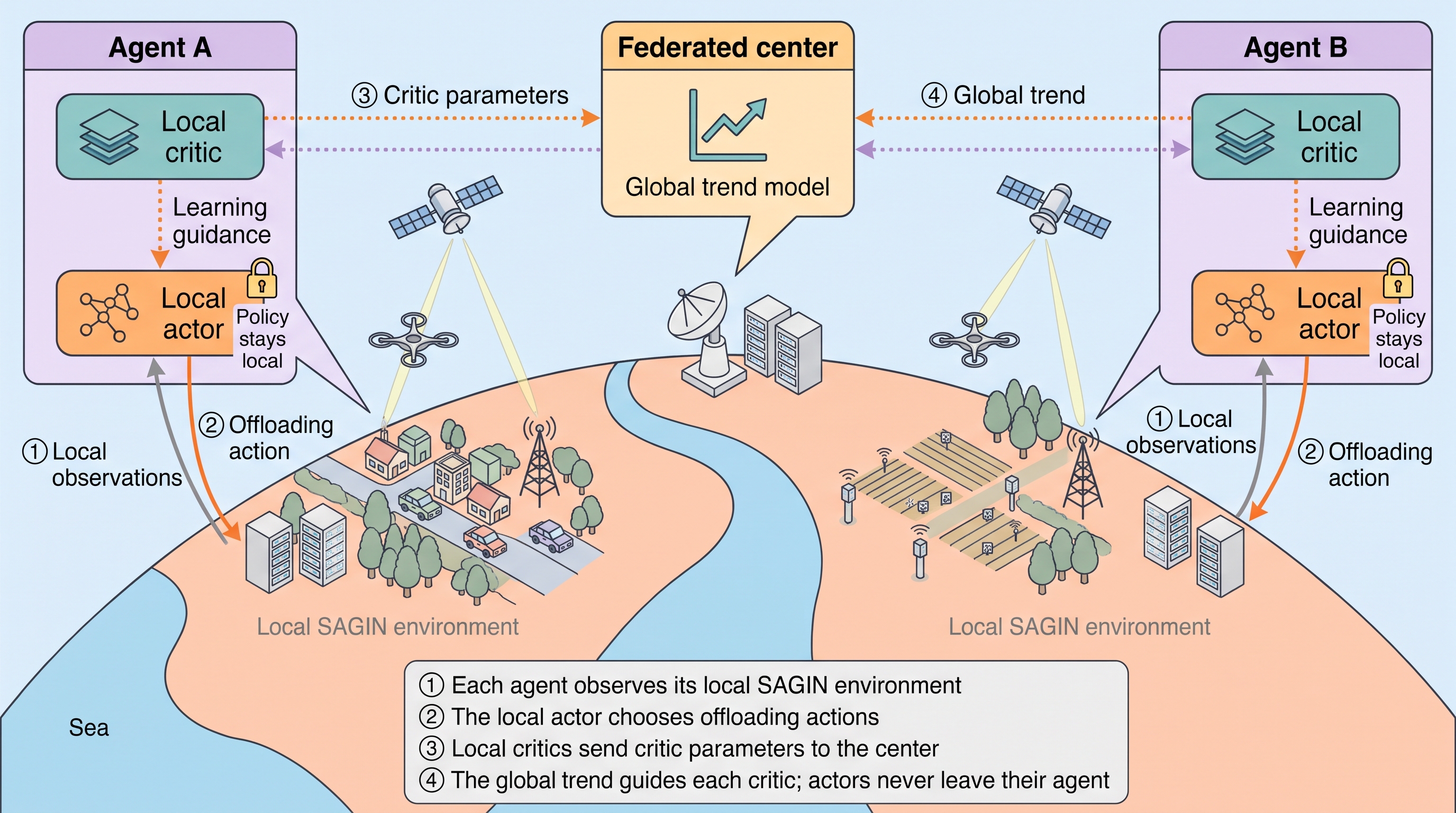}
    \caption{Differentiated FRL for SAGIN offloading in the style of~\cite{qin2024dfrl}.}
    \label{fig:dfrl}
\end{figure}

Orchestration couples where a task executes, the path used to reach that node, and the resources assigned to it. Tang \emph{et al.}'s blockchain-assisted BFA3C shares knowledge for traffic offloading while addressing malicious participation~\cite{tang2022trustedoffloading}. Liu \emph{et al.} target energy-efficient IoRT edge computing~\cite{liu2023saginfdrl}; ASTEROID considers offloading with ultra-reliable low-latency communication (URLLC) requirements in space-assisted vehicular networks~\cite{pan2023asteroid}; and ARTIST uses asynchronous federated DRL with interference-aware participant selection for power IoT~\cite{li2023artist}. Qin \emph{et al.}'s differentiated FRL shares critic-derived global knowledge while preserving local actor policies (Fig.~\ref{fig:dfrl})~\cite{qin2024dfrl}. This is a useful alternative to averaging every policy parameter when regions have different state or action distributions.

Satellite-edge designs also address task partitioning and resource allocation through federated deep recurrent Q-learning (DRQN)~\cite{zhao2024feddrqn}, and reputation-aware offloading in a blockchain-assisted zero-trust setting~\cite{mao2025bcsafrl}. Hong \emph{et al.} introduce differentially private FL for satellite--terrestrial offloading and resource allocation~\cite{hong2025dpflstecn}. These protection mechanisms require evaluation of the corresponding threat model and of their performance cost; blockchain participation or retention of raw data is not a privacy guarantee. Service orchestration further includes FL-assisted service-function-chain (SFC) embedding~\cite{zhang2023sfcfl}, joint caching and aerial control~\cite{li2024cachingsky,chai2025pfraav,jiang2025satelliteedge}, and cloud--edge--SAGIN hierarchical learning for multi-UAV offloading~\cite{li2026cloudedgesagin}.

Tables~\ref{tab:flfor_representative} and~\ref{tab:flfor_representative_cont} summarize representative designs. Their results are dominated by numerical learning and network experiments; real traffic data in~\cite{jiang2025trafficprediction} strengthen the task evaluation but do not establish operational satellite-based aggregation. Across all functions, the central unresolved comparison is the incremental network benefit of federation under the same topology, traffic, model, and resource budget, which makes independent local policies, centralized learning where feasible, and non-learning controls necessary baselines.

\begin{table*}[!htbp]
\caption{FL-for-NTN studies, part I: PHY, link, radio-resource, and mobility management}
\label{tab:flfor_representative}
\centering
\scriptsize
\setlength{\tabcolsep}{2pt}
\renewcommand{\arraystretch}{1.0}
\begin{tabularx}{\textwidth}{|L{2.25cm}|L{2.65cm}|L{2.9cm}|L{2.9cm}|Y|}
\thickhline
\rowcolor{tabhead}
\textbf{Study} & \textbf{NTN function} & \textbf{Learning method}
& \textbf{Federation setup} & \textbf{Evaluation and outcome} \\
\thickhline
\grouprow{5}{PHY and link level}
FederSat~\cite{hou2025federsat}
& LEO downlink beamforming
& Federated codebook learning
& Satellites share a codebook
& Simulation; average achievable rate \\
\hline
FedSatBF~\cite{saifaldawla2026fedsatbf}
& NGSO direct-to-vehicle receive beamforming
& Attention; label-free local learning using SINR
& Vehicles $\to$ serving satellite
& Simulation; co-frequency interference mitigation \\
\hline
FL beam management~\cite{bartsioka2026flbeam}
& LEO beam management
& MLP- and GNN-based FL
& Orbital-plane clients $\to$ HAPS $\to$ ground control
& Simulation \\
\hline
FedMARL precoding~\cite{wang2026fedmarlprecoding}
& Joint communication and navigation precoding
& Federated multi-agent actor--critic; sparse, DP-protected updates
& Satellites $\to$ ground aggregator
& Simulation; near-centralized throughput and lower navigation outage than zero-forcing \\
\hline
FL channel modeling~\cite{bano2023federatedchannel}
& UAV--ground path-loss distributions
& Federated variational autoencoder and conditional GAN
& City-specific stations $\to$ central server
& Ray-tracing data; distribution distance \\
\hline
ISAC FL~\cite{pala2025isacfl}
& GEO--terrestrial communication, sensing, and RIS control
& Federated DDPG
& Satellite and terrestrial agents
& Simulation; sum rate under sensing-SINR constraints \\
\hline
\grouprow{5}{Radio-resource and mobility management}
Intelligent transmission~\cite{tang2023intelligenttransmission}
& Distributed SAGIN resource scheduling
& FL framework
& Terrestrial and NTN agents
& Simulation case studies \\
\hline
Federated DSA~\cite{shen2024feddsa}
& Dynamic spectrum access for LEO IoT
& Federated access policies
& IoT terminals $\to$ aggregator
& Simulation \\
\hline
Collaborative DRL~\cite{yang2025collaborativedrl}
& Resource allocation and interference management
& GCN, multi-agent DRL, and FL
& Satellite and terrestrial agents
& Simulation case study \\
\hline
STAR-RIS FL~\cite{wu2025starrisfl}
& NOMA/RIS resource adaptation in SAGIN
& Federated DRL
& Mixed agents
& Simulation case studies \\
\hline
Marine IoT FL-MADRL~\cite{tesfaw2025flmaddpg}
& UAV 3-D trajectory and resource allocation
& Federated MADRL
& UAV agents with wide-area LEO connectivity
& Simulation \\
\hline
Caching on the sky~\cite{li2024cachingsky}
& UAV trajectory and edge caching
& Multi-agent FRL
& UAV agents
& Simulation \\
\hline
Personalized FRL~\cite{chai2025pfraav}
& Multi-AAV edge computing
& Personalized FRL
& AAV agents with personalized policies
& Simulation \\
\hline
FRL aerial access~\cite{yoo2021aan}
& Demand-driven UAV placement with LEO connectivity
& FRL
& UAV agents in an aerial-access simulator
& Simulation; resource availability and latency \\
\hline
DEMAT~\cite{li2026demat}
& Handover, beam training, power, and beamwidth
& DT-assisted multi-agent TD3 with FL
& Agents exchange parameters between DT and LEO
& Simulation; energy efficiency under throughput requirements \\
\thickhline
\end{tabularx}
\tabnote{GAN: generative adversarial network;
TD3: twin delayed deep deterministic policy gradient;
MADRL: multi-agent deep reinforcement learning.}
\end{table*}

\begin{table*}[!htbp]
\caption{FL-for-NTN studies, part II: network management and TN--NTN orchestration}
\label{tab:flfor_representative_cont}
\centering
\scriptsize
\setlength{\tabcolsep}{2pt}
\renewcommand{\arraystretch}{1.0}
\begin{tabularx}{\textwidth}{|L{2.25cm}|L{2.65cm}|L{2.9cm}|L{2.9cm}|Y|}
\thickhline
\rowcolor{tabhead}
\textbf{Study} & \textbf{NTN function} & \textbf{Learning method}
& \textbf{Federation setup} & \textbf{Evaluation and outcome} \\
\thickhline
\grouprow{5}{Network management}
LISL scheduling~\cite{wang2024lislfrl}
& Laser ISL scheduling
& FRL
& Async hierarchical aggregation
& Simulation \\
\hline
Federated graph RL routing~\cite{zhang2025fgrlr}
& Adaptive routing in mega-LEO
& Federated graph RL
& Satellites share GNN policies
& Simulation \\
\hline
Continual routing~\cite{lozano2025continualrouting}
& Decentralized routing
& Continual DRL with FL for consistency
& Hierarchical satellite federation
& Simulation with changing topology and traffic \\
\hline
Federated traffic prediction~\cite{jiang2025trafficprediction}
& STIN mobile-traffic prediction
& FL with adaptive graph convolution and LSTM
& Ground BSs $\to$ satellite edge server
& Real mobile-traffic data; prediction error \\
\hline
Federated NIDS~\cite{li2020stinnids,xu2023saginanomaly,tsegaye2025fedgnn}
& Intrusion and anomaly detection
& Supervised, semi-supervised, and graph-based FL
& Local detectors $\to$ server; MEC in~\cite{tsegaye2025fedgnn}
& Terrestrial IDS datasets with simulated partitions; detection accuracy \\
\hline
\grouprow{5}{Integrated TN--NTN orchestration}
BFA3C~\cite{tang2022trustedoffloading}
& Trusted SAGIN traffic offloading
& Blockchain + FRL (A3C)
& Blockchain-mediated aggregation
& Simulation; robustness to malicious participants \\
\hline
IoRT edge computing~\cite{liu2023saginfdrl}
& IoRT computation offloading
& Federated DRL
& Edge agents $\to$ aggregator
& Simulation; energy efficiency \\
\hline
ASTEROID~\cite{pan2023asteroid}
& URLLC offloading for space-assisted vehicles
& Federated DRL
& Vehicles; async aggregation
& Simulation; URLLC latency \\
\hline
ARTIST~\cite{li2023artist}
& Offloading and resource allocation for TN--NTN power IoT
& Federated DRL
& Async aggregation; interference-aware participant selection
& Simulation; latency \\
\hline
Differentiated FRL~\cite{qin2024dfrl}
& SAGIN traffic offloading
& Differentiated FRL
& Shared global knowledge; local adaptation
& Simulation \\
\hline
Federated DRQN~\cite{zhao2024feddrqn}
& Task partitioning and allocation for satellite-MEC industrial IoT
& Federated deep recurrent Q-learning
& ---
& Simulation \\
\hline
BCSA-FRL~\cite{mao2025bcsafrl}
& Task offloading in zero-trust LEO
& Blockchain + reputation-aware FRL
& Reputation-weighted satellite aggregation
& Simulation; robustness to untrustworthy satellites \\
\hline
DP-FL offloading~\cite{hong2025dpflstecn}
& STIN edge offloading and resource allocation
& Differentially private FL
& ---
& Simulation; latency, energy, capacity, and privacy \\
\hline
FL-assisted SFC embedding~\cite{zhang2023sfcfl}
& SAGIN service function chain embedding
& FL-assisted placement
& ---
& Simulation \\
\hline
Cloud--edge--SAGIN FL~\cite{li2026cloudedgesagin}
& Multi-UAV offloading and scheduling
& Hierarchical FL
& UAVs $\to$ edge $\to$ cloud
& Simulation \\
\thickhline
\end{tabularx}
\tabnote{``---'' marks a coordination detail unresolved in this comparison.
A3C: asynchronous advantage actor--critic.}
\end{table*}

\subsection{Function Comparison and Selection}
\label{sec:flfor_compare}

The four function classes share one aim, better network operation from distributed observations, but they differ in decision timescale, in what is shared, and in how the benefit must be measured. Table~\ref{tab:flfor_compare} compares them along the properties the preceding subsections established; the timescale and client rows are our characterization of the examined settings. Three conditions, each drawn from those subsections, indicate when federation is likely to be worth its coordination cost. First, the nodes face the same task under different local conditions, so that shared knowledge can transfer. Second, the model-refresh interval that the contact plan allows is short relative to the drift of the controlled quantity; otherwise the delivered model may be obsolete when it arrives, as the PHY timing discussion shows. Third, the node keeps a feasible local policy between exchanges, so that a delayed round degrades performance instead of interrupting the function.

\begin{table*}[!htbp]
\caption{Comparison of FL-for-NTN function classes}
\label{tab:flfor_compare}
\centering
\scriptsize
\setlength{\tabcolsep}{2pt}
\renewcommand{\arraystretch}{1.0}
\begin{tabularx}{\textwidth}{|L{1.85cm}|Y|Y|Y|Y|}
\thickhline
\rowcolor{tabhead}
\textbf{Dimension} & \textbf{PHY / link}
& \textbf{Radio resources / mobility}
& \textbf{Network management}
& \textbf{TN--NTN orchestration} \\
\thickhline
\textbf{Timescale}
& Coherence blocks to beam updates
& Scheduling intervals to handovers
& Route and forecast updates; detection windows
& Task placement to service lifecycle \\
\hline
\textbf{Clients}
& Satellites, vehicle/user terminals
& Terminals, UAVs, satellites, BSs
& Satellites, BSs, edge detectors
& Edge nodes, vehicles, UAVs, satellites \\
\hline
\textbf{Shared object}
& Channel distributions, beam codebooks, receive filters
& Access, power, trajectory, and allocation policies
& Routing policies, forecasters, detector weights
& Offloading and placement policies; critic knowledge \\
\hline
\textbf{Methods}
& Supervised and generative FL; federated multi-agent RL
& Multi-agent and personalized FRL
& FRL, graph models, continual DRL, supervised FL
& Federated DRL, often async; blockchain or DP variants \\
\hline
\textbf{Outcomes}
& Achievable rate, SINR, interference
& Throughput, latency, energy efficiency
& Delivery, delay, forecast error, detection accuracy
& Latency, energy, task completion, robustness to malicious agents \\
\hline
\textbf{Evidence}
& Simulation and ray-tracing data
& Simulation
& Simulation, real traffic data~\cite{jiang2025trafficprediction}, terrestrial security datasets
& Simulation \\
\hline
\textbf{Open gaps}
& Model validity relative to training and exchange time
& Reward, outage, and fairness trade-offs; feasible actions under delayed updates
& Route feasibility after topology changes; signaling cost; spacecraft-representative traces
& Federation gains over local and centralized control; privacy verification \\
\thickhline
\end{tabularx}
\end{table*}

Under these conditions the arrangement follows the function. For PHY functions, slowly refreshed shared objects, such as codebooks or statistical models, can serve fast local decisions, whereas exchanging quantities tied to individual coherence blocks over satellite links depends entirely on the computation and link budget (Section~\ref{sec:flfor_phy}). In radio-resource and mobility management, the investigated designs are multi-agent FRL, and constraint handling matters as much as aggregation because a larger reward does not by itself mean fewer outages or better fairness. In network management, graph-aware and continual designs can absorb topology change; whether asynchronous aggregation is preferable to synchronous operation depends on the traffic dynamics, the staleness handling, and the signaling budget. In orchestration, differentiated or personalized sharing is a useful option when regions differ in state or action distributions, since it lets regional actors keep their own policies while global knowledge flows through critics or trend models. In every class, a local-only learner, a centralized learner where feasible, and a conventional controller are the baselines that reveal whether the gain comes from collaboration, from model capacity, or from a more favorable resource allocation.

\section{FL--NTN Applications}
\label{sec:apps}

Application domains impose different requirements on the same learning mechanisms. Table~\ref{tab:applications} distinguishes satellite-native learning, NTN-assisted terrestrial learning, and related terrestrial FL on satellite-derived observations. 

\textbf{Earth observation (EO) and remote sensing.} EO payloads generate optical, multispectral, and synthetic aperture radar (SAR) observations, and downlink capacity and onboard resources constrain their processing. Satellite-native studies consider energy-efficient EO learning~\cite{xiong2024eo}, constellation and sub-model heterogeneity~\cite{fedsn2023}, geographically non-IID imagery~\cite{zou2025towards}, and heterogeneous image resolution~\cite{alanine2024}. FedMega, FedLEO, NomaFedHAP, and FL-SEC evaluate image-learning tasks with different aggregation and communication designs~\cite{shi2024fedmega,fedleo2023,nomafedhap2024,flsec2024}; MLFCIL considers class-incremental mission data~\cite{mlfcil2026}. These mechanisms address different limitations, so a common imagery benchmark does not make their system results interchangeable. EO evaluation should retain geographic and acquisition-time structure, account for sensor differences, and describe when labels become available. Reducing transmitted model information is beneficial only after the complete training traffic and onboard cost have been compared with ground processing of the relevant observations.

Prior work has investigated FL over terrestrial remote-sensing archives~\cite{rsarchives2026,moreno2024flrs}. Task-oriented studies address object extraction and semantic segmentation~\cite{zhang2023fedpm,zhang2022fedphc,tan2024bridging}, scene classification and sparse-representation learning~\cite{benyoussef2024rsfl,kopidaki2025sparse}, transformer-based multi-label classification and multimodal learning~\cite{buyuktas2024transformer,buyuktas2025multimodal}, and parameter-efficient adaptation~\cite{wang2026fedrsadapter}. Further heterogeneous EO applications include disaster-damage assessment, deforestation monitoring, and ship detection~\cite{zhang2024semifedda,poudel2025deforestation,duong2025fedship}. These studies provide informative model architectures and partitioning schemes, but their terrestrial deployments do not demonstrate the feasibility of onboard training.

\textbf{Remote IoT, industrial systems, and agriculture.} NTN-assisted terrestrial learning connects ground devices located beyond the economic reach of terrestrial infrastructure. Olive Branch Learning proposes a multi-tier learning architecture~\cite{fang2023obl}, while LEO-IoT studies optimize training latency, satellite--server selection, energy consumption, and two-layer coordination~\cite{qin2023latencyiot,qin2024serverselection,zhou2024energyiot,zhou2024twolayer}. FRL for IoRT and for satellite-MEC industrial IoT instead learns computing and resource-control policies~\cite{liu2023saginfdrl,zhao2024feddrqn}. The distinction matters: the first line optimizes the delivery and execution of a task model, the second uses the learned model for network management and control. Puppala and Sinha propose hierarchical satellite-assisted learning for precision farming~\cite{puppala2026precision}; ARTIST learns power-IoT offloading policies~\cite{li2023artist}; and federated split learning is evaluated on sequential electricity-theft data in a modeled STIN~\cite{jiang2024fedslstin}. UReslham has a different placement: radar stations or terrestrial servers federate a reflectivity-inversion model using GEO-satellite observations~\cite{jin2024ureslham}, which is terrestrial FL on satellite-derived data rather than satellite-assisted model transport. Across these applications, intermittent connectivity, heterogeneous sensors, and missing labels motivate collaboration, but useful system evidence requires realistic model-transfer costs and client definitions.

\textbf{Transportation and maritime services.} Mobile terminals experience time-varying traffic load and radio conditions as they cross heterogeneous access technologies. ASTEROID investigates vehicular computation offloading~\cite{pan2023asteroid}, FedSatBF trains terminal-side receive beamformers~\cite{saifaldawla2026fedsatbf}, and digital-twin-assisted federation jointly controls LEO handover and radio resources~\cite{li2026demat}. In maritime settings, LEO connectivity combined with multi-UAV FRL supports marine-IoT trajectory planning and resource allocation~\cite{tesfaw2025flmaddpg}. FedShip, by contrast, trains detectors for maritime scene understanding on multi-source satellite imagery through terrestrial federation~\cite{duong2025fedship}. Maritime connectivity and maritime scene interpretation are therefore distinct application classes, with separate deployment assumptions and evaluation claims. Useful metrics include service interruption duration, deadline-miss rate, worst-area service performance, and adaptation after entry into previously unseen environments.

\textbf{Satellite edge, multimedia, and traffic intelligence.} Satellite-edge FRL coordinates computational and communication resources for multimedia users~\cite{jiang2025satelliteedge}. Terrestrial BSs may supply traffic-prediction models to a satellite-edge aggregator, which supports data-driven management across segments~\cite{jiang2025trafficprediction}. Split learning tailored to sequential data is an alternative placement when on-device inference or training is prohibitive~\cite{jiang2024fedslstin}. The choice among conventional, hierarchical, split, and reinforcement-based federation follows the task and the nature, volume, and sensitivity of the exchanged information. Partitioning a network lowers local computation at the expense of recurrent activation transmissions, so its suitability depends on the available contact duration and the end-to-end latency constraint of the application.

\textbf{Operational security.} Collaborative intrusion and anomaly detection form an application domain in their own right~\cite{li2020stinnids,xu2023saginanomaly,moustafa2022dfsat,salim2024satcomthreat,jiang2025stinids}. Clients may include ground gateways, edge-based detectors, or other nodes holding security-relevant observations. Detection performance and secure collaboration are distinct requirements, where an accurate detector can be trained inside a federation that is itself partially exposed or compromised. Next section analyzes this separation.

\begin{table*}[!htbp]
\caption{Representative FL applications in NTN}
\label{tab:applications}
\centering
\scriptsize
\setlength{\tabcolsep}{2pt}
\renewcommand{\arraystretch}{1.0}
\begin{tabularx}{\textwidth}{|L{2.2cm}|L{2.9cm}|L{2.65cm}|Y|L{2.8cm}|}
\thickhline
\rowcolor{tabhead}
\textbf{Application} & \textbf{Ref.} & \textbf{Deployment}
& \textbf{Learning objective} & \textbf{Evaluation} \\
\thickhline
Earth observation
& \cite{xiong2024eo,fedsn2023,zou2025towards,alanine2024,shi2024fedmega,flsec2024,mlfcil2026}
& Satellite-native FL
& EO processing and image classification across heterogeneous satellites
& Satellite imagery; orbit-aware simulation \\
\hline
Distributed remote sensing
& \cite{rsarchives2026,zhang2023fedpm,tan2024bridging,benyoussef2024rsfl,buyuktas2025multimodal,wang2026fedrsadapter}
& Terrestrial FL on satellite data (out of scope)
& Scene classification, object extraction, segmentation, multimodal interpretation, fine-tuning
& Ground-based benchmarks \\
\hline
Disaster and environmental monitoring
& \cite{zhang2024semifedda,poudel2025deforestation,duong2025fedship}
& Terrestrial FL on satellite data (out of scope)
& Damage assessment, environmental change detection, ship detection
& Task-specific satellite imagery \\
\hline
Remote/industrial IoT
& \cite{fang2023obl,liu2023saginfdrl,zhao2024feddrqn,qin2023latencyiot,zhou2024energyiot}
& NTN-assisted terrestrial FL
& Distributed control, offloading, resource allocation, and IoT analytics
& Mainly simulation \\
\hline
Agriculture and utilities
& \cite{puppala2026precision,li2023artist,jiang2024fedslstin}
& NTN-assisted terrestrial FL
& Agricultural analytics, power-IoT control, anomaly and theft detection
& Real datasets; system simulation \\
\hline
Meteorological sensing (context)
& \cite{jin2024ureslham}
& Terrestrial FL on satellite data
& Radar reflectivity inversion for agricultural weather services
& Satellite/radar data; ground-server training \\
\hline
Vehicular and maritime
& \cite{pan2023asteroid,saifaldawla2026fedsatbf,tesfaw2025flmaddpg,li2026demat}
& NTN-assisted terrestrial FL; hybrid for marine IoT
& Vehicular offloading, receive beamforming, marine-IoT control
& Simulation \\
\hline
Multimedia and traffic
& \cite{jiang2025satelliteedge,jiang2025trafficprediction}
& Satellite-native for multimedia; NTN-assisted for traffic
& Multimedia resource orchestration and traffic prediction
& Numerical evaluation; real traffic data \\
\hline
Operational security
& \cite{li2020stinnids,xu2023saginanomaly,moustafa2022dfsat,jiang2025stinids}
& Ground/edge detectors in modeled TN--NTN systems
& Collaborative intrusion and anomaly detection
& Security datasets; numerical federation; operational NTN traces unverified \\
\thickhline
\end{tabularx}
\end{table*}

\section{Security, Privacy, and Trust in FL--NTN}
\label{sec:security}

Security in FL--NTN has two sides: protecting the FL training pipeline, and using federated models to protect NTN services. Distributed intrusion detection can mitigate the need to centralize sensitive traffic traces, but the training workflow itself remains susceptible to poisoning and inference attacks, compromised aggregators, and denial of service. Keeping raw data on the device is an important governance boundary; it does not by itself guarantee confidentiality, integrity, or trust~\cite{kairouz2021advances,zhu2019deep,bhagoji2019adversarial}. NTN adds security-relevant constraints, including exposure over wireless links, intermittent connectivity, dynamic and heterogeneous participation, cached or delayed updates, cross-operator trust boundaries, and platforms that are hard to inspect, patch, or replace~\cite{yue2023leosecurity,salim2025satcomsecurity,li2020physecurity}. Protection therefore has to be designed end to end, from local training through update transport, aggregation, and model dissemination to operational deployment (Fig.~\ref{fig:seclifecycle}).

\subsection{Security Objectives and Threat Model}
\label{subsec:security-threat-model}

An FL--NTN system should protect the \emph{confidentiality} of sensitive data and model information, the \emph{integrity} of accepted updates and deployed models, the \emph{availability} of training and inference services, and the \emph{accountability} of update acceptance and model deployment. These objectives need an explicit adversary model. Relevant adversaries include external eavesdroppers and jammers, compromised clients, honest-but-curious or malicious aggregators, colluding participants, Sybil identities, and attackers exploiting firmware or supply-chain weaknesses. A faulty processor or a radiation-induced error can also produce an arbitrary update. A benign hardware fault should nevertheless be distinguished from an adaptive attacker, because detection and recovery differ~\cite{yue2023leosecurity,salim2025satcomsecurity}.

The malicious fraction must be evaluated among the updates actually admitted to aggregation. If $\mathcal{A}_t$ is the admitted cohort and $\mathcal{B}_t$ its malicious subset, the relevant fraction is $|\mathcal{B}_t|/|\mathcal{A}_t|$, not the fraction of compromised nodes in the constellation. Visibility, routing, energy constraints, selection, and selective jamming can change this fraction from round to round. A constellation with mostly honest nodes can thus produce a malicious-majority cohort, and a bound proved for a fixed Byzantine fraction does not automatically extend to every contact-driven schedule~\cite{blanchard2017krum,yin2018byzantine,so2021byzantinesecure}. Satellites, ground stations, cloud services, aerial platforms, and operators should be modeled as distinct trust domains. Table~\ref{tab:flntn_security} maps the principal threats to defenses and their conditions.

\begin{table*}[!htbp]
\caption{Threats and defenses in FL--NTN systems}
\label{tab:flntn_security}
\centering
\scriptsize
\setlength{\tabcolsep}{2pt}
\renewcommand{\arraystretch}{1.0}
\begin{tabularx}{\textwidth}{|L{2.45cm}|L{1.65cm}|L{3.0cm}|L{3.9cm}|Y|}
\thickhline
\rowcolor{tabhead}
\textbf{Threat} & \textbf{Property} & \textbf{NTN exposure}
& \textbf{Defenses} & \textbf{Limits} \\
\thickhline
Data/model poisoning and backdoors
& Model integrity
& Small cohorts and hierarchical aggregation amplify compromised updates.
& Clipping, validation, robust aggregation, FLTrust, FLAME,
  DeepSight~\cite{blanchard2017krum,yin2018byzantine,cao2021fltrust,nguyen2022flame,rieger2022deepsight}
& Filters may reject stale or non-IID honest updates. Validation data may miss rare regions or sensors. \\
\hline
Byzantine, Sybil, and collusion attacks
& Integrity and accountability
& Dynamic attachment and multiple operators complicate admission. Some cohorts may have malicious majorities.
& Identity authentication, admission control, attestation, similarity analysis,
  Byzantine-robust or secure aggregation~\cite{fung2020sybil,yin2018byzantine,so2021byzantinesecure}
& Cohorts must satisfy assumptions on malicious fractions, collusion, and honest updates. \\
\hline
Reconstruction, membership, and property inference
& Data confidentiality
& EO updates and network models can expose sensitive objects, activity, or events.
& Secure aggregation, scoped DP, TEEs, access controls~\cite{bonawitz2017secureagg,abadi2016dp,mcmahan2018userdp,mo2021ppfl}
& Aggregate leakage, model release, metadata, and endpoint compromise require separate analysis. \\
\hline
Eavesdropping, replay, and model substitution
& Confidentiality and integrity
& Exposed links and intermittent contacts complicate key rotation and freshness checks.
& Authenticated encryption, signatures, version binding, nonces or sequence numbers,
  key management~\cite{yue2023leosecurity,salim2025satcomsecurity}
& Update and model validation remain necessary for authenticated senders. \\
\hline
Malicious aggregator and inconsistent models
& Confidentiality and model integrity
& Regional or orbital aggregators may send different models to different clients.
& Consistency checks, signed common manifests, validation, attestation,
  compatible secure aggregation~\cite{pasquini2022secureagg,bonawitz2017secureagg,mo2021ppfl}
& Clients must verify a common model commitment across the cohort. \\
\hline
Jamming, denial of service, and selective dropout
& Availability
& Missed contacts delay delivery and can change the malicious fraction.
& Redundant paths and aggregators, buffering, authenticated admission, quorum policies
& Smaller quorums can weaken privacy and robustness. Redundancy consumes resources. \\
\hline
Physical, firmware, and rollback compromise
& Integrity and accountability
& Long-lived spacecraft offer few inspection or patching opportunities.
& Secure/measured boot, hardware-backed keys, signed updates, attestation,
  anti-rollback state, revocation~\cite{salim2025satcomsecurity}
& Validate trusted computing on the target platform under its resource and environmental constraints. \\
\thickhline
\end{tabularx}
\tabnote{Guarantees depend on each defense's adversary, participation,
and implementation assumptions. TEE: trusted execution environment.}
\end{table*}

\subsection{Integrity and Availability Attacks}
\label{subsec:integrity-attacks}

Data poisoning modifies the local training data; model poisoning directly constructs the submitted update~\cite{bhagoji2019adversarial}. Backdoor attacks keep normal task performance while producing an adversary-selected output on a trigger, and model replacement shows that a few participants can implant such behavior under vulnerable aggregation settings~\cite{bagdasaryan2020backdoor}. In an NTN application the affected output could be an EO classification, a spectrum decision, a route, or an offloading policy; these are plausible consequences, not demonstrated effects of every cited attack. Predictable contact schedules can help an attacker target weakly populated cohorts, and a compromised intermediate aggregator can affect many downstream clients.

Krum, coordinate-wise median and trimmed mean, and Bulyan address Byzantine updates under different statistical and adversary assumptions~\cite{blanchard2017krum,yin2018byzantine,elmhamdi2018bulyan}. FLTrust compares client updates with a trusted reference update~\cite{cao2021fltrust}; FLAME and DeepSight inspect and cluster model behavior to mitigate backdoors~\cite{nguyen2022flame,rieger2022deepsight}; and FoolsGold addresses coordinated Sybil behavior through contribution similarity~\cite{fung2020sybil}. These mechanisms are useful baselines, not general NTN robustness. Geographic, seasonal, sensor, and channel differences can legitimately separate honest updates, and delayed updates may refer to different model versions. Filtering should therefore account for model version and context, and evaluation must measure the false rejection of honest clients alongside attack success. A trusted reference dataset must also be checked for coverage of the regions and sensing modalities whose updates it judges.

Availability and integrity interact. Selective jamming or suppression of honest uploads changes the cohort without modifying a parameter. Minimum participation thresholds should therefore specify authenticated identities, permitted collusion, and the diversity the task needs. A timeout or a smaller threshold may preserve progress while violating assumptions of secure aggregation or robust statistics. The system should define whether it postpones training, falls back to a previous validated model, or accepts a weaker operating mode when those assumptions fail, and these policies should be evaluated together with routing and scheduling rather than with dropouts modeled as independent random events~\cite{yue2023leosecurity,bonawitz2017secureagg,so2021byzantinesecure}.

\subsection{Privacy Leakage from Updates and Metadata}
\label{subsec:privacy-leakage}

Shared gradients or parameter updates can reveal local data. Deep Leakage from Gradients reconstructs private samples by matching observed gradients~\cite{zhu2019deep}, later work extends reconstruction to more realistic architectures and gradient averaging~\cite{geiping2020inverting}, and membership and property inference extract other information about the training population~\cite{melis2019featureleakage,nasr2019privacy}. Attack success depends on the adversary's observations, batch size, local computation, architecture, and prior knowledge, so an attack on exposed single-batch gradients is not a universal reconstruction guarantee. EO observations and traffic or intrusion-detection records nevertheless require explicit leakage assessment even when raw samples stay onboard.

DP bounds how much a released output may depend on a declared neighboring dataset. In \emph{record-level} DP, adjacency is defined by adding, removing, or modifying one example; in \emph{client-level} DP, the entire contribution of one participant is the protected unit under the specified adjacency relation. DP-SGD enforces per-example gradient clipping and injects calibrated noise for a record-level guarantee~\cite{abadi2016dp}, whereas user-level federated approaches typically bound each client's aggregate update for client-level protection~\cite{mcmahan2018userdp}. Clipping an entire client update does not by itself imply a record-level guarantee, and noise without a specified distribution and calibration establishes neither level. Authors should therefore report the protected unit, the clipping strategy, the noise mechanism and its parameters, any trusted components, the released outputs, and the accounting method for cumulative privacy loss. For satellite clients, client-level protection may cover an entire local mission dataset, which can carry a substantially different, often higher, utility cost than protecting individual image patches.

Participation and privacy accounting are coupled. Repeated releases accumulate privacy loss, but frequently visible clients do not automatically receive a larger budget if sampling, clipping, or releases are controlled differently. Privacy amplification must use the actual sampling mechanism; deterministic contact selection cannot inherit an accountant based on independent random subsampling. Work on private learning without sampling or shuffling highlights this distinction~\cite{kairouz2021withoutshuffle}. Secure aggregation can conceal individual contributions while distributed noise protects the revealed sum; the distributed discrete Gaussian mechanism analyzes noise, quantization, and modular summation together~\cite{kairouz2021discretegaussian}. An NTN implementation must additionally specify how dropout, collusion, and small surviving cohorts affect its noise and privacy guarantees.

Transport encryption and secure aggregation do not automatically conceal client identity, transmission time, update size, or failed contacts. Some orbital information is public, but these observations can still expose participation, regional activity, or mission priorities. Protecting parameter values should therefore be distinguished from protecting participation metadata. Sparsification, compression, and restricted model access may reduce an attacker's information in some settings, but they are not formal privacy guarantees without a supporting analysis~\cite{kairouz2021advances,melis2019featureleakage}.

\subsection{Protection Mechanisms and Trust}
\label{subsec:security-mechanisms}

Authenticated transport protects exchanges against external modification and observation within its security model. Messages should bind the sender, task, aggregation domain, model version, and freshness information. This prevents a valid update from being silently reassigned to another task or replayed outside its acceptance policy, provided keys and endpoint state remain trustworthy. Legitimately delayed updates need an explicit admission rule, where freshness protection should distinguish a previously unseen stale update from a replay of an already accepted one. Authentication does not establish the correctness of a compromised sender's data or update, and physical-layer secrecy complements, but does not replace, application-level authorization and integrity~\cite{li2020physecurity,yue2023leosecurity,salim2025satcomsecurity}.

Secure aggregation hides individual inputs beyond what the permitted aggregate reveals, subject to its collusion, dropout, and protocol assumptions~\cite{bonawitz2017secureagg}. Its setup, masking, and recovery phases must finish under the contact schedule, not only under an average bandwidth estimate. Concealing updates also constrains defenses that inspect individual contributions. Byzantine-resilient secure aggregation combines confidentiality and robustness in a compatible construction~\cite{so2021byzantinesecure}; attaching an ordinary robust filter to an opaque encrypted sum does not. Pasquini \emph{et al.} show that malicious model distribution can expose individual information without breaking the secure-aggregation cryptography~\cite{pasquini2022secureagg}. A server signature authenticates a message but does not prove that all clients received the same model. Common-model commitments, consistency verification, and checks on training instructions are therefore distinct requirements.

Adaptive privacy allocation and hierarchical privacy mechanisms have been studied for SAGIN and satellite FL~\cite{li2025ppflsagin,li2025hisatfl}. Their allocation policies should be evaluated separately from the formal guarantees of the underlying mechanism, and simulation results should be reported as such. Trusted execution environments (TEEs) offer a different trust model. In particular, PPFL uses trusted execution for private federated computation in mobile systems~\cite{mo2021ppfl}, but transfer to spacecraft requires checking hardware support, attestation, persistent state, side-channel assumptions, and the operating environment. Homomorphic encryption and multiparty computation avoid some trusted-hardware assumptions at added computation and communication cost. The choice should follow the adversary model and the measured budget; protecting a few layers does not establish confidentiality for the rest.

Accountability requires authenticated identities, task-specific authorization, and model lineage. A useful lineage record binds the deployed model to its predecessor, the accepted cohort or permitted aggregate commitment, the aggregation policy, the validation result, and the responsible entity. Attestation provides evidence about software state, not proof that the training data are truthful. Reputation can complement admission control but should not penalize honest nodes for intermittent contact or unusual local data. Ledgers may support cross-operator provenance, as explored in privacy-preserving remote-sensing FL and multi-vendor LEO federation~\cite{zhu2023rsppfl,blockchain_fl_leo_2025}; they do not independently validate updates or remove inference leakage. Compact commitments and revocation events may be more practical than full model storage, but consensus, synchronization, and disconnected-node recovery still need measurement.

\begin{figure}[!htbp]
    \centering
    \includegraphics[width=0.9\columnwidth]{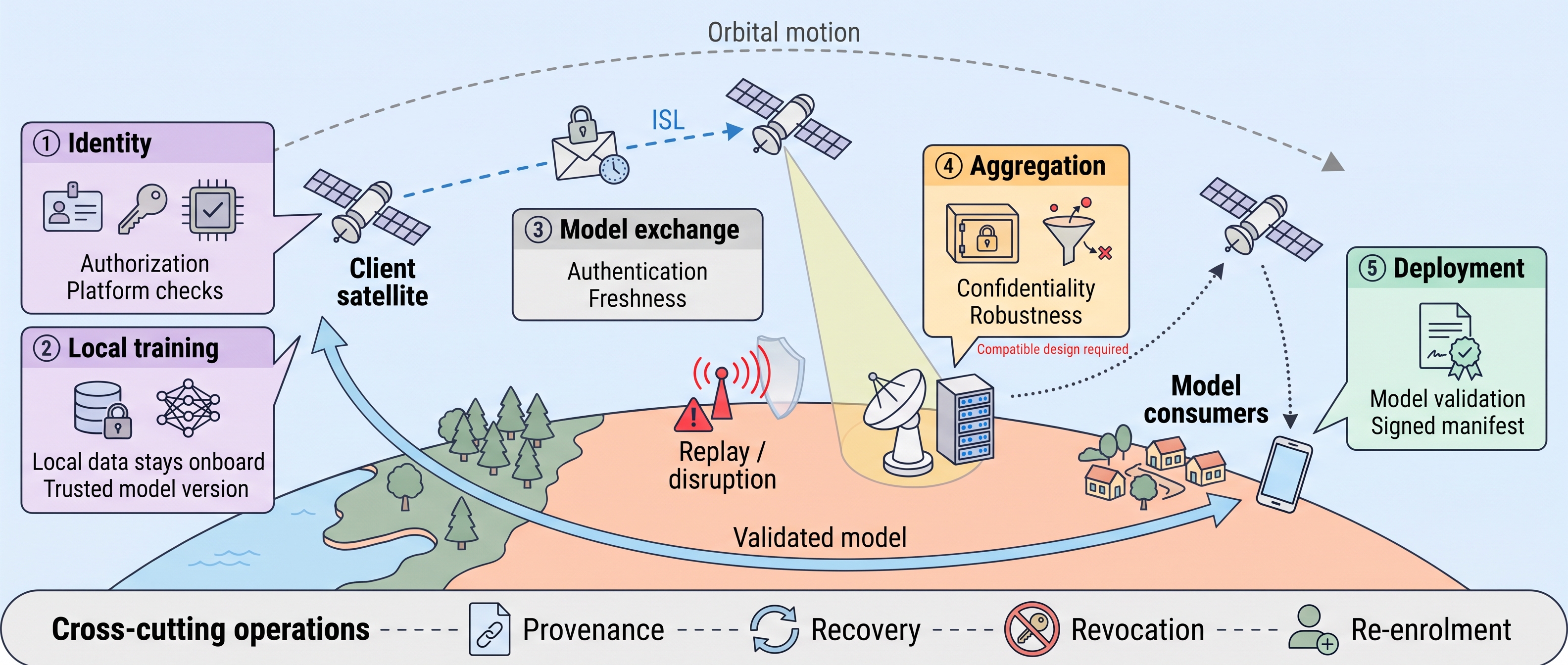}
    \caption{Protection along the FL--NTN lifecycle.}
    \label{fig:seclifecycle}
\end{figure}

\subsection{FL as a Security Enabler}
\label{subsec:fl-security-enabler}

Federated intrusion detection has been investigated for STINs~\cite{li2020stinnids}, for IoT-integrated satellite networks through DFSat~\cite{moustafa2022dfsat}, and for SDN-assisted satellite-IoT systems~\cite{uddin2023sdnflsat}. Deep-FL threat detection addresses extreme satellite communication environments~\cite{salim2024satcomthreat}, and generative augmentation with dynamically weighted aggregation addresses imbalanced intrusion data~\cite{jiang2025stinids}. Responsible-learning and neuro-symbolic approaches add explainability and lightweight reasoning~\cite{salim2025responsible,fedltn2026}. FedLTN-CubeSat, for example, federates a compact logic layer and evaluates spacecraft-oriented intrusion data~\cite{fedltn2026,fayyaz2026cucdid}. Such results support the evaluated detector and workload; they do not establish secure operation of the federation itself.

Three questions determine the value of these studies. First, do the training and test records represent the claimed satellite protocols and operating conditions? Terrestrial intrusion data are useful baselines but cannot validate spacecraft command semantics. Second, is the FL process itself attacked, or are conventional traffic attacks only used to label detector inputs? A detector can identify malicious traffic while remaining vulnerable to poisoning or to a compromised aggregator. Third, are repeated training, protected exchange, key management, and incident response exercised on the intended hardware and links? Detector accuracy alone answers none of these questions~\cite{salim2025satcomsecurity,bagdasaryan2020backdoor,pasquini2022secureagg}.

A defensible workflow (Fig.~\ref{fig:seclifecycle}) establishes participant identity and authorization, protects model transport and freshness, selects a compatible privacy mechanism, validates aggregation under the expected malicious fraction, and supports provenance, revocation, and recovery. Security evaluation should report attack success, worst-client performance, false rejection of honest updates, the scope and parameters of any DP guarantee, protocol cost, completion within contact windows, revocation delay, and recovery time, while varying cohort size, staleness, non-IID severity, collusion, and attacker knowledge. The resulting trade-offs are system properties, where scheduling changes the malicious fraction, confidentiality changes observability, and filtering can remove the rare observations that motivate collaborative learning in the first place.

\section{Implementation Landscape: Platforms, Testbeds, Datasets, and Standards}
\label{sec:impl}

Convergence on a conventional ML dataset is only partial evidence of system feasibility. A credible FL--NTN implementation identifies which learning, communication, and spacecraft components actually execute and which remain modeled. This section relates available frameworks, simulators, emulators, hardware prototypes, flight AI experiments, and datasets to the claims they support, and closes with the standardization interfaces that FL--NTN systems can build on. The central distinction is between demonstrating an algorithm under assumed constraints and measuring the complete training lifecycle under the claimed operating conditions~\cite{kim2024spaceforimprovement,kim2026bringing,hartmann2024heterogeneity}.

\subsection{Levels of Implementation Validation}
\label{subsec:impl-evidence}

Five distinct levels of evidence are delineated. (1)~\emph{Algorithmic simulation} uses fixed delays, analytical rates, random availability, or simplified schedules. (2)~\emph{Trace-driven evaluation and network co-simulation} couples learning to orbital data, contact graphs, link measurements, or packet simulation, as in FedSpace and the constellation-scale feasibility analysis~\cite{so2022fedspace,kim2026bringing}. (3)~\emph{Emulation and ground hardware experimentation} executes implemented clients or aggregators on physical processors, emulated links, or selected spacecraft components. (4)~\emph{Single-platform flight demonstration} executes a learning component on an operational spacecraft~\cite{giuffrida2021phisat1,meoni2024opssat,ruzicka2023onboard}. (5)~\emph{End-to-end operational demonstration} exercises repeated local training, authentic update transfer, aggregation, redistribution, and recovery across the operational topology; it may involve several spacecraft or terrestrial clients over actual NTN links, and the demonstrated topology must be specified.

These levels describe the scope of the evidence, not a universal ranking of system readiness. Hardware measurements obtained on the ground are not by default hardware-in-the-loop (HIL) validation, which requires identifying the physical components that are interfaced with, and operate inside, the simulated system. Trace-driven evaluations can quantify client-side computation while treating all links as simulated. FedSN reports emulated communication evidence using implemented clients~\cite{fedsn2023}, FL-SEC profiles training on terrestrial edge hardware~\cite{flsec2024}, and FLyCubes demonstrates parameter exchange and learning on five physical ground prototypes~\cite{kim2024spaceforimprovement}. Reported flight-AI demonstrations provide level-4 evidence for selected components; they do not establish level-5 evidence for end-to-end distributed federation. Among the studies reviewed here we did not identify a documented repeated training campaign across multiple operational spacecraft. 

\begin{table*}[!htbp]
\caption{Resources for FL--NTN implementation and evaluation}
\label{tab:impl_resources}
\centering
\scriptsize
\setlength{\tabcolsep}{2pt}
\renewcommand{\arraystretch}{1.0}
\begin{tabularx}{\textwidth}{|L{2.25cm}|L{5.2cm}|Y|}
\thickhline
\rowcolor{tabhead}
\textbf{Category} & \textbf{Resources} & \textbf{Evaluation capability} \\
\thickhline
FL frameworks and benchmarks
& TensorFlow Federated, Flower, FedML, LEAF~\cite{tensorflowfederated,beutel2020flower,he2020fedml,caldas2018leaf}
& Distributed FL training and aggregation; data partitions and baselines \\
\hline
Constellation simulation
& FLySTacK, Hypatia, ns-3 NTN channel model~\cite{kim2024spaceforimprovement,kassing2020hypatia,sandri2023ns3ntn}
& Learning under orbital contact constraints, network dynamics, and selected channel effects \\
\hline
Satellite network simulation/emulation
& SNS3, OpenSAND~\cite{sns3,opensand}
& Satellite network behavior; real-time emulation with IP equipment in OpenSAND \\
\hline
Ground FL hardware
& FLyCubes, FL-SEC edge experiments~\cite{kim2024spaceforimprovement,flsec2024}
& On-device training and aggregation, radio exchange, and resource profiling under memory limits \\
\hline
Spacecraft software/HIL
& NOS3 and cFS environments~\cite{geletko2019nos3,nasa_nos3}
& Flight software, command and telemetry, simulated interfaces, and selected physical hardware \\
\hline
Flight AI demonstrations
& $\Phi$-Sat-1, OPS-SAT, ION SCV004, $\Phi$sat-2~\cite{giuffrida2021phisat1,meoni2024opssat,ruzicka2023onboard,esa_phisat2_2025}
& On-orbit execution of selected inference and adaptation workloads \\
\hline
Task and security datasets
& EuroSAT, BigEarthNet, SEN12MS, fMoW, CuCD-ID~\cite{helber2019eurosat,sumbul2019bigearthnet,schmitt2019sen12ms,christie2018fmow,fayyaz2026cucdid}
& EO benchmarks and simulated spacecraft intrusion records \\
\thickhline
\end{tabularx}
\tabnote{NOS3: NASA Operational Simulator for Small Satellites;
cFS: core Flight System; SNS3: Satellite Network Simulator 3.}
\end{table*}

\subsection{Onboard Platforms, Frameworks, and Testbeds}
\label{subsec:impl-platforms}

Useful ML workloads have executed in orbit. $\Phi$-Sat-1 used a low-power accelerator for cloud screening~\cite{giuffrida2021phisat1}; OPS-SAT hosted an onboard image-classification campaign developed through a public competition~\cite{meoni2024opssat}; R\r{u}\v{z}i\v{c}ka \emph{et al.} demonstrated lightweight onboard training on latent representations aboard ION SCV004~\cite{ruzicka2023onboard}; and $\Phi$sat-2 entered its science phase with onboard AI applications~\cite{esa_phisat2_2025}. These experiments validate their selected operations and hardware. A federated client additionally needs optimizer and checkpoint state, serialized updates, version tracking, protected exchanges, and recovery from interrupted transfers, and an orbital aggregator needs memory for aggregation, validation state, and redistribution. Training latency, peak memory, update size, storage activity, aggregation cost, and power must therefore be characterized; inference throughput alone is not enough.

Ground prototypes expose concrete constraints. FLyCubes combine PyCubed avionics with a Raspberry Pi Zero 2W processing unit; five physical prototypes exchange parameters by radio and run EuroSAT experiments, and their measurements connect memory-limited aggregation and communication precision to elapsed learning time~\cite{kim2024spaceforimprovement}. FL-SEC similarly profiles an edge implementation~\cite{flsec2024}. These are ground hardware results, not evidence of federated training in orbit. Conversely, a platform described as a satellite testbed may still simulate the spacecraft: FedHC models LEO motion and the communication and computation parameters~\cite{fedhc2025}. Authors should name the physical processors, accelerators, software, links, power instrumentation, and emulated components before attaching an implementation level to a result.

SatelliteFL demonstrates the importance of attributing evidence at the level of individual system components~\cite{yang2024satellitefl}. Specifically, the study employs a FedML-based simulation environment in which inter-satellite and satellite–ground contact events for 191 satellites and 12 ground stations are generated using \texttt{cote} and executed on a GPU server, while computational latency is parameterized using profiling data obtained from a Jetson TX2. Accordingly, the resulting evidence consists of orbit-coupled network simulation combined with processor-level timing characterization, rather than a fully integrated end-to-end HIL evaluation or an on-orbit deployment. 

\paragraph{FL orchestration and network coupling}
\label{subsec:impl-software}
TensorFlow Federated expresses federated computations; Flower supports simulation and distributed clients; FedML provides research implementations and execution infrastructure; LEAF supplies federated datasets and baselines~\cite{tensorflowfederated,beutel2020flower,he2020fedml,caldas2018leaf}. Production terrestrial FL also illustrates the need for selection, configuration, reporting, and fault handling as explicit protocol stages~\cite{bonawitz2019scale}. None of these tools creates realistic NTN conditions without an added communication and resource model. FLySTacK couples STK-generated access windows with Flower~\cite{kim2024spaceforimprovement}, and the subsequent feasibility study explores contact-aware adaptations across constellation configurations~\cite{kim2026bringing}. FedSN emulates link dynamics from measured satellite-access conditions~\cite{fedsn2023}; such traces characterize the measured service and cannot stand in for arbitrary ISLs, radios, or mission orbits.

\begin{figure}[!htbp]
    \centering
    \includegraphics[width=\columnwidth]{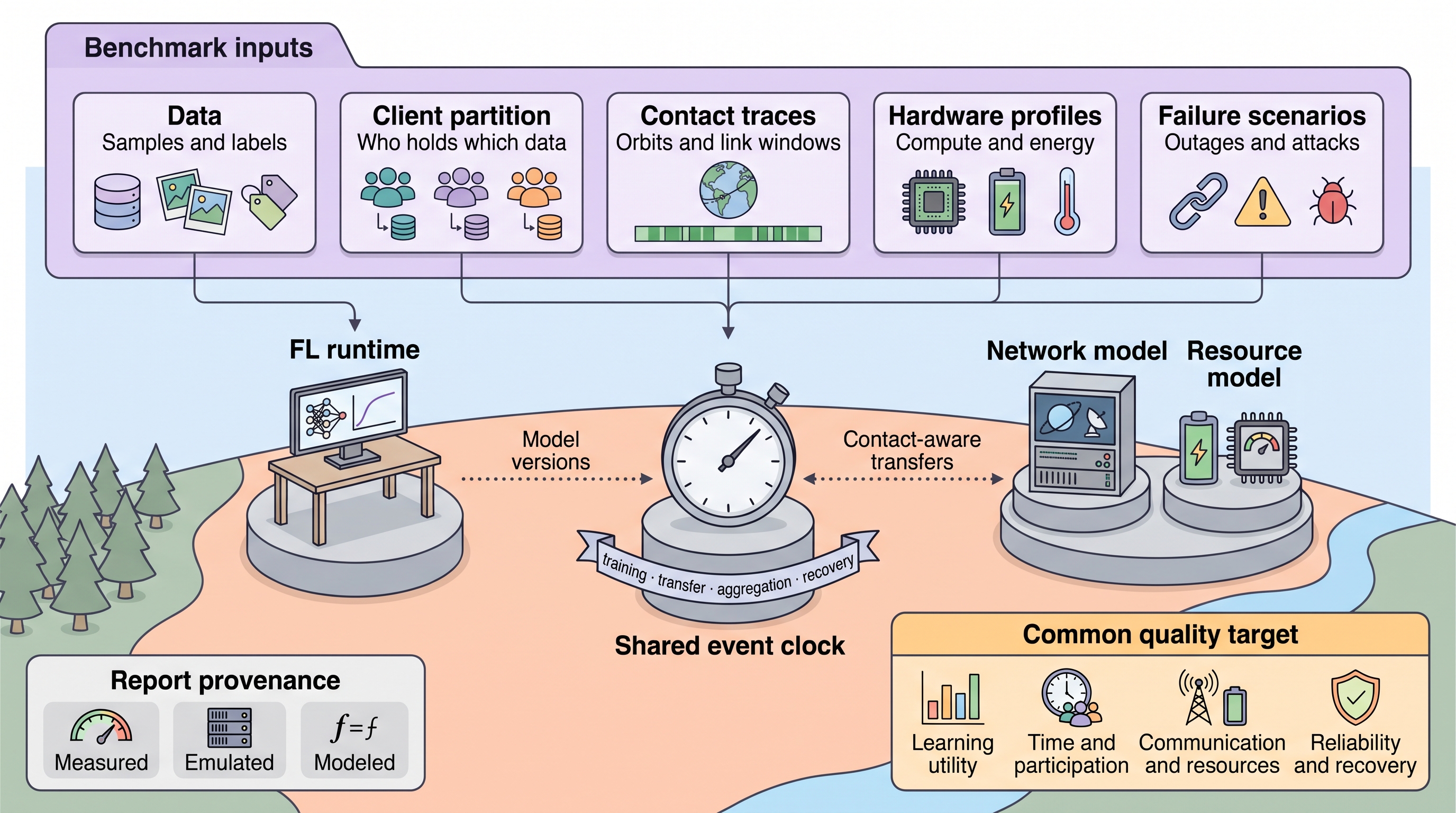}
    \caption{Structure of a coupled FL--NTN benchmark.}
    \label{fig:benchmark}
\end{figure}

Hypatia supports dynamic LEO network evaluation with ns-3, and the implementation of Sandri \emph{et al.} adds selected 3GPP NTN channel and antenna models~\cite{kassing2020hypatia,sandri2023ns3ntn,3gpp38811}. SNS3 provides satellite-network simulation, and OpenSAND supports end-to-end real-time emulation~\cite{sns3,opensand}. A coupled experiment needs an orbit and contact generator, communication behavior that obeys a capacity condition such as~\eqref{eq:contactcapacity}, an FL runtime, and measured or modeled hardware consumption on a common event timeline (Fig.~\ref{fig:benchmark}). It should specify queueing, contention, routing, global-model delivery, and whether interrupted transfers are resumed, discarded, or forwarded. Applying a delay after a round completes does not reproduce arrival order, staleness, or partial delivery.

NOS3 integrates flight software with simulated spacecraft components and environmental dynamics~\cite{geletko2019nos3,nasa_nos3}, which supports integration tests with resets, command sequences, and storage restrictions at the fidelity of the configured components. A representative HIL experiment should identify the client processors and any physical radios or power subsystem, state how simulated and real time are synchronized, and include the security protocol in the exchange; completing a protected update before a contact deadline is more informative than summing cryptographic and idealized transmission costs separately.

\subsection{Datasets, Partitioning, and Evaluation Requirements}
\label{subsec:impl-datasets}

A benchmark needs task data and labels, a sample-to-client mapping, contact and link conditions, hardware and energy profiles, and failure or attack scenarios. These components are coupled: sensing determines which observations exist, and links and resources determine whether their clients participate. Publishing a dataset alone does not reproduce that joint heterogeneity~\cite{caldas2018leaf,hartmann2024heterogeneity,kim2024spaceforimprovement}. EuroSAT provides 27,000 georeferenced Sentinel-2 images in ten classes~\cite{helber2019eurosat}; the original BigEarthNet archive contains 590,326 multi-label Sentinel-2 patches~\cite{sumbul2019bigearthnet}; SEN12MS combines SAR, multispectral observations, and land-cover information~\cite{schmitt2019sen12ms}; and fMoW provides temporal imagery with contextual metadata~\cite{christie2018fmow}. Dataset versions and preprocessing must be stated, especially when later releases change labels or splits.

EO partitions should reflect the studied geography, acquisition periods, sensors, cloud conditions, or operator boundaries. A synthetic assignment to satellites is acceptable when disclosed and released. Spatially adjacent patches or repeated acquisitions can leak between training and testing, so splitting must precede client assignment where geographic or temporal independence matters. Dirichlet label partitions isolate one form of heterogeneity but do not reconstruct the dependence between orbital coverage and participation. Results should include region-, season-, sensor-, and client-level performance. Labels may also arrive late from ground processing or external products; supervised experiments should explain how labels become available, and semi-supervised settings offer relevant alternatives~\cite{semisup_fl_sat_2025,zhang2024semifedda}.

UNSW-NB15, CICIDS2017, and ToN-IoT support intrusion-detection comparisons~\cite{moustafa2015unswnb15,sharafaldin2018cicids,alsaedi2020toniot}, but their traffic cannot establish coverage of spacecraft command protocols or operational attack conditions. CuCD-ID provides labeled command-and-telemetry records generated in a NOS3/cFS software-in-the-loop environment~\cite{fayyaz2026cucdid}; it is a spacecraft-oriented benchmark whose simulated provenance must stay explicit. For routing, handover, beam management, and resource allocation, generated channel or traffic data are useful when ephemerides, link budgets, scenario parameters, and calibration are released. The dataset task should match the claimed network function rather than using classification accuracy as a proxy for control performance~\cite{qin2024dfrl,wang2024lislfrl,saifaldawla2026fedsatbf}.

\paragraph{Evaluation and reproducibility}
\label{subsec:impl-evaluation}
Accuracy as a function of communication rounds is inadequate, because the wall-clock duration of a round depends on contact opportunities and on the aggregation policy. Evaluations should quantify (i)~task-level utility and performance under distribution shift; (ii)~elapsed deployment time to a common target; (iii)~participation rates, dropout behavior, and update staleness; (iv)~communication volume by link class and direction, including distributions, retransmissions, and security overhead; (v)~training and aggregation latency together with memory, storage, and energy; (vi)~reliability and recovery; and (vii)~sensitivity to topology, model size, and client heterogeneity~\cite{so2022fedspace,fedsn2023,shi2024fedmega,kim2026bringing,flsec2024}. Simulated deployment time should be distinguished from host runtime, and processor-only measurements combined with an estimated radio cost should not be presented as a measured mission-energy characterization.

The targets defining $T_\epsilon$ and $B_\epsilon$ must be common across compared methods, and runs that fail to reach them must remain visible. Security studies should additionally declare the adversary, the protected privacy unit, attacker access, and the false-rejection cost. Reproducibility requires data versions and partitions, architecture and initialization, numerical precision, optimizer, selection and aggregation rules, hardware and software versions, and failure policies. Local-only, terrestrial-FL, relevant NTN-aware methods, and feasible centralized alternatives should use comparable data and resource assumptions. This reporting makes it possible to separate algorithmic gains from improvements caused by additional ground stations, faster processors, smaller models, or weaker protection requirements.

\section{Lessons Learned}
\label{sec:lessons}

The reviewed studies support several recurring lessons. Each benefit is conditioned on the communication architecture, the data distribution, and the evaluation setting. The synthesis below separates what enables distributed training from what establishes value for network operation.

\subsection{Lessons Learned from FL over NTN}
\label{subsec:lessons-flover}

\subsubsection{Contact opportunities must be turned into effective participation}
Client selection, local completion, successful upload, and update admission are different events. FedSpace and orbit-aware scheduling exploit communication opportunities explicitly~\cite{so2022fedspace,razmi2022scheduling}; asynchronous and buffered designs avoid some waiting at the cost of delayed or uneven contributions~\cite{razmi2021groundassisted,asyncfleo2022,nguyen2022fedbuff}. Their benefit depends on the utility and age of the updates actually incorporated. The right comparison is elapsed time to a common learning target, reported with participation coverage and staleness, because aggregation rounds can span different portions of an orbit.

\subsubsection{Communication savings depend on where and how model information travels}
FedMega reduces satellite--ground exchanges through intra-orbit aggregation~\cite{shi2024fedmega}; SatelliteFL reduces transported precision~\cite{yang2024satellitefl}; sparse and decentralized designs change the information or the paths used for aggregation~\cite{razmi2025sparse,dfedsat2024,fedrings2026}. These mechanisms relieve different bottlenecks: less GSL traffic can mean more ISL forwarding, and a smaller message can mean more training events. Communication claims should therefore cover dissemination, retransmissions, metadata, and every relevant link until the same utility target is reached.

\subsubsection{Orbital access can introduce statistical bias}
Orbital geometry affects both what a satellite observes and when it can contribute, so favoring readily available clients can change the represented regions, sensors, or acquisition conditions. NTN adds physically coupled observation and contact processes. General FL analysis already shows a trade-off between convergence speed and selection bias~\cite{cho2022biasedselection}; FedSN and ALANINE show the relevance of heterogeneous models and local adaptation~\cite{fedsn2023,alanine2024}. A global accuracy should be accompanied by regional or client-level performance, because optimizer corrections cannot supply observations from clients that stay excluded.

\subsubsection{Reducing one resource cost can increase another}
Sub-model training, quantization, offloading, and split learning address different limitations. FedSN adapts model capacity to satellite resources, whereas Split-LEO moves computation and introduces activation exchange~\cite{fedsn2023,wu2025splitleo}; sustainable scheduling also depends on available energy and concurrent workloads~\cite{wang2024sustainable,energyaware2024globecom}. The feasibility claim concerns the complete workload, where training state, update preparation, transfer, and security must fit the intended platform and mission schedule, and inference throughput alone does not establish it.

\subsection{Lessons Learned from FL for NTN}
\label{subsec:lessons-flfor}

\subsubsection{Learning and control run on different timescales}
Beamforming, routing, and offloading decisions often recur faster than distributed training can refresh a model, so the reviewed methods act on deployed local models between exchanges~\cite{hou2025federsat,lozano2025continualrouting,qin2024dfrl}. Evaluation should distinguish decision latency, model-refresh delay, and the interval over which a policy remains useful; a controller that performs well in a stationary training environment may lose its advantage before the next feasible contact.

\subsubsection{The value of federation has to be shown in network outcomes}
Beamforming studies assess achievable rate or interference, routing studies assess delivery and delay, and offloading studies assess task completion, latency, or energy~\cite{hou2025federsat,zhang2025fgrlr,pan2023asteroid,qin2024dfrl}. A lower prediction loss or a higher training reward is insufficient unless service improves after federation costs are included. Local-only learning, centralized learning where feasible, and conventional controllers reveal whether gains come from collaboration, model capacity, or a more favorable resource allocation.

\subsubsection{Shared knowledge must preserve relevant local differences}
Nodes with the same task face different interference, demand, mobility, and resources. Differentiated and personalized FRL retain local policies while exchanging selected shared information~\cite{qin2024dfrl,chai2025pfraav}; clustered and meta-learning approaches offer related mechanisms in general FL~\cite{sattler2020clustered,fallah2020perfedavg}. Aggregation should follow an explicitly defined common task and sharing scope, and its value is strongest when the improvement reaches the heterogeneous participating domains, not only their global average.

\subsubsection{Coordination must preserve continuity of network operation}
Connectivity changes motivate asynchronous or hierarchical coordination in LISL scheduling and continual routing~\cite{wang2024lislfrl,lozano2025continualrouting}, but agents also change each other's operating conditions: routing modifies downstream traffic and offloading modifies queues and available compute~\cite{pan2023asteroid,zhao2024feddrqn}. A local policy supports continuity without guaranteeing stable joint behavior. Policy refresh and failure handling should be evaluated under delayed models, changing demand, and disrupted links, with service violations and recovery reported alongside average reward.

\subsubsection{Collaborative security and secure collaboration are separate requirements}
Federated intrusion detection distributes attack knowledge~\cite{moustafa2022dfsat,salim2024satcomthreat,tsegaye2025fedgnn}, but its training remains exposed to compromised clients, poisoning, and leakage~\cite{bagdasaryan2020backdoor,geiping2020inverting}, and privacy-aware orchestration illustrates that protection also consumes computation and communication~\cite{hong2025dpflstecn}. Detection quality, training integrity, and the specified privacy guarantee should be assessed separately, then jointly under the same contact and failure conditions. Keeping raw observations local establishes neither confidentiality of updates nor robustness of the learned model.

\section{Research Challenges and Future Directions}
\label{sec:future}

The principal research gap is the connection between a learning mechanism and the conditions under which an NTN system can execute it reliably. The six directions below identify unresolved questions and the measurements needed to answer them; Table~\ref{tab:future_challenges} summarizes the agenda.

\begin{table*}[!htbp]
\caption{Research challenges and evaluation priorities for FL--NTN}
\label{tab:future_challenges}
\centering
\scriptsize
\setlength{\tabcolsep}{2pt}
\renewcommand{\arraystretch}{1.0}
\begin{tabularx}{\textwidth}{|L{0.16\textwidth}|L{0.30\textwidth}|Y|}
\thickhline
\rowcolor{tabhead}
\textbf{Challenge} & \textbf{Open question} & \textbf{Research and evaluation priorities} \\
\thickhline
Security, privacy, and trust
& Which protections hold when contact losses change cohorts or interrupt exchanges?
& Combine confidentiality and robustness. Define protected units and trust assumptions.
  Test attacks alongside benign failures. Measure attack success, rejection of honest clients,
  cumulative privacy loss, contact completion, and revocation and recovery costs. \\
\hline
Communication and convergence
& When does FL converge to its intended objective under coupled observation,
  participation, staleness, and compression?
& Use coverage-aware objectives and selection. Co-design compression, dissemination, and routing.
  Compare elapsed time and GSL/ISL traffic at matched utility, including poorly connected groups
  and partial or expired transfers. \\
\hline
Orbital resource management
& How should learning, network controllers, and mission workloads share uncertain
  compute, contact, and energy budgets?
& Jointly schedule training, aggregation, routing, and model refresh.
  Check action feasibility under uncertainty and test fallback control.
  Measure payload and service violations, battery and thermal constraints, tail delay, and recovery. \\
\hline
Onboard deployment
& Can protected training and model redistribution fit platform limits under resets,
  delayed labels, and drift?
& Progress from hardware profiling and coupled emulation to HIL and flight tests.
  Use chronological data with delayed labels. Report peak memory, energy, update age,
  failed contacts, and checkpoint recovery. \\
\hline
Foundation models and new paradigms
& What can clients share efficiently within memory limits while preserving local generalization?
& Test adapters, distillation, logic layers, and semantic exchange under explicit compatibility
  assumptions. Check synchronization for over-the-air learning. Measure total training memory,
  energy, transmitted bits, and utility under sensor and data shifts. \\
\hline
Specifications and interoperability
& How can independent clients exchange compatible updates and recover consistent state
  after version or membership changes?
& Specify task and model profiles, provenance, admission, and transfer recovery.
  Test across runtimes. Measure agreement on aggregation, version consistency, transfer recovery,
  and exclusions due to incompatible updates. \\
\thickhline
\end{tabularx}
\end{table*}

\subsection{Security, Privacy, and Trust}
\label{subsec:future-security}

Changing contact availability changes the admitted cohort, so the adversarial fraction, honest-data diversity, and dropout pattern seen by an aggregator can differ from their constellation-wide values. Robust aggregation and secure aggregation address different objectives~\cite{yin2018byzantine,bonawitz2017secureagg}, and schemes that combine them bring their own assumptions and costs~\cite{so2021byzantinesecure}. The unresolved question is which combinations remain effective when honest participants disconnect during protocol phases and statistically unusual updates also carry stale models. Experiments should vary attacks and benign failures independently, then combine them, and report attack success, honest-client rejection, cohort coverage, and the probability that a protected update completes.

Privacy accounting should identify the protected unit---sample, user, spacecraft, or operator---and the cumulative releases visible to each adversary~\cite{abadi2016dp,melis2019featureleakage,nasr2019privacy}. Unequal participation and repeated observation of the same scene need explicit treatment rather than an assumed uniform sampling rate. Authentication, key renewal, revocation, and provenance also need recovery rules for interrupted contacts. Privacy-aware offloading and hierarchical protection provide starting points~\cite{hong2025dpflstecn,li2025ppflsagin,li2025hisatfl}, but evaluation should include their end-to-end contact, energy, and utility costs.

\subsection{Communication Efficiency and Learning Convergence}
\label{subsec:future-communication}

Existing scheduling, asynchronous coordination, and topology-aware aggregation provide useful mechanisms~\cite{so2022fedspace,asyncfleo2022,shi2024fedmega,fedrings2026}. A broader analysis should separate model-version staleness from observation age and should represent participation conditioned on geography, sensor configuration, and mission activity. General results on biased selection and unequal local optimization expose distinct sources of objective mismatch~\cite{cho2022biasedselection,wang2020fednova}; they cannot be assumed to restore permanently missing observations. The concrete question is which contact-coverage conditions permit convergence to the stated global objective, and when regional or personalized objectives are more defensible.

Compression and transport should be optimized together. Progressive quantization, sparse incremental aggregation, and semantic exchange alter different information quantities~\cite{yang2024satellitefl,razmi2025sparse,semspacefl2025}. Experiments should include model dissemination, packet overhead, partial-transfer resumption, forwarding contention, and expiry of obsolete updates, and should report time and GSL/ISL bits to a common target together with performance on poorly connected groups. Convergence in rounds alone cannot reveal whether a method fits the available contacts or simply shifts cost between links.

\subsection{Resource Management under Orbital Dynamics}
\label{subsec:future-resources}

Training competes with payload and communications workloads under changing battery, memory, and contact constraints~\cite{fedsn2023,wang2024sustainable,wu2025splitleo}. Joint scheduling should decide where to train and aggregate, which updates to route, and when to defer work as illumination, link quality, or payload priorities change. Forecast errors in contact capacity and available energy should be evaluated explicitly. Relevant outcomes include update completion, battery and thermal-limit violations, missed payload deadlines, and service availability, in addition to learning utility.

For FL for NTN, the controller changes the queues, interference, or topology that determine its subsequent training data~\cite{qin2024dfrl,wang2024lislfrl,lozano2025continualrouting}. This feedback motivates coordinated testing of interacting policies and their refresh timescales. DEMAT already combines FL-enhanced agents with digital-twin-assisted handover, beam training, power allocation, and beamwidth adaptation in simulation~\cite{li2026demat}, and it is distinct from the orchestration of mobile FL participants~\cite{sagin_orchestration_2024}. The next question is how such joint controllers behave with delayed parameter exchange, imperfect twins, and heterogeneous local demand. Comparisons should use common trajectories and include handover failures, ping-pong events, tail latency, feasible-action checks, and fallback recovery.

\subsection{Deploying Learning Functions on NTN Platforms}
\label{subsec:future-deployment}

Flight inference, limited onboard adaptation, and ground prototypes establish different parts of feasibility~\cite{giuffrida2021phisat1,ruzicka2023onboard,kim2024spaceforimprovement}. The next proof gap is repeated training with authentic model serialization, optimizer and checkpoint state, protected transport, aggregation, redistribution, and fault recovery. A reference demonstrator should progress from measured client hardware and network emulation to integrated HIL operation, then to multi-node flight experiments, and it should publish unsuccessful contacts and reset and recovery behavior, not only completed training events.

Sustained adaptation also needs realistic data arrival. Newly acquired EO may lack labels, so semi-supervised, continual, and representation-learning approaches deserve evaluation under chronological acquisition and delayed annotation~\cite{semisup_fl_sat_2025,zhang2024semifedda,mlfcil2026}. The required benchmark combines geographically separated evaluation, sensor changes, contact traces, and hardware profiles. Key measurements are peak training memory, measured energy, usable throughput, and utility after drift, with modeled and measured components disclosed separately.

\subsection{Foundation Models and New Learning Paradigms}
\label{subsec:future-foundation}

Parameter-efficient adaptation changes the object being federated. Low-rank adaptation (LoRA) freezes pretrained weights and learns low-rank increments~\cite{hu2022lora}; remote-sensing adapters and satellite--ground fine-tuning investigate related choices for distributed adaptation~\cite{wang2026fedrsadapter,zhu2025satfedft}. Fewer trainable parameters reduce optimizer and exchange costs, but they do not remove the base model and do not necessarily eliminate the storage of backpropagation activations. The relevant questions are whether the resulting model fits flight-representative hardware and whether shared adapters remain useful across sensors, illumination, and regions. Comparisons should include compact models trained from scratch, local adapters, and full fine-tuning where feasible, with measured memory, energy, and generalization.

Distillation, neuro-symbolic learning, semantic exchange, and over-the-air aggregation offer further ways to change the transmitted information~\cite{leoshot2023,fedltn2026,semspacefl2025,huang2024aircomp,otafl_leo_2026}. Each rests on different assumptions: representative distillation data, reliable learned representations, or synchronization. Future work should test those assumptions under delayed contacts, heterogeneous data, and link uncertainty, and should assess communication reduction together with retained task knowledge, adaptation after drift, and the complete platform workload, rather than inferring it from the message format alone.

\subsection{Common Specifications and Interoperability}
\label{subsec:future-interoperability}

Equal tensor shapes do not establish semantic compatibility. Updates can represent different base-model versions, feature preprocessing, label meanings, or local objectives. Existing model-management and analytics procedures offer reference interfaces~\cite{3gpp23288,3gpp38843}, but an FL--NTN profile should bind these properties explicitly to each model update. It should define identifiers, authenticated provenance, compatibility checks, admission conditions, and rules for partial transfer, duplicate receipt, and expiry.

Compliance testing should exercise independent client implementations, membership changes, long disconnections, and model-version migration. A returning node should recover an authorized state without silently contributing to an incompatible aggregation. Tests should distinguish legitimate rollback from unauthorized downgrade and verify how rejected or incompatible updates affect cohort coverage. An open reference profile, implemented in more than one FL runtime~\cite{beutel2020flower,he2020fedml}, could measure cross-implementation agreement, transfer recovery, and version consistency before those interfaces are carried into a mission or a cross-operator federation.

\section{Conclusion}
\label{sec:conclusion}

This survey examined FL--NTN integration through the complementary perspectives of \emph{FL over NTN} and \emph{FL for NTN}. The reviewed studies show how contact-aware coordination, aggregation placement, and resource adaptation can support distributed training, and how shared models can assist NTN communication and control. Their reported benefits depend on the evaluated data, topology, and platform assumptions, and algorithmic, and hardware. Across both perspectives, orbital contacts affect which information reaches the model, while model exchange competes with network and mission resources. Progress now requires coupled evaluation of learning utility, elapsed time, communication, energy, security, and service outcomes. Reproducible benchmarks, compatible model interfaces, and repeated multi-node validation provide a practical path from promising mechanisms to dependable deployment.

\bibliographystyle{IEEEtran}
\bibliography{citation}

\end{document}